\pdfoutput=1
\documentclass[11pt,a4paper]{article}
\usepackage[margin=25mm]{geometry}
\usepackage[T1]{fontenc}
\usepackage{lmodern}
\usepackage{microtype}
\usepackage{amsmath,amssymb,amsthm,mathtools,array,booktabs,enumitem,xcolor}
\usepackage[unicode,colorlinks=true,linkcolor=blue!50!black,citecolor=blue!50!black,urlcolor=blue!50!black,
 pdftitle={The generic splitting type and Terao's conjecture for arrangements of at most twenty lines},
 pdfauthor={Cristian Anghel, Rare\c{s} Stan}]{hyperref}
\setlist{leftmargin=1.4em,topsep=2pt,itemsep=3pt,parsep=1pt}
\numberwithin{equation}{section}
\newcommand{\PP}{\mathbb P}
\newcommand{\CC}{\mathbb C}
\newcommand{\Q}{\mathbb Q}
\newcommand{\OO}{\mathcal O}
\newcommand{\A}{\mathcal A}

\newcommand{\I}{\mathcal I}

\newcommand{\len}{\operatorname{length}}

\newcommand{\tagt}[1]{\par\noindent\textbf{#1}\enspace}
\newcommand{\unit}[2]{\subsection{#1}\label{p#2}}
\newcommand{\os}[1]{\S\ref{os#1}}
\newcommand{\oss}[2]{\S\S\ref{os#1}--\ref{os#2}}
\newcommand{\pg}[1]{\S\ref{p#1}}
\newcommand{\eqn}[1]{\textup{(#1)}}

\theoremstyle{plain}
\newtheorem{theorem}{Theorem}[section]
\newtheorem{corollary}[theorem]{Corollary}
\newtheorem{proposition}[theorem]{Proposition}
\newtheorem{lemma}[theorem]{Lemma}
\theoremstyle{remark}
\newtheorem*{remark*}{Remark}

\title{\textbf{The generic splitting type and Terao's conjecture\\ for arrangements of at most twenty lines}\\[4pt]
\large Deletions, polars and inflection curves}
\author{Cristian Anghel \and Rare\c{s} Stan}
\date{29 December 2026}

\begin{document}
\maketitle

\begin{abstract}
Let $\A$ be an arrangement of $d$ distinct lines in the complex projective plane and let $T_{\PP^2}(-\log\A)$ be its bundle of logarithmic vector fields. We give a computer-assisted proof that, for $d\le20$, the splitting type of this bundle on a general line depends only on the intersection lattice of $\A$. This implies Terao's freeness conjecture for arrangements of at most twenty lines. The bound is optimal for a statement of this form, since there are two arrangements of $21$ lines with isomorphic lattices and generic splitting types $(9,11)$ and $(10,10)$. For any number of lines, it follows that the generic splitting type is determined by the lattice whenever the smaller generic exponent of one realization is at most eight, and that Terao's conjecture holds for free arrangements whose smaller exponent is at most nine.

The proof starts from our theorem for at most eighteen lines. At nineteen lines, a counterexample would consist of two realizations of the same lattice with generic splitting types $(8,10)$ and $(9,9)$, and the first would carry a logarithmic vector field of degree eight whose scheme of zeros has length $\nu=B-98$, where $B$ is the total weight of the lattice. Chern class computations give $\nu\ge1$, and Bogomolov--Sommese vanishing on the blow-up of the multiple points gives $\nu\le10$. Small defects $\nu$ are excluded by an exhaustive enumeration of admissible lattices and exact algebraic tests of realizability, large multiplicities by the polar curve of a pencil, and the defects $\nu=8,9,10$ by a local and global study of the residual quintic in the inflection divisor of the vector field. Twenty lines reduce to nineteen, because a discrepancy at twenty lines would persist after at least nineteen of the twenty deletions.
\end{abstract}

\tableofcontents

\section{Introduction}\label{p1}

\subsection{Setting and main result}\label{sec:setting}

We consider arrangements of distinct lines in $\PP^2_{\CC}$. For a subfamily $D$ of an arrangement we write $d=|D|$ for its number of lines and $r_L(D)$ for the number of distinct vertices (multiple points of $D$) on a line $L\in D$. We put
\[
 b(D)=\sum_X(m_X(D)-1),\quad
 E_D=T_{\PP^2}(-\log D)(-1),\quad
 \rho(D)=\min\{j:H^0(E_D(j))\ne0\},
\]
where the sum runs over the vertices $X$ of $D$ and $m_X(D)$ is the number of lines of $D$ through $X$. We call $b(D)$ the \emph{weight} of $D$; it depends only on the intersection lattice. The integer $\rho(D)$ is the minimal degree of a logarithmic vector field, equivalently of a Jacobian relation. When $\A$ is an arrangement of $19$ lines we write $B=b(\A)$.

\begin{theorem}\label{thm:main}
For an arrangement of at most twenty distinct lines in the complex projective plane, the splitting type of the logarithmic bundle on a general line is determined by the intersection lattice.
\end{theorem}

\begin{corollary}\label{cor:terao}
Terao's conjecture holds for arrangements of at most twenty lines in $\PP^2_{\CC}$: if two such arrangements have isomorphic intersection lattices and one of them is free, so is the other.
\end{corollary}

Together with a deletion lemma, the theorem also gives a statement for any number of lines. Here the smaller generic exponent of an arrangement $D$ of $d$ lines is $a_D=\min(\rho(D),\lfloor(d-1)/2\rfloor)$, see \os{1}, and a free arrangement has exponents $a\le b$ if $E_D\cong\OO(-a)\oplus\OO(-b)$.

\begin{corollary}\label{cor:anysize}
Let $D$ and $D'$ be two arrangements of $d$ lines in $\PP^2_{\CC}$ with isomorphic intersection lattices.
\begin{enumerate}[label=\textup{(\alph*)}]
\item If $\min(a_D,a_{D'})\le8$, then $a_D=a_{D'}$, so $D$ and $D'$ have the same generic splitting type.
\item If $D$ is free with exponents $a\le b$ and $a\le9$, then $D'$ is free with the same exponents.
\end{enumerate}
\end{corollary}

In \cite{AS18} we obtained part (b) for $a\le8$. The proof of Corollary~\ref{cor:anysize} is in \S\ref{sec:anysize}.

For a fixed number $d$ of lines we refer to the statement of Theorem~\ref{thm:main} as GST$(d)$, for ``generic splitting type''. Cook, Harbourne, Migliore and Nagel asked whether it holds for every $d$ \cite[Question~7.12]{CHMN18}, and a positive answer was conjectured by Abe, Dimca and Sticlaru \cite[Conjecture~1.5]{ADS21} and by Dimca \cite[Conjecture~3.9]{Dim24}. Dimca and Pokora studied an equivalent version, in terms of the maximal dimension of the graded pieces of the Jacobian module, as a generalized Terao conjecture \cite[Conjecture~1.1]{DP26}. The answer is negative for $21$ lines \cite{AAS21}, see \S\ref{sec:optimal}. We refer to the introductions of \cite{AS18,AAS21} for the history. By the theorem of Grauert and M\"ulich, the smaller generic exponent equals $\min(\rho(D),\lfloor(d-1)/2\rfloor)$, see \os{1}. Thus GST concerns the generic splitting type and not the minimal degree $\rho$ itself: the latter is not determined by the lattice already for nine lines \cite{DP9}, although for nine lines both values found in \cite{DP9} give the same generic splitting type $(4,4)$.

\subsection{Background and optimality}\label{sec:optimal}

Terao's conjecture \cite[Conjecture~4.138]{OT92} asserts that the freeness of a hyperplane arrangement depends only on its intersection lattice. For line arrangements it was known for at most twelve lines \cite{FV14}, for thirteen \cite{DIM19}, for fourteen \cite{BBJKL21,BK23}, and for fifteen and sixteen lines \cite{AS1516}. Monteiro, S\'a Earp and Silva \cite{MSS26} proved it for seventeen lines, using foliations and a reduction to cores of thirteen lines. In \cite{AS16} we proved GST for at most sixteen lines, and in \cite{AS18}, independently of \cite{MSS26}, for seventeen and eighteen lines. Since GST$(d)$ implies Terao's conjecture for $d$ lines, the present paper extends both statements to nineteen and twenty lines.

Twenty is the best possible bound for a statement of the form ``at most $d$ lines'': the example of \cite{AAS21} consists of two arrangements of $21$ lines with isomorphic lattices and generic splitting types $(9,11)$ and $(10,10)$. Both realizations are non-free, so this example says nothing about Terao's conjecture itself at $21$ lines.

\subsection{Strategy of the proof}\label{sec:strategy}

Suppose that two realizations of the same lattice of $19$ lines have different generic splitting types; we call such a pair \emph{critical}. In Section~\ref{sec:field} we show, using GST at eighteen lines, that the two types must be $(8,10)$ and $(9,9)$, and that the first realization carries a logarithmic vector field $\theta$ of degree eight, without divisorial zeros. Its scheme of logarithmic zeros has length
\[
 \nu=B-98,
\]
which we call the \emph{defect}. Two global inequalities frame the problem. Chern class computations give $\nu\ge1$, and they also show that only $\nu=1$ matters for Terao's conjecture at nineteen lines. An inequality on the blow-up of the multiple points, derived from Bogomolov--Sommese vanishing, gives $\nu\le10$ (Section~\ref{sec:blowup}). The rest of the proof excludes the ten values $1\le\nu\le10$.

Two ideas drive the combinatorial part. The first is a \emph{reconstruction principle} (Section~\ref{sec:census}): a missing line that passes through two vertices of a subarrangement is determined by it. Hence, if a restriction of the critical pair to sufficiently many lines has a single realization up to projectivities and field automorphisms, the reconstruction propagates to the whole arrangement and the two realizations would be conjugate, which is impossible. The second idea is that $\theta$ controls the weights of subfamilies: every restriction to $d\ge12$ lines satisfies the lower bound \eqn{1} on its weight, and deleting a line with the maximal number of vertices preserves the admissibility condition \eqn{2}. These two facts make it possible to generate all candidate lattices line by line, from twelve lines upwards, while checking every candidate against all of its admissible deletions. Combined with exact tests of realizability, this settles $\nu\le4$ (Section~\ref{sec:small}).

For $\nu\ge5$ the enumerations become too large, and further geometric input is needed. We first show that a critical pair admits several successive deletions of lines with nine vertices (Section~\ref{sec:del}); for $\nu=5,6$ and maximal multiplicity $m\le6$ this reduces the search to lists already computed at defect four (Section~\ref{sec:fivesix}). Multiplicities $m\ge7$, and $m=6$ for $\nu\ge8$, are excluded with the polar curve of the pencil through a vertex of maximal multiplicity, supplemented by catalogues of the possible transversals of that pencil (Section~\ref{sec:polar}). The defect $\nu=7$ is closed by computations with $m\le5$ (Section~\ref{sec:comp78}) and by a census around the vertices of order six (Section~\ref{sec:sext}).

The defects $\nu=8,9,10$, where only $m\le5$ remains, are treated with the inflection divisor of $\theta$. After removing the $19$ invariant lines of the arrangement from this curve of degree $24$, a quintic $F$ remains. A local analysis of $F$ at the zeros of $\theta$, the genus formula, B\'ezout's theorem, a lemma on triangles of invariant lines (Section~\ref{sec:triangle}) and explicit computations in the dual plane leave no possibility (Sections~\ref{sec:quintic}--\ref{sec:eight}). Finally, a critical pair at twenty lines would produce critical pairs at nineteen lines for at least nineteen of its deletions, so GST at twenty lines follows (Section~\ref{sec:twenty}).

\subsection{Guide to the proof}\label{p2}

The following table indicates where each range of the defect $\nu$ and of the maximal multiplicity $m$ is treated at nineteen lines.

\begin{center}\small
\begin{tabular}{>{\raggedright\arraybackslash}p{33mm}>{\raggedright\arraybackslash}p{98mm}l}
\toprule
Range & Argument & \S\\\midrule
Reduction & Degree eight and the weight restrictions & \ref{basics}\\
$\nu\le4$ & Extensions, reconstruction and two parameters & \ref{census}\\
$\nu\le10$ & The inequality on the blown-up surface & \ref{blowup}\\
$\nu=5,6$, $m\le6$ & Simultaneous deletions and transfer of lists & \ref{del}\\
$\nu\ge5$, $m\ge7$ & The polar and the classification of transversals & \ref{polar}\\
$\nu\ge7$, $m=6$ & Reduction to $\nu=7$ with no additional invariant line through the centre & \ref{pencil}\\
$\nu=9,10$ & Inflections, multiple components and duality & \ref{inflect}\\
$\nu=8$, $m\le5$ & Normal jets and the configuration of five lines & \ref{eight}\\
$\nu=7$, $m\le5$ & Extensions with multiplicity at most five & \ref{seven}\\
$\nu=7$, $m=6$ & One centre, two centres, three centres & \ref{sext}\\
Conclusion & Covering of all cases & \ref{wrap}\\\bottomrule
\end{tabular}
\end{center}

The same information, arranged by the two parameters, gives the following map of the proof. Each entry names the place where the pairs $(\nu,m)$ in question are excluded.
\begin{center}\small
\begin{tabular}{c c c c c c c}
\toprule
&$\nu\le4$&$\nu=5,6$&$\nu=7$&$\nu=8$&$\nu=9$&$\nu=10$\\\midrule
$m=4,5$&\S\S\ref{sec:census}, \ref{sec:small}&\S\S\ref{sec:del}, \ref{sec:fivesix}&\S\ref{seven}&\S\ref{sec:eight}&\S\S\ref{sec:quintic}, \ref{sec:nine}&\S\ref{sec:ten}\\
$m=6$&\S\S\ref{sec:census}, \ref{sec:small}&\S\S\ref{sec:del}, \ref{sec:fivesix}&\S\S\ref{p38}, \ref{p39}, \ref{sec:sext}&\S\S\ref{p33}--\ref{p36}&\pg{30}&\pg{30}\\
$m=7$&\S\S\ref{sec:census}, \ref{sec:small}&\S\S\ref{p32}--\ref{p37}&\pg{30}&\pg{30}&\pg{30}&\pg{30}\\
$m=8$&\S\S\ref{sec:census}, \ref{sec:small}&\pg{30}&\pg{30}&\pg{30}&\pg{30}&\pg{30}\\\bottomrule
\end{tabular}
\end{center}

\tagt{What is needed for Terao's conjecture alone.} A reader interested only in freeness needs a much shorter part of the paper. At nineteen lines freeness concerns only the defect $\nu=1$, as we show in \os{2}, so Sections~\ref{sec:field}--\ref{sec:blowup} and \os{9} suffice. For twenty lines one needs in addition the reduction of \S\S\ref{twenty} and \ref{p41}; as we show at the end of \pg{41}, for freeness this reduction uses only the defects $\nu\le3$ at nineteen lines, so it is enough to add \oss{10}{13}. The defects $\nu\ge4$ are needed only for the generic splitting type and for Corollary~\ref{cor:anysize}.

\tagt{Twenty lines, and supplementary material.} At twenty lines, the argument of \S\ref{twenty} shows that a discrepancy would produce discrepancies for at least nineteen of the deletions. This is the short route once nineteen lines are settled. In \S\ref{direct} we give a second proof, which uses only part of the result at nineteen lines.

Some computations are supplementary and are not needed for the logical chain. This applies to the four deletions at defect eight (\S\ref{extra}), to the tests with quintuple points that follow it, and to the column of the table in \S\ref{seven} for defect eight. The argument with five residual lines at defect eight does not depend on them. For defect seven we use only the columns of that table that correspond to defect seven.

\subsection{Dependencies and computer assistance}

We use our theorem for at most $18$ lines \cite{AS18}, the formula for the generic type \cite{AS16,AAS21}, which rests on the theorem of Grauert and M\"ulich \cite{OSS}, and the Bogomolov--Sommese vanishing theorem \cite{EV92,GKKP}. The exact sequence attached to a pencil is proved in Lemma~\ref{lem:pencil}. We do not assume any result about GST or Terao's conjecture for $19$ lines.

This is a computer-assisted proof. The enumerations of \S\S\ref{census}--\ref{del} and of later sections, and the exact algebraic tests of realizability, were carried out by programs written for this purpose. The large enumerations were checked by independent implementations; \pg{124} and \pg{125} state the scope of these checks and the components that the implementations share. The programs, the certificates and the transcripts are in the ancillary files of this submission, and Appendix~\ref{app:comp} lists, for each computational claim, the program and the command that verifies it. The local symbolic identities of \S\S\ref{inflect}--\ref{eight} can also be checked by hand; we indicate the computations in the text.

\subsection{Conventions and notation}

The displays \eqn{1}--\eqn{11} are numbered independently of the sections, because they are used throughout. Program and file names (\texttt{gen.cpp}, \texttt{b102/V15.g6}, \dots) refer to the ancillary files; Appendix~\ref{app:comp} explains where each of them is. In the tables, numbers of ``entries'', ``records'', ``partitions'' and ``classes'' count different objects, and they should never be read as numbers of non-isomorphic lattices.

Table~\ref{tab:notation} collects the notation and the terms that are used in several sections, with the place where each of them is introduced.
\begin{table}[tbp]\centering\small
\caption{Notation and terms used in several sections.}\label{tab:notation}
\begin{tabular}{>{\raggedright\arraybackslash}p{36mm}>{\raggedright\arraybackslash}p{84mm}l}
\toprule
Symbol or term & Meaning & \S\\\midrule
$b(D)$, $B=b(\A)$ & weight $\sum_X(m_X-1)$ of a family of lines & \ref{sec:setting}\\
$r_L(D)$, $r_L$ & number of vertices on the line $L$; cost of deleting $L$ & \ref{sec:setting}\\
$\rho(D)$, $a_D$ & minimal degree of a logarithmic field; smaller generic exponent & \ref{sec:setting}\\
critical pair & two realizations of one lattice with different generic types, the \emph{small} and the \emph{large} one & \ref{os1}\\
$\theta$, $\nu=B-98$ & the field of degree eight in the small realization; the defect & \ref{os1}, \ref{os2}\\
$\eta=b(D)+73-9d$ & length of the zero scheme of $\theta$ in $E_D(8)$ & \ref{os2}\\
old, additional & belonging to the given arrangement, respectively not belonging to it (for lines and vertices) & \\
conjugate, anchor, blocked & notions of the reconstruction principle & \ref{os3}\\
$R(D)$, admissible & maximum of the $r_L(D)$; the condition \eqn{2} & \ref{os4}\\
$X_d=\binom d2-b(D)$ & difference between the weight of $d$ general lines and that of $D$ & \ref{os4}\\
\textbf{E}, \textbf{R}, \textbf{F}, \textbf{M}, \textbf{U} & verdicts of the realization test & \ref{os7}\\
$W$, $S$ & $\sum_X\binom{m_X-2}2$; total deficit $\sum_L(9-r_L)=48-3\nu-W$ & \ref{os8}, \ref{del}\\
saturated, eligible & a line that already has the maximal number of vertices allowed; a deletion that may be used in the parent test & \ref{os6}, \ref{os17}\\
$J$, $F$ & inflection determinant of degree $24$; residual quintic & \ref{inflect}\\
$\ell_P$, $\delta_P$ & local length of the zero scheme; delta invariant of $F$ & \ref{p45}\\
complete line, good node, missing node & position of the residual lines with respect to the zeros of $\theta$ & \ref{p64}, \ref{p82}, \ref{p83}\\\bottomrule
\end{tabular}
\end{table}

Throughout, $\A$ is the complete arrangement of $19$ lines (of $20$ lines in Section~\ref{sec:twenty}), $D$ is a subfamily, $d=|D|$, $B=b(\A)$, $\nu=B-98$, $m$ is the maximal multiplicity of a vertex and $\theta$ is the critical vector field of \os{1}. Deleting a line $L$ from a family $D$ lowers the weight by $r_L(D)$, which we call the \emph{cost} of the deletion; a deletion of \emph{cost nine} is the deletion of a line that has nine vertices at that moment. In the description of a particular lattice, capital letters $A,B,C,\dots$ name its lines, and words such as $ABCDENO$ name the blocks of lines through a vertex. In the local computations, from \os{10} on, letters such as $A,B,P,Q,R,T$ also denote polynomials or vector fields introduced on the spot; these local meanings are fixed in each subsection and do not conflict with the global notation within it.
\section{The critical vector field and the weight of subfamilies}\label{sec:field}

In this section we show that a counterexample to GST at nineteen lines has a very rigid shape: the two generic splitting types are $(8,10)$ and $(9,9)$, and the first realization carries a vector field $\theta$ of degree eight that controls the weights of all subfamilies. The resulting inequality \eqn{1} is the starting point of all enumerations.

\emph{Degrees.} A section of $E_D(j)=T_{\PP^2}(-\log D)(j-1)$ is given by three forms of degree $j$ modulo multiples of the Euler field, and we call it a logarithmic vector field of \emph{degree} $j$. Through the inclusion $E_D(j)\subset T_{\PP^2}(j-1)$ it is also a section of $T_{\PP^2}(j-1)$, and this is the sense in which we say that a field is divisible by the equation of a line.

\unit{Reduction to degree eight}{3}\label{basics}\label{os1}
For any subfamily $D$ we have $c_1(E_D)=1-d$ and $c_2(E_D)=b(D)-d+1$. Indeed, the description by Jacobian relations exhibits $E_D$ as the kernel of the map $\OO^3\to\I_{\Sigma}(d-1)$ given by the partial derivatives, where $\Sigma$ is the singular scheme. Since all multiple points are ordinary, $\len\Sigma=\sum_X(m_X-1)^2=d(d-1)-b(D)$. On a general line the smaller exponent of $E_D$ is $\min(\rho(D),\lfloor(d-1)/2\rfloor)$ \cite[Proposition~2.1]{AS16}. If $\rho(D)\ge(d-1)/2$, the bundle is semistable and its generic splitting type is balanced by the theorem of Grauert and M\"ulich \cite{OSS}; otherwise a section of degree $\rho(D)$ has no zeros on a general line and gives the smaller exponent.

\tagt{The critical pair.} We identify the lines of two realizations of the same lattice, and suppose that the smaller generic exponent takes different values on them. Let $k$ be the smaller of the two values. In the realization with exponent $k$, the \emph{small} one, we have $\rho=k\le8$; in the other, the \emph{large} one, $\rho\ge k+1$. A deletion lowers $\rho$ by at most one, because multiplying a field tangent to the remaining lines by the equation of the deleted line gives a field tangent to all lines. Suppose that $k\le7$. Every deletion in the small realization has $\rho\le k\le7$, so its smaller generic exponent is at most seven. By the theorem for $18$ lines the same holds for the corresponding deletion in the large realization, which therefore has $\rho\le k$; since it also has $\rho\ge k$, we get $\rho=k$ for every deletion, and hence $\rho=k+1$ on the whole large arrangement.

Two minimal sections of degree $k+1\le8$ in the large realization have exterior product in $H^0(\OO(2k+2-18))=0$. They are therefore proportional over the function field, and in fact over $\CC$, because a minimal section has no divisorial zero in the logarithmic bundle: dividing by the equation of the divisor would give a section of smaller degree. On the other hand, for each deletion the multiplication above produces a minimal section of degree $k+1$ which, as a section of $T_{\PP^2}(k)$, is divisible by the equation of the reinserted line. By proportionality, one and the same nonzero section of $T_{\PP^2}(k)$ would be divisible by the equations of all $19$ lines, that is, it would come from $H^0(T_{\PP^2}(k-19))=0$. This is impossible. Therefore $k=8$, and the generic splitting types are $(8,10)$ and $(9,9)$.

\tagt{The critical field.} We fix a nonzero section $\theta\in H^0(E_\A(8))$ in the small realization. In both realizations every deletion has $\rho\ge8$, by \cite{AS18}. On a line $L$ of the arrangement, $\theta$ induces a tangent field, that is, a section of $T_L(7)=\OO_L(9)$, which vanishes at all vertices of $L$. If this section were identically zero, the projective field would be divisible by the equation of $L$, and the quotient would be a field of degree seven tangent to the other $18$ lines, contradicting $\rho\ge8$ for the deletion. Therefore
\[
 r_L\le9\qquad\text{for every line }L.
\]
The same argument, together with the minimality of $\rho=8$ on $\A$, shows that $\theta$ has no divisorial zeros in $T_{\PP^2}(7)$. Through the injection $E_D(8)\hookrightarrow T_{\PP^2}(7)$, it follows that $\theta$ has no divisorial zeros in $E_D(8)$ for \emph{every} subfamily $D$.

\unit{The defect and the cost of a deletion}{4}\label{os2}
The zero scheme of $\theta$, viewed as a section of $E_\A(8)$, has length
\[
 \nu=c_2(E_\A(8))=B-98,
\]
the \emph{defect} of the critical pair. In the large realization the bundle $F=E_\A(9)$ has $c_1=0$, $c_2=\nu-1$ and $H^0(F(-1))=0$, and $H^2(F)=0$ by Serre duality. If $\nu\le1$, Riemann--Roch gives $\chi(F)=3-\nu\ge2$, so $F$ has a nonzero section, which has no divisor of zeros. Its zero scheme has length $c_2(F)=\nu-1$, so $\nu=1$, and then $F$ is trivial, because the extension of $\OO$ by $\OO$ splits. In particular $\nu\ge1$ always.

\tagt{Why defect one suffices for Terao's conjecture.} If a realization is free with exponents $a\le b$, then $a+b=18$, $ab=B-18$, and hence $B\le99$. Any realization with the same generic type has $\rho=a$ if $a<9$; then $c_2(E(a))=0$, and a minimal section splits the bundle because $H^1(\OO(j))=0$ for all $j$. For $a=9$ the argument with $F$ above applies. Hence two realizations that differ in freeness also differ in their generic type, and then $B=99$, that is, $\nu=1$.

\tagt{The multiplicity.} The arrangement is not a pencil, since a pencil has $B=18$. A line outside a pencil of maximal multiplicity $m$ meets it in $m$ vertices, so $m\le9$. If $m=9$, all intersections of the ten remaining lines lie on the pencil, which gives $B=8+9\cdot10=98$, contradicting $\nu\ge1$. Moreover $171=\binom{19}2\le mB/2$, by counting pairs of lines. After the bound $B\le108$ of \os{8} we are therefore left with $4\le m\le8$.

\tagt{The local bound on any subfamily.} Let $D$ be a subfamily of $d$ lines. The argument works for every $d\le19$; we shall use it only for $12\le d\le19$. Since $\theta$ has no divisorial zeros in $E_D(8)$, it gives an exact sequence
\[
 0\longrightarrow\OO\overset{\theta}\longrightarrow E_D(8)
 \longrightarrow\I_T(17-d)\longrightarrow0,\qquad
 \eta=\len T=b(D)+73-9d .
\]
Adding a line with $v$ vertices to a family increases the weight by $v$ and changes $\eta$ by $v-9$, which is at most zero because $r_L\le9$. Going from $D$ up to $\A$ we obtain $\eta\ge\nu\ge1$. The extension does not split, because $T$ is nonempty and the middle term is locally free; by Serre duality, $H^1(\I_T(14-d))\ne0$. On the other hand, every finite scheme of length $\eta$ imposes independent conditions in degrees $\ge\eta-1$: in an affine chart, the images of the polynomials of bounded degree in the coordinate ring of the scheme grow strictly from dimension one until they fill it, because equality at two consecutive steps would give stability under multiplication by the coordinates. Hence $\eta\ge16-d$. Together with $\eta\ge\nu$ this gives
\[
 \boxed{b(D)\ge\max\{8d-57,\ B-9(19-d)\}.} \tag{1}
\]
\section{Reconstruction and the finite census}\label{sec:census}

This section sets up the machinery used for all small defects. A reconstruction principle (\os{3}) shows that the restrictions of a critical pair to many lines cannot have a unique realization. Admissibility (\os{4}) controls which subfamilies can occur. Together they allow us to generate all candidate lattices from twelve lines upwards (\os{5}, \os{6}) and to filter them by exact algebra (\os{7}).

\unit{The reconstruction principle}{5}\label{census}\label{os3}
We call two labelled subarrangements \emph{conjugate} if a projective transformation and an automorphism of $\CC$ identify the lines with the same labels. Conjugation preserves the ranks of the linear systems that define $\rho$. Consequently, in a critical pair the two complete realizations cannot be conjugate.

An \emph{anchor} of a missing line is a vertex of the subarrangement through which the line passes. The number and the identity of the anchors are determined by the lattice. A missing line with two anchors is determined by them, so reinserting it preserves conjugacy. Starting from a conjugate restriction, we reinsert such lines as long as possible. In a critical pair this procedure must get stuck before reaching $19$ lines; we then say that the restriction is \emph{blocked}.

\tagt{The blocking test.} Suppose the procedure gets stuck at a stage with $d\ge12$ lines. A missing line has at most one anchor; it must in fact have exactly one, of multiplicity $a\ge d-8$ in the present family, since otherwise it would have more than nine vertices. Its cost at this step is $d+1-a$, and through the same vertex we can insert at most $8-a$ further lines, because $m\le8$. We form the list of the costs $d+1-a$, each repeated $8-a$ times, over all vertices with $a\ge d-8$, and sort it in increasing order. Blocking requires at least $19-d$ entries in this list, and the sum of the first $19-d$ of them must be at most $B-b(D)$. Indeed, the cost of inserting a given line cannot decrease as more lines are inserted.

\tagt{From 14 lines upwards.} For $d=14$, the five missing lines would require at least three vertices of order $\ge6$, because each of them admits at most two additions; but three such vertices already involve at least $18-3=15$ lines. For $d=15$ one would need four vertices of order seven, and three of them already involve $21-3=18$ lines. From $16$ lines upwards there is no eligible anchor at all. Therefore no conjugate restriction to at least $14$ lines can occur in a critical pair.

\tagt{At 13 lines.} Blocking requires at least two eligible vertices. If one of them has order seven, it admits a single addition, and two further vertices of order at least five are needed; this is impossible, because $7+5+5-3=14$. Two vertices of order six would require a third of order at least five, which is again impossible. If there is an eligible vertex of order six, at least two of order five are needed, and the sum of the costs is at least $52$. Otherwise all eligible vertices have order five and the cost is $54$.

\unit{Restrictions to twelve lines, and admissibility}{6}\label{os4}
\tagt{At 12 lines.} If a restriction to $12$ lines is conjugate, then either it is already blocked at $12$, or it becomes blocked at $13$ after one addition. In the first case the blocking test above is applied directly at $12$ lines, and every restriction that passes it is kept. In the second case the eligible vertices at $13$ come from distinct vertices of order at least four at $12$. For $B=99$ the cost $54$ is impossible, because $b_{13}\ge47$ by \eqn{1}. Hence three such vertices are needed, and $b_{12}\le99-52-2=45$, since an addition costs at least two. For $B=100,101$ we used the weaker conditions of having at least two vertices of order at least four and $b_{12}\le B-44$, using the minimal cost $6\cdot7$ at $13$; for $B=102$ a sharper variant is described in \os{11}. All uncertain cases are kept.

\tagt{Admissibility.} Put $R(D)=\max_{L\in D}r_L(D)$. We call $D$ \emph{admissible} if
\[
 b(D)+(19-d)R(D)\le B. \tag{2}
\]
The complete family satisfies \eqn{2}. Deleting \emph{any} line with $r_L=R(D)$ lowers the weight by $R(D)$ and cannot increase the maximum, so \eqn{2} is preserved. This is what allows us to generate forwards while controlling several deletions backwards.

If $D$ has $n$ lines and we add a line which becomes maximal, with $v$ vertices, then necessarily
\[
 R(D)\le v\le\min\left(9,\left\lfloor\frac{B-b(D)}{19-n}\right\rfloor\right).
 \tag{3}
\]
For $n=18$ we require $b(D)+v=B$. We also impose \eqn{1} on the new family and on all families obtained from it by deleting one line. If another deletion produces an admissible family, that family must appear among the possible parents at the previous step, within the range covered by the list.

\tagt{The initial range.} Write $X_d=\binom d2-b(D)$. By \eqn{1}, $X_{12}\le27$. A block of size $s\ge3$ lowers the sum of the numbers of vertices on the lines by $s(s-2)\le3\binom{s-1}2$, so $3X_{13}\ge13(12-v)$ if the maximum at $13$ is $v$. For $v\le7$, deleting a maximal line gives
\[
 X_{12}=X_{13}-(12-v)\ge\left\lceil10(12-v)/3\right\rceil\ge17.
\]
For $v\ge8$, \eqn{3} gives $X_{12}\ge122-B$. We therefore generate the families with $17\le X_{12}\le27$ and $R\le R_{\rm cap}$, where $R_{\rm cap}=\min(9,\lfloor(B-66+X_{12})/7\rfloor)$ is the bound given by \eqn{2} at $12$ lines. When checking other deletions towards $12$ lines we omit the membership test if $X_{12}<17$.

\unit{The finite census}{7}\label{os5}
A \emph{block} is the set of lines through a vertex of order at least three. Two distinct blocks have at most one common element, and the pairs not covered by any block represent double points. The following procedure, implemented in \texttt{gen.cpp}, generates all admissible types at twelve lines.

\begin{enumerate}
\item We choose the blocks of order $\ge4$ in decreasing order of size, as cliques in the graph of free pairs. We separate the branch with maximal block size at most six from the branch with an initial block of order $7$ or $8$. The remaining budget $x$ is $X_{12}$ minus the sum of the contributions $\binom{s-1}2$ of the chosen blocks; it equals the number of triple points still to be placed. We may stop choosing large blocks at any permitted moment. Each partial class is developed only once; the budget and the next maximal size are determined by the chosen blocks.
\item Let $p_i=\sum_{C\ni i}(|C|-2)$ be the current loss on the line $i$ and $f_i$ its number of free partners. We reject if $p_i>9$, if $\sum_if_i<2x$, or if $\sum_i(11-R_{\rm cap}-p_i)_+>3x$. The first test expresses $r_i\ge2$. The second is a weak form of a necessary condition on the number of free pairs: each remaining triple point uses three of them, so that in fact $\sum_if_i\ge6x$. The third expresses that, once the triple points are added, no line has more than $R_{\rm cap}$ vertices: the line $i$ needs at least $(11-R_{\rm cap}-p_i)_+$ triple points, and there are $3x$ incidences with triple points in total.
\item When only triple points remain to be built, we prescribe their degrees $e_i$ by
\[
 \sum e_i=3x,\quad
 (11-R_{\rm cap}-p_i)_+\le e_i\le\min(9-p_i,\lfloor f_i/2\rfloor).
\]
Within a class of lines incident to exactly the same large blocks we may order the degrees decreasingly. The canonization takes the colours $e_i$ into account.
\item For a pivot with residual degree $e_i>0$ we choose a matching with $e_i$ edges in its free active neighbourhood. A neighbour $j$ with exactly $2e_j$ available partners is compulsory. A deficit, an excess of compulsory neighbours, or a compulsory pair without a third element shows that the branch is empty. We try all legal partners of a compulsory neighbour or, if there is none, of an arbitrary neighbour, which may also be omitted. Two partners with the same incidences built so far and the same residual degree are exchanged by a transposition that preserves the data, so it suffices to try one of them.
\end{enumerate}
Induction on the number of remaining triple points shows that every admissible type is produced. An isomorphism preserves the large blocks and the degrees in triple points, so it suffices to remove duplicates inside each profile.

\unit{Extension and projective realization}{8}\label{os6}
\tagt{Generating extensions.} For each $v$ allowed by \eqn{3}, \texttt{grow.cpp} partitions the $n$ old lines into $v$ groups, one for each intersection point of the new line. A group is either a singleton or the set of all lines through an old anchor of order at most seven, a double point included. Each non-singleton group becomes a block when the new label is added. A singleton increases $r_i$ by one, so it is forbidden on a \emph{saturated} line, that is, a line with $r_i=v$. The recursion takes the first available saturated line or, if there is none, the first available line. With $t$ elements in $s$ remaining groups we need $s\le t\le7s$, and at most $2(t-s)$ saturated elements, because $a\le2(a-1)$ for $a\ge2$.

We check the other deletions using \eqn{2}. When a line $i$ is deleted, the number of vertices on a line $j\ne i$ drops by one exactly when their intersection is a double point. To compare a deletion with the list of the previous level we use an invariant fingerprint: we start with numerical labels equal to one, add the labels over each block, apply a fixed integer function to each sum, and accumulate the results at each incident line; after repeating this, we add up the final labels. A case is eliminated only if its fingerprint is absent from the table, so a collision can only retain additional cases. For the actual deduplication we use complete incidence codes, with lines and blocks in separate colours.

\tagt{Realizations.} In the dual plane, \texttt{direct.cpp} looks for a frame of four points, no three collinear, and sends them to the three coordinate vectors and their sum. Each point lying on two known lines is then obtained by two cross products of joins and one cross product for the intersection. If necessary, a single choice $P+tQ$ on the line through two known points is admitted; the omitted value $Q$ would give a forbidden coincidence. The constructed vectors are simplified by their common factor. At a valid parameter, each join and each intersection used has a nonzero vector, by the distinctness of the points and of the blocks.

For each block we impose the vanishing of the determinants of its first two points with each other point; this suffices, because two distinct points determine the line. We then impose the nonvanishing of all determinants of triples that are not prescribed. These also exclude coincidences, since every pair of points admits a third point outside its block.

\unit{What the algebraic filter certifies}{9}\label{os7}
The computation takes place in $\mathbb Z[t]$. From the greatest common divisor of the nonzero equations we keep the squarefree part and remove all factors in common with any of the incidence inequations. If an inequation requires the zero polynomial to be nonzero, or if the result is a nonzero constant, the verdict is \textbf{E} (impossible). If there are no nontrivial equations, we distinguish the frame without parameter, which is rigid, from a one-parameter family, with verdict \textbf{F}. If a single factor irreducible over $\Q$ remains, all its roots are conjugate; this case and the rigid frame give the verdict \textbf{R}. Several factors give \textbf{M}, and the absence of a reconstruction plan gives \textbf{U}.

We eliminate the cases with verdict \textbf{E}, and only those with verdict \textbf{R} for which the reconstruction of \oss34 excludes a critical pair. All cases with verdicts \textbf{F}, \textbf{M} and \textbf{U} are kept at this step; in particular, \textbf{U} does not assert realizability. An isomorphism of codes also transports the labels, so the conjugacy argument may use a single frame chosen on the representative.

\tagt{The covering induction.} At $12$ lines, every admissible restriction of a critical pair in the enumerated range is kept. If $d\ge13$, we delete a maximal line. The parent is admissible and, at $12$ lines, lies in the enumerated range, so by induction it is present in the list. The reinsertion of the deleted line occurs among the partitions tried, every other deletion checked with \eqn{2} also lies in the list, and the geometric filter cannot reject the restriction of an actual critical pair. Therefore any counterexample of weight $B$ reaches the last level of the enumeration.

\tagt{Arithmetic controls for the defects 1 and 2.}
\begin{center}\small
\begin{tabular}{r r r r r}
\toprule
&\multicolumn{2}{c}{$B=99$}&\multicolumn{2}{c}{$B=100$}\\
$d$&entries&retained&entries&retained\\\midrule
12&560\,461&115\,713&588\,752&181\,423\\
13&152\,453&67\,703&793\,529&121\,937\\
14&85\,246&25\,756&239\,169&93\,672\\
15&5\,228&4\,001&15\,407&13\,052\\
16&1\,484&228&14\,770&2\,014\\
17&593&90&907&471\\
18&28&14&64&49\\
19&4&4&3&3\\\bottomrule
\end{tabular}
\end{center}
For $d>12$ the entries are the classes remaining after the deletion checks. The last column of each pair is taken before the terminal geometric arguments of \os{9} and \os{10}.
\section{An inequality on the blow-up}\label{sec:blowup}

The field $\theta$ can be read as a logarithmic $1$-form with poles of controlled order along the arrangement. On the blow-up of the multiple points this form becomes a section of a line bundle inside the logarithmic cotangent sheaf, and Bogomolov--Sommese vanishing bounds its Iitaka dimension. The resulting inequality \eqn{4} gives $\nu\le10$, and it is used repeatedly with suitable weights.

\unit{An inequality that excludes the section}{10}\label{blowup}\label{os8}
For a section of degree eight on $19$ lines, let $y_i\ge0$ be rational numbers with $Y=\sum y_i<9$. Then
\[
 \boxed{(9-Y)^2\ \le\
 \sum_{m_X\ge3}\left(m_X-2-\sum_{i\ni X}y_i\right)_+^2.}\tag{4}
\]
Indeed, duality in rank two and $\det E=\OO(-18)$ turn $\theta$ into an injection $\OO(9)\to\Omega^1_{\PP^2}(\log\A)$. We blow up the vertices of order at least three, and write $H$ for the pull-back of the class of a line, $E_X$ for the exceptional curves and $\Delta$ for the reduced total transform of the arrangement, which has simple normal crossings.

Locally at a point of order $a$, the product of the branches is a homogeneous polynomial $h(u,v)$ of degree $a$. The forms $dh/(ah)$ and $(v\,du-u\,dv)/(ah)$ form a logarithmic basis, dual to the radial and the Hamiltonian vector fields. In the chart $u=s$, $v=sq$ the first form stays logarithmic, while the second becomes $-s^{2-a}dq/(a h(1,q))$; the other chart gives the same bound. We obtain an injection
\[
 \OO(P)\longrightarrow\Omega^1(\log\Delta),\quad
 P=9H-\sum_{m_X\ge3}(m_X-2)E_X ,
\]
and Bogomolov--Sommese vanishing \cite[Cor.~6.9]{EV92}, see also \cite[(7.1)]{GKKP}, forces $\kappa(P)\le1$.

We subtract from $P$ the strict transforms of the lines with weights $y_i$, and then the remaining effective exceptional part. This gives $P'=(9-Y)H-\sum b_XE_X$, where the $b_X$ are the positive parts in \eqn{4}. If \eqn{4} failed, then for multiples $j$ of a common denominator we would have
\[
 h^0(jP')\ge\binom{j(9-Y)+2}{2}-\sum_X\binom{jb_X+1}{2},
\]
whose quadratic coefficient in $j$ is positive. Since $P-P'$ is effective over $\Q$, this would give $\kappa(P)=2$, a contradiction.

\tagt{The basic counts.} Put $W=\sum_X\binom{m_X-2}{2}$. The following identities will be used throughout the paper. Counting pairs of lines gives $\sum_X\binom{m_X}2=\binom{19}2=171$, and the weight is $\sum_X(m_X-1)=98+\nu$. Since
\[
 (m-2)^2=\tbinom{m-2}2+\tbinom m2-(m-1),\qquad
 m=\tbinom{m-2}2-\tbinom m2+3(m-1),
\]
summing over the vertices gives
\[
 \sum_X(m_X-2)^2=73-\nu+W,\qquad \sum_Lr_L=\sum_Xm_X=123+3\nu+W.
\]
On a single line $L$, the other $18$ lines are distributed among its $r_L$ vertices, so
\[
 \sum_{X\in L}(m_X-1)=18,\qquad \sum_{X\in L}(m_X-2)=18-r_L\ge9.
\]

\tagt{The universal bound.} With $y_i=0$, inequality \eqn{4} gives $W\ge8+\nu$, while $r_L\le9$ gives $W\le48-3\nu$. Hence $\nu\le10$, and in the case of equality all lines have exactly nine vertices.
\section{Defects one to four}\label{sec:small}

For $\nu\le4$ the enumeration of Section~\ref{sec:census} ends with a few lattices of $19$ lines: four at defect one, three at defect two, ten at defect three and fourteen at defect four. We exclude each of them by hand where a short argument exists, and in all cases by an exact two-parameter reconstruction (\os{14}, \os{15}). Along the way we prove the exact sequence of a pencil (Lemma~\ref{lem:pencil}) and a bound on the multiplicity at defect ten (\os{12}), which are used later.

\unit{The four cases of defect one}{11}\label{os9}
In each record the labels $A,\dots,S$ correspond in order to the indices $0,\dots,18$, a string of letters denotes a block, and a triple inside a block expresses a concurrence. We use the order of \texttt{b99/D19.g6}; the complete lists are also in the file \texttt{terminal.txt}.

\tagt{The first two types.} In each of them the three large blocks meet pairwise in a line, and the three lines are distinct. The centres therefore form a triangle, since if they were collinear all three sides would coincide. Taking the sides as coordinate axes, we write the proper lines of the three pencils in coordinates $[u:v:w]$ as $u=x_i v$, $u=y_jw$ and $w=z_kv$, with parameters that are nonzero and distinct within each family. A concurrence of three proper lines then reads $x_i=y_jz_k$, and two independent scalings allow us to normalize one $y$ and one $z$ to one.

\tagt{Type 1.} Take the families $X=ABCD$, $Y=GIKMOQ$, $Z=HJLNPR$. With $y_G=z_H=1$, the incidences give
\[
\begin{aligned}
 x_B&=y_Iz_H=y_Gz_J,& x_C&=y_Gz_L=y_Oz_H,\\
 x_D&=y_Kz_H=y_Gz_P,& x_A&=y_Iz_R=y_Qz_J .
\end{aligned}
\]
Hence $y_I=z_J$, $y_O=z_L$, $y_K=z_P$ and $y_Q=z_R$. But
\[
 x_B=y_Oz_L=y_Kz_P=y_Qz_R=y_O^2=y_K^2=y_Q^2,
\]
which would give three distinct square roots of the same number.

\tagt{Type 2.} Take $X=JMPQS$, $Y=KLNOR$, $Z=CDEFGH$. With $y_K=z_C=1$ we have
\[
 x_P=y_Oz_C=y_Kz_G,\qquad x_S=y_Oz_E=y_Lz_G .
\]
Hence $y_O=z_G$ and $z_E=y_L$. The equality $x_J=y_Kz_E=y_Lz_H$ forces $z_H=z_C$, again impossible.

\tagt{Types 3 and 4.} These two types violate inequality \eqn{4} with the weights $y_i=(9-r_i)/(r_i-1)$. For type 3 we get $Y=32/7$, and the left-hand side of \eqn{4} exceeds the right-hand side by $43/49$; for type 4 the corresponding values are $Y=100/21$ and $344/147$. The check is done with exact fractions from the blocks recorded in the certificate.

Hence none of the four cases allows a critical pair. By \os{2}, this already completes the proof of Terao's conjecture for $19$ lines.

\unit{The three cases of defect two}{12}\label{os10}
\tagt{Type 1.} The blocks $ABCDENO$, $AFKLMQS$ and $AGHIJPR$ have the line $A$ in common. In the dual plane we have three lines concurrent at $A$, with six proper points on each. We pass to a chart in which they are parallel. The longitudinal coordinates of the points on the three parallels can be scaled separately so that every transversal collinearity has the equation $x=y+z$. Indeed, for three fixed distinct abscissae, the determinant is a linear combination of the ordinates with three nonzero coefficients.

Adding the equations of the triples $FGN,HKN,JMN,ILN$, we find that $4x_N$ equals the sum of the coordinates of the eight points $F,K,L,M,G,H,I,J$. The triples $FJO,GMO,IKO,HLO$ give exactly the same sum for $4x_O$. Hence $N=O$, a contradiction, and the type is not realizable.

\begin{lemma}[The sequence of a pencil]\label{lem:pencil}
Let $D$ be an arrangement of $n$ lines, let $M_0$ be a point lying on exactly $m\ge1$ lines of $D$, and assume $n>m$. Call a vertex of $D$ \emph{exterior} if it lies on no line of $D$ through $M_0$. Then there is an exact sequence
\[
 0\longrightarrow\OO(-(n-m))\longrightarrow E_D
 \longrightarrow\I_Z(1-m)\longrightarrow0,
\]
where $Z$ is a finite scheme supported on the exterior vertices. At an exterior vertex $X$ of multiplicity $a$, the scheme $Z$ is the curvilinear scheme of length $a-1$ contained in the line $XM_0$. In particular $\len Z=\sum_{X\ \rm exterior}(m_X-1)$.
\end{lemma}

\begin{proof}
Choose coordinates with $M_0=[0:1:0]$ and let $f$ be the product of the equations of the $n-m$ lines of $D$ not through $M_0$. The derivation $\delta=f\,\partial_y$ is logarithmic along $D$: it kills the equations of the lines through $M_0$, which do not involve $y$, and it maps the equation $g$ of any other line into $(g)$, since $g$ divides $f$. Hence $\delta$ is a section of $E_D(n-m)$. If its zero scheme $Z$ is finite, the Koszul complex gives $0\to\OO\to E_D(n-m)\to\I_Z(c_1(E_D(n-m)))\to0$ with $c_1(E_D(n-m))=1-n+2(n-m)$, and twisting by $-(n-m)$ gives the sequence. It remains to compute $Z$ locally.

Let $X\ne M_0$. After a change of coordinates that fixes $M_0$ and moves to infinity a line through $M_0$ which is not in $D$ and does not contain $X$, the point $X$ lies in the affine chart $z=1$. There $\partial_y$ is the translation along the lines through $M_0$. Choose affine coordinates $(w,v)$ centred at $X$ with $w=y-y(X)$ and $v=x-x(X)$. The lines of $D$ through $X$ not passing through $M_0$ have equations $w-b_iv$; let $h=\prod_i(w-b_iv)$ be their product and $a=\deg h$. Then $f=u\,h$ with $u$ a unit at $X$. If $X$ lies on no line of $D$, then $\delta=u\,\partial_w$ does not vanish at $X$. For a central arrangement with equation $g$ of degree $k$ in two variables, the Euler derivation $R=w\partial_w+v\partial_v$ and the Hamiltonian derivation $T=g_v\partial_w-g_w\partial_v$ form a basis of the logarithmic derivations, by Saito's criterion \cite{Saito80}: the determinant of their coefficients is $-kg$.

If $X$ is not on a line through $M_0$, then $g=h$ and $k=a$, and Cramer's rule gives
\[
 h\,\partial_w=\tfrac1a\,(h_w\,R+v\,T).
\]
The zero scheme of $\delta$ at $X$ is therefore defined by $(h_w,v)=(w^{a-1},v)$: the curvilinear scheme of length $a-1$ in the line $v=0$, which is the line $XM_0$. For $a=1$ this is empty. If $X$ lies on the line $v=0$ through $M_0$, then $g=vh$, $k=a+1$, and
\[
 h\,\partial_w=\tfrac1{a+1}\,(h_w\,R+T),
\]
so $\delta$ does not vanish at $X$. At $M_0$, in the chart $y=1$ with coordinates $(x,z)$, the derivation $\partial_y$ induces $-(x\partial_x+z\partial_z)$, the Euler derivation of the $m$ lines through $M_0$; it belongs to a basis of the logarithmic derivations there (for $m=1$ its coefficient on the basis vector $x\partial_x$, where $x=0$ is the line, is a unit), and $f$ is a unit at $M_0$. Hence $Z$ is as stated. Its length is also $c_2(E_D(n-m))=b(D)-n+1-(n-m)(m-1)$; since every line not through $M_0$ meets each of the $m$ lines through $M_0$ once, this equals $\sum_{X\ \rm exterior}(m_X-1)$.
\end{proof}

\tagt{Type 2.} We choose the centre $M_0$ of the pencil $ABCDEFGH$. For the $11$ lines outside it, Lemma~\ref{lem:pencil} gives
\[
 0\longrightarrow\OO(-11)\longrightarrow E_\A
 \longrightarrow\I_Z(-7)\longrightarrow0.
\]
Here $Z$ consists of the jet of length two at $IJK$ pointing towards $M_0$ and of the double points $NO,MP,LQ$. Twisting by $8$ and using $H^0(\OO(-3))=H^1(\OO(-3))=0$, we see that a section of degree eight exists only if some line contains $Z$; because of the jet, this line passes through $M_0$.

In the dual plane we put $ABCDEFGH$ at infinity, with $A$ the vertical direction and $B$ the horizontal one. The dual lines $IJK,NO,MP,LQ$ would then have to be parallel. We take $LMN$ on $x=0$ and $OPQ$ on $y=0$, and normalize $N=(0,1)$, $O=(1,0)$. From $MP\parallel NO$ we get $M=(0,a)$ and $P=(a,0)$, and the remaining incidences give $I=(a,a)$ and $J=(1,1)$, with $a\ne1$. But then $IJ$ has slope $+1$ and $NO$ has slope $-1$, so they are not parallel.

\tagt{Type 3.} With the same weights as in \os{9} we get $Y=31/7$, and the left-hand side of \eqn{4} exceeds the right-hand side by $171/49$. This completes the case $B=100$.

\unit{The filter for larger defects}{13}\label{os11}
For $\nu=3,4$ the same induction can be used. We describe the more restrictive variants used in the code, so that the lists can be reproduced exactly. No additional geometric premises are introduced.

\tagt{At 12.} For $B=102$, the bound on $R$ from \os{4} is nine at $X_{12}=27$. In the case of a conjugate restriction which gets stuck at $13$, let $c$ be the smallest number of terms of the list of block sizes at $12$, completed with enough values two and ordered decreasingly, whose sum is at least $12$. The cost of the addition is at least $c$, because all $12$ old lines must be covered. If at $13$ there is an eligible vertex of order six, we require at least three blocks of order at least four at $12$ and $b_{12}+c\le B-52$. Otherwise we require two such blocks and $b_{12}+c\le B-54$. Any restriction that passes the blocking test already at $12$ is kept separately.

\tagt{Choice of a maximal line.} In the accelerated variant, among all deletions of maximal degree we may choose one with minimal fingerprint of the parent. In another variant we first maximize, among the same lines $i$, the number
\[
 s_i=\sum_{X\in i,\ m_X\ge3}m_X^2
\]
and then minimize the fingerprint of the parent. In case of equality we keep all possibilities. Both $s_i$ and the fingerprint are invariant under relabelling. A choice always exists, and \eqn{2} holds for each of the parents compared. The fact that a child may be produced by this rule in a different order from the one in which a deletion is checked does not change the induction of \os{7}.

\tagt{Implementations.} The basic variant uses two rounds of fingerprinting, the accelerated ones three. For $B=101$ the switch to the score is made when building level $15$. For $B=102$ we use the minimal fingerprint at level $13$, and from level $14$ onwards the criterion with the score. The replay file specifies the choice for each transition. A smaller list with three rounds may come from avoiding some collisions. In all variants the membership criterion is only a necessary condition.

\unit{A restriction at the upper end}{14}\label{os12}
\begin{proposition}\label{prop:nu10m5}
If $\nu=10$, the maximal multiplicity is at most five. Moreover, every additional invariant line of $\theta$ contains exactly five old vertices and meets the arrangement only at them.
\end{proposition}

\tagt{Proof.} By \os{8}, at $\nu=10$ we have $P^2=0$, $P\cdot H=9$, and $r_L=9$ for all lines. We first show that $P\cdot C\ge0$ for the strict transform $C$ of any line. Otherwise $P-\varepsilon C$ would have strictly positive square and positive degree for a small rational $\varepsilon>0$. By Riemann--Roch on the surface such a divisor is big, since the $H^2$ term vanishes for large multiples by the negative degree of the Serre dual; this would make $P$ big as well, contradicting $\kappa(P)\le1$.

Next, if $C$ is an additional invariant line of the field, then $P\cdot C=0$. Indeed, for the enlarged arrangement, after also blowing up the old double points on $C$, the class in the proof of \eqn{4} becomes $P+C$, where $P$ is pulled back and $C$ is the strict transform. If $P\cdot C>0$, the class $P+\varepsilon C$ would be big, hence so would $P+C$, a contradiction. Since on every old line the nine zeros of the field are exactly the vertices, the invariant line $C$ meets all old lines at vertices. We have $\sum_{X\in C}m_X=19$ and $\sum_{X\in C}(m_X-2)=9$, so $C$ contains exactly five old vertices.

Now take a centre $M$ of order $m\ge6$ and put $d'=9-m$. Lemma~\ref{lem:pencil}, applied to the pencil of $M$ and twisted by $8$, gives a curve $R$ of degree $d'$ through the exterior scheme. Outside the pencil and the arrangement, its equation is the exterior product of $\theta$ with the field of the pencil, so it expresses the fact that the direction of $\theta$ points towards $M$. On an exterior line, at a general point, the first arrow of the sequence gives a nonzero normal logarithmic direction, while $\theta$ induces a nonzero tangent vector; hence no exterior line is a component of $R$. Each exterior line sees exactly $d'$ distinct exterior vertices, all of which lie on $R$, so all its intersections with $R$ are simple. Consequently $R$ is reduced and contains no line of the arrangement through $M$, since such a line would meet every exterior line at a vertex that is not exterior.

The exterior excess $e=\sum_{X\ {\rm exterior}}(m_X-2)$ equals $45-(m-2)-m(11-m)=(m-6)^2+11$. Each linear component of $R$ through $M$ is invariant and, by the previous paragraph, covers the exterior excess $9-(m-2)=d'+2$. After removing the $a$ such components, the polar of the reduced remainder with respect to $M$ has no common component with it, since we are in characteristic zero. At each uncovered exterior point, the intersection with the polar has length at least $m_X-2$; this is seen by restricting the equation and its derivative to the line $MX$. By B\'ezout,
\[
 0\le e-a(d'+2)\le(d'-a)(d'-a-1),
\]
where, if the remainder is constant, the remaining excess must be zero. For $m=6,7,8$ we have $(d',e)=(3,11),(2,12),(1,15)$, and no value $0\le a\le d'$ satisfies these inequalities. \hfill$\square$

\unit{The ten cases of defect three}{15}\label{os13}
We use the order of \texttt{b101/V19.g6} in the ancillary files. The table records the stages after the deletion checks and after the geometric filter.
\begin{center}\small
\begin{tabular}{r r r r r r}
\toprule
$d$&entries&retained&$d$&entries&retained\\\midrule
12&711\,910&222\,181&16&69\,674&17\,631\\
13&3\,314\,703&349\,761&17&3\,399&3\,007\\
14&924\,700&462\,635&18&104&103\\
15&135\,356&78\,091&19&10&10\\\bottomrule
\end{tabular}
\end{center}

\tagt{Type 1.} The centres $ABEFGHS$, $BCINOPR$, $ACJKLMQ$ form a triangle with sides $A,B,C$. We parametrize the other lines by $u=x_i v$, $v=y_j w$, $u=z_kw$. The triples $KOS,EKR,EOQ$ give
\[
 z_K=x_Sy_O=x_Ey_R,\qquad z_Q=x_Ey_O,\qquad
 x_E^2=x_S z_Q/y_R.
\]
The triples $LPS,HLR,HPQ$, and then $MNS,GMR,GNQ$, give the same square for $x_H$ and $x_G$. Three distinct values are impossible.

\tagt{Type 2.} The centres $ABEFGHQ$, $ACIKMOR$, $ADJLNPS$ lie on $A$. With $A$ at infinity we take the three families of parallels $u=x_i$, $v=y_j$, $u+v=z_k$. From $BIJ,BOP,JOQ,IPQ$ we get
\[
 x_B+y_I=z_J=x_Q+y_O,\qquad x_B+y_O=z_P=x_Q+y_I.
\]
Adding, $2x_B=2x_Q$, a contradiction.

\tagt{Types 3 and 4.} In the dual plane we put $ABCDEFGH$ at infinity, with $A$ vertical and $B$ horizontal. As in \os{10}, the jet at $IJK$ forces all exterior lines to be parallel to $IJ$.

For type 3 these are $IJK,LQ,MS,NR,OP$. From $BLMN,AQRS$ we take $LMN$ on $y=0$ and $QRS$ on $x=0$, with $L=(1,0)$, $Q=(0,1)$. If $M=(a,0)$, then $MS\parallel LQ$ gives $S=(0,a)$. The blocks $AIM,BIS,AJL,BJQ$ give $I=(a,a)$, $J=(1,1)$, which is impossible.

For type 4 these are $IJK,LM,NQ,OP,RS$. From $AMNO,BOQS$ we normalize $O=(0,0)$, $N=(0,1)$, $Q=(1,0)$. Then $P=(a,-a)$ with $a\ne0$. From $AJQ,BJP,AKP,BKN$ we obtain $J=(1,-a)$, $K=(a,1)$. The condition $JK\parallel NQ$ would give $1-a=1+a$.

\tagt{Types 5--10.} With the weights of \os{9}, the differences in \eqn{4} are, in order,
$97/49$, $92/49$, $4$, $155/49$, $155/49$, $500/147$. All are positive.

\unit{Defect four and a test with two parameters}{16}\label{os14}
For $B=102$ the results are given below. At the transition from $14$ to $15$ lines, $1\,710\,156\,615$ partitions were examined before the selection by score and deletions. A partition represents a local attempt at an extension, so the number of distinct classes that reach the geometric filter is much smaller.
\begin{center}\small
\begin{tabular}{r r r r r r}
\toprule
$d$&entries&retained&$d$&entries&retained\\\midrule
12&1\,108\,384&342\,798&16&204\,719&76\,103\\
13&7\,409\,500&1\,288\,211&17&16\,033&15\,513\\
14&4\,048\,589&3\,608\,403&18&345&343\\
15&871\,629&716\,628&19&14&14\\\bottomrule
\end{tabular}
\end{center}

\tagt{The test.} On the final list we repeat the construction of \os{6}, now allowing two successive free choices on lines, with parameters $u,v$. We work with vectors in $\Q[u,v]^3$ and simplify by the common divisor at each step. On the valid domain, two vectors that have to be joined are projectively distinct and two distinct lines have a well-defined intersection, so no simplification eliminates a realization; the parameter value omitted at infinity would reproduce a point already present. For each triple $I$ of points we denote by $p_I$ the determinant obtained, and we impose $p_I=0$ for the prescribed collinearities and $p_J\ne0$ for all other triples.

In \texttt{pairs19.py}, a $p_J$ that vanishes identically means impossibility. Otherwise, for each nonzero equation, we repeatedly divide by its greatest common divisor with some $p_J$, as long as this divisor is not constant; the polynomials removed cannot vanish on a realization. If a nonzero constant remains, the case is closed. If necessary, we compute a Gr\"obner basis over $\Q$ of the ideal of the reduced equations, and the basis $\{1\}$ is also a certificate of impossibility.

\tagt{The stronger result.} For $99\le B\le102$, every incidence type of $19$ lines that is realizable over $\CC$ and satisfies $m\le8$, $r_L\le9$ and \eqn{1} on all subfamilies of at least $12$ lines has a single class of labelled realizations up to projectivities and field automorphisms. Indeed, a non-conjugate pair satisfying only these conditions would pass through the same induction of \oss37 and \os{11}, whereas all final types are impossible by the certificates below. In particular, together with \oss12, we obtain GST for $B\le102$, that is, for $\nu\le4$.

\unit{The terminal certificates with two parameters}{17}\label{os15}
For $B=102$ the table gives the ordered frame, which is sent to $e_1,e_2,e_3,(1,1,1)$, and the two parametrized points. The notation $M(FS)$ means that $M$ has coordinates $F+uS$ at the first free step, and $F+vS$ at the second. In the last column, an equation followed by a list of inequations indicates exactly the simplifications that leave a nonzero constant; repetitions are intentional. The remaining steps, including the pairs of lines intersected and the reduced equations in the Gr\"obner cases, are in \texttt{main/pairs102.log}.
\begin{center}\small
\begin{tabular}{r l l l}
\toprule
no.&frame&choices&contradiction\\\midrule
1&$FGRS$&$M(FS),I(BO)$&$ABE$ via $ABH$\\
2&$PQEG$&$A(EF),J(AH)$&$GIQ$ nonzero constant\\
3&$RSFG$&$C(RS),K(FR)$&unit ideal\\
4&$SQEG$&$C(QS),F(ES)$&$BEO$ via $ABE,AFO$\\
5&$ABHJ$&$C(AB),D(AB)$&$BHK$ forced collinear\\
6&$ABHJ$&$C(AB),D(AB)$&$AHN$ via $ABI$\\
7&$HNOP$&$R(HO),S(HN)$&$BDH$ via $ABI$\\
8&$KLMN$&$G(LM),O(AG)$&$QRS$ via $ABC,ABE,ABF,ACD$\\
9&$SEGI$&$F(ES),H(CE)$&unit ideal\\
10&$QRGH$&$I(AG),J(IR)$&$EGM$ via $ABC,ABC,ABE,ABJ$\\
11&$QRCF$&$D(CR),G(FQ)$&$BKR$ via $ABD,ABH$\\
12&$QRCF$&$D(CR),H(CF)$&$LOR$ via $ABC,AFI$\\
13&$QRCD$&$K(CD),H(KQ)$&$ANO$ forced collinear\\
14&$QRAC$&$L(CR),I(AL)$&$GIR$ via $ABC,ABD,GHI$\\\bottomrule
\end{tabular}
\end{center}

For the first three defects, \texttt{main/pairs19.log} gives a second closure of the $17$ cases treated by hand in \os{9}, \os{10} and \os{13}. Conversely, five of the fourteen rows above also admit a short hand argument: with the weights of \os{9}, rows $10$--$14$ violate \eqn{4}, with differences $180/49$, $228/49$, $228/49$, $634/147$ and $634/147$ (see \texttt{terminal.txt}). Over all $31$ final rows for $99\le B\le102$, the $14$ rows of the table included, there are $25$ reductions to a nonzero constant, three forced additional collinearities and three unit ideals. The test was carried out with exact polynomials, without sampling the parameters.

\tagt{How to check a row.} In row 1 the computation gives $p_{ABE}\ne0$ as a polynomial and $p_{ABE}\mid p_{ABH}$ in $\Q[u,v]$, although $p_{ABE}$ must vanish while $p_{ABH}$ must be nonzero. In the general case with several inequations in the table, their product is divisible by the polynomial of the equation, with the indicated repetitions. For the unit ideal one checks the basis directly on the equations recorded in the log.
\section{Simultaneous deletions}\label{sec:del}

For $\nu\ge5$ a direct enumeration from twelve lines is too large. We therefore first show that a critical pair can be reduced by several deletions of cost nine. Such deletions preserve the length $\eta=\nu$ of the zero scheme, so they lead to smaller families with the same defect, which can be generated from the lists already computed. For $m\le6$ and $\nu\le7$ we obtain four such deletions (\pg{21}).

\unit{Simultaneous deletions for the remaining defects}{18}\label{del}
\begin{proposition}\label{prop:del}
In a critical pair we can successively delete $q$ lines, each of them having nine vertices at the moment of its deletion, with the following guaranteed values of $q$.
\begin{center}\normalfont\small
\begin{tabular}{c r r r r r r}
\toprule
$\nu$&5&6&7&8&9&10\\
guaranteed $q$&1&2&3&3&4&4\\
$(19-q,b_{19-q})$&$(18,94)$&$(17,86)$&$(16,78)$&$(16,79)$&$(15,71)$&$(15,72)$\\
\bottomrule
\end{tabular}
\end{center}
\end{proposition}
Here $b_{19-q}$ is the weight of the remaining family. In particular, on this family the zero scheme of the section still has length $\nu$. These are necessary conditions only; at these defects we draw no conclusion about rigidity.

\tagt{Proof.} Let $\mathcal N$ be the set of lines with nine vertices, $a=|\mathcal N|$, $t_j$ the number of vertices of order $j$, and $S=\sum(9-r_i)=48-3\nu-W$ the total \emph{deficit}. For a set $J$ of lines we have the identity
\[
 b(\A\setminus J)=B-\sum_{i\in J}r_i+
 \#\{X:\text{all lines through } X\text{ are in }J\}.
\]
Indeed, at each vertex we lose one unit for each deleted line through it, with a correction of one when all its lines disappear. It is therefore enough to find $q$ elements of $\mathcal N$ that do not contain all the lines through any vertex; any order of deletion then produces deletions of cost nine.

Put $\delta=\sum_{m_X\ge4}\binom{m_X-3}{2}$. By counting, $t_2=3W+3\nu-48-\delta$ and $a\ge19-S$. Taking equal weights $y$ with $0\le y\le1/3$ in \eqn{4}, all positive parts can be omitted, and after expanding we obtain
\[
 W-8-\nu-2Sy+(104+3\nu+W-4t_2)y^2\ge0. \tag{5}
\]
At $y=1/8$ this gives $81W\ge1176+13\nu+4t_2$, hence $W\ge16$ for $\nu\ge5$, and $a\ge2$. For $\nu\ge7$ we use $\delta<W$, hence $t_2\ge 2W+3\nu-47$. With $y=1/11$ we find $136W\ge1732+64\nu$, hence $W\ge17$.

Let $d_i$ be the number of double points on a line $i\in\mathcal N$. Since the $18$ other lines are divided into nine groups by the vertices of $i$, we have $d_i=\sum_{X\in i,\ m_X\ge4}(m_X-3)$. For $\nu\ge5$ this already gives one deletion, since $a\ge2$. If no pair in $\mathcal N$ could be deleted, all intersections inside $\mathcal N$ would be double points, and each vertex of order at least three would contain at most one line of $\mathcal N$. For $\nu\ge6$ we would then have $a\ge5$ and
\[
 a(a-1)\le\sum_{\mathcal N}d_i\le W-\delta\le W\le a+11,
\]
which is impossible.

\unit{Three and four deletions}{19}
On $\mathcal N$ we join two lines by an edge when they meet at a \emph{non-double} point. If three lines cannot be deleted, each triangle of this graph is a complete triple vertex, that is, a vertex of order three whose lines are exactly the three vertices of the triangle; in particular, two triangles cannot share an edge. Such a graph on $a\ge4$ vertices has at most $\lfloor a^2/4\rfloor$ edges. In the absence of triangles this is Mantel's theorem. If there is a triangle, each vertex outside it has at most one neighbour in it, so we may remove the triangle together with at most $a$ edges and apply induction for $a\ge7$; for $a=4,5,6$ the remaining graph has at most $0,1,3$ edges.

For $\nu\ge7$ we have $a\ge9$, and each vertex of order at least four contains at most two elements of $\mathcal N$, since three of them could be deleted. Consequently
\[
 a(a-1)-2\lfloor a^2/4\rfloor\le\sum_{\mathcal N}d_i\le2(W-\delta)\le2(a+8).
\]
Only the case $a=9$, $W=17$, $\nu=7$, $\delta\le1$ survives, and then the other ten lines have eight vertices each. There are at least $16$ double points internal to $\mathcal N$, and among the $t_2=24-\delta$ double points at least $24-\delta-2(17-\delta)+16\ge6$ lie on two lines outside $\mathcal N$. On the other hand, omitting the positive parts in \eqn{4} (which can only increase the right-hand side) and expanding, we have
\[
 W-8-\nu\ge 2\sum_i(9-r_i)y_i-\sum_i(r_i-1)y_i^2
             +\sum_{ij\ {\rm double}}(y_i+y_j)^2 .
\]
With weights zero on $\mathcal N$ and $1/6$ on the remaining lines this would give $2\ge20/6-(70-24)/36>2$, a contradiction. This proves the existence of the three deletions.

\tagt{Four deletions at $\nu\ge9$.} If $W=8+\nu$, then $S=0$ by \eqn{5} for small $y$; otherwise $S\le39-4\nu\le3$. In both cases $a\ge16$. We now consider the graph of \emph{double points} internal to $\mathcal N$, with $e$ edges and degrees $g_i$. We have $g_i\le d_i\le7$: the $18$ other lines are distributed among the nine vertices of $i$, each of which covers at most seven of them, so $d_i+7(9-d_i)\ge18$. After deleting $i$ there remain $l_i=a-1-g_i$ former lines of $\mathcal N$ which still have nine vertices. If four lines cannot be deleted, then three further deletions are impossible among these $l_i$ lines, so by the argument with triangles there are at least $\lceil l_i(l_i-2)/4\rceil$ double points among them. Some of these are new, created at triple points through $i$; summed over $i$, they contribute at most $3t_3$.

\unit{The certificate for four deletions}{20}
Let $T$ be the number of triangles of the graph of double points. An old edge $jk$ remains among the $l_i$ lines exactly when $i$ does not belong to the union of the open neighbourhoods of $j$ and $k$, a union which contains $j$ and $k$ themselves. Summing over $i$, the total number of occurrences of old edges is therefore
\[
 ae-\sum_i g_i^2+3T
 \ \le\ (a-1)e-\tfrac12\sum_i g_i^2,
\]
because $3T\le\sum_i\binom{g_i}{2}$. If four deletions were not possible, we would need
\[
 \sum_i f_a(g_i)\le 2(a-1)e+6t_3,\qquad
 f_a(g)=2\left\lceil\frac{(a-1-g)(a-3-g)}4\right\rceil+g^2.
\]
The function $f_a$ is discretely convex on $0,\ldots,7$, as one checks on the successive differences. Write $2e=pa+r$ with $0\le r<a$. For a fixed sum of the degrees, bringing together two degrees that differ by at least two does not increase $\sum_if_a(g_i)$. Hence
\[
 (a-r)f_a(p)+rf_a(p+1)-2(a-1)e-6t_3\le0. \tag{6}
\]

The short program \texttt{research\_audit/root/degree.py} enumerates all numerical possibilities in integer arithmetic; instead of the convexity bound it minimizes $\sum_if_a(g_i)$ exactly over all degree sequences, which gives the same minima. For all nonnegative $t_4,\ldots,t_8$ with $\sum_{j\ge4}\binom{j-1}2t_j\le73-\nu$, the difference gives $t_3$, and then $t_2=B-\sum_{j\ge3}(j-1)t_j$. We keep $t_2,S\ge0$ and $W\ge8+\nu$, with $S=0$ in the case of equality. We let $19-S\le a\le19$ and $0\le e\le\min(t_2,\lfloor7a/2\rfloor)$. The results for the left-hand side of \eqn{6} are
\begin{center}
\begin{tabular}{r r r l}
\toprule
$\nu$ & tests & minimum & $(t_2,t_3,t_4,t_5,\dots,t_8\,;\,a,e)$ at the minimum\\\midrule
9&7\,510&4&$(33,10,18,0,0,0,0\,;\,16,33)$\\
10&687&578&$(36,9,18,0,0,0,0\,;\,19,36)$\\\bottomrule
\end{tabular}
\end{center}
Both minima are strictly positive, contradicting \eqn{6}. \hfill$\square$

\tagt{Meaning of the reduction.} After these deletions we still have $\eta=\nu$. In the subsequent computations one may therefore first look for the restrictions with the precise weight given in the table, and then for their extensions of cost nine. Passing from such a restriction to all compatible extensions remains a separate stage of the problem.

\unit{A further reduction when \texorpdfstring{$m\le6$}{m <= 6}}{21}
\begin{proposition}\label{prop:four}
If $m\le6$ and $\nu=5,6,7$, a critical pair admits \emph{four} consecutive deletions of cost nine. Consequently one reaches $15$ lines of weight $67$, $68$, $69$ respectively.
\end{proposition}

The proof reuses only intermediate lists from the computation for $B=102$.

\tagt{Transfer of lists.} Let $q$ be the maximal length of a sequence of deletions of cost nine. Suppose $q\le3$, and consider any sequence that gets stuck after $j\ge\nu-4$ steps, that is, such that the remaining family $D$ has no line with nine vertices. By Proposition~\ref{prop:del}, a sequence of maximal length has this property. For the remaining family we have $d=19-j$ and $R(D)\le8$, and therefore
\[
 b(D)+(19-d)R(D)\le B-9j+8j\le102.
\]
Moreover, all subfamilies of $D$ satisfy \eqn{1} with the value $102$ in place of $B$, since $B\ge102$.

No restriction of $D$ to at least $12$ lines can be conjugate. Indeed, at $13$ or more lines a blocked missing line would need a single anchor carrying at least six old lines, which is impossible after the addition when $m\le6$. At $12$ lines, each of the at least four lines missing from $D$ would require, in case of blocking, a distinct anchor of order five, since its cost in $D$ is at most eight; but four such vertices would involve at least $20-6=14$ lines. Therefore a conjugation would extend up to $D$, and then to the complete arrangement by \os{3}. Consequently the covering induction of \os{7} applies to $D$ with budget $102$, including the deletion tests: $D$ appears in the lists computed for $B=102$. The existence of a completion of weight $102$ is not needed for this conclusion.

\tagt{The supplementary filter.} In the lists \texttt{b102/Vd.g6} we select the families with $m\le6$, $R\le8$ and the weights below, and apply the reconstruction with at most two parameters, keeping all uncertain cases.
\begin{center}\small
\begin{tabular}{r r r r r}
\toprule
$d$&weight&entries&impossible&retained\\\midrule
18&94&3&3&0\\
17&85&19&18&1\\
17&86&12&12&0\\
16&76&69&68&1\\
16&77&282&274&8\\
16&78&869&869&0\\\bottomrule
\end{tabular}
\end{center}

\unit{Control of all deletions of cost nine}{22}
In \texttt{bivar.py} we first cancel the factors that occur in the determinants required to be nonzero. An equation reduced to a nonzero constant, an identically satisfied additional collinearity, an identically degenerate construction, or the unit ideal excludes every realization. The same holds if the ideal of the reduced equations contains a factor of a determinant that is required to be nonzero, which is checked by reduction modulo the Gr\"obner basis. All other cases are kept. The table of \pg{21} has $1\,254$ entries in total; positions are counted starting from one, and the complete lists are recorded in \texttt{max16.log}, \texttt{max17.log} and \texttt{max18.log}.

\tagt{At $\nu=5$.} A maximal sequence of length one is excluded by the first row of the table. If $q=2$, then after the first deletion every deletion of cost nine would produce the type $9934$ of the list at $17$ lines, which has $17$ blocks of order four, no other blocks, and all $r_i=8$. Reinserting the second deleted line divides the $17$ old lines into nine groups, so there is at least one singleton and at least one anchor. The old line in the singleton now has nine vertices, and deleting it preserves the triple or quintuple point newly formed at the anchor; so this deletion of cost nine cannot produce the type $9934$, a contradiction.

If $q=3$, after two deletions every deletion of cost nine would give the type $59077$ at $16$. From it, none of the $7\,268$ partitions of cost nine passes the test of all these deletions.

\tagt{At $\nu=6$.} We know $q\ge2$, and the row of weight $86$ shows that no sequence of length two gets stuck. If $q=3$, we rebuild from the eight possibilities of weight $77$. At $17$ and $18$ lines we require every deletion of cost nine to give a parent in the previous list, because the sequence so begun can be continued to three steps.

At $19$ lines we test the deletion of a line $i$ of cost nine \emph{only} if another line of cost nine meets it at a non-double vertex, since exactly then the second step can also be made; we assume nothing about a branch that gets stuck after one step. Every sequence of length three is also covered in the reverse direction.

In \texttt{maximal.cpp} we use six rounds of fingerprinting, with elimination only on absence, as in \os{6}. At the transitions to $17$, $18$, $19$ we have $56\,911$, $160\,772$, $705\,081$ partitions respectively, and $51$, $524$, $576$ classes after the filters and canonization. All $576$ receive the verdict \textbf{E} in \texttt{direct.cpp}.

\tagt{At $\nu=7$.} We know $q\ge3$, and the last row of the table excludes $q=3$. This completes the proof of Proposition~\ref{prop:four}. \hfill$\square$
\section{Defects five and six when \texorpdfstring{$m\le6$}{m <= 6}}\label{sec:fivesix}

In this section $\nu\in\{5,6\}$ and $m\le6$. Proposition~\ref{prop:four} shows that the critical arrangement can be reached from a family of $15$ lines by additions of cost nine. We enumerate these families level by level, taking into account the subfamilies at which a sequence of deletions of cost nine may stop; those are transferred from the lists already computed for $B=102$.

\unit{Deletions at fixed defect}{23}\label{os16}
We look for subfamilies of $d$ lines of weight
\[
  w_\nu(d)=9d-73+\nu.
\]
Among the restrictions of a hypothetical critical arrangement of weight $98+\nu$, these are exactly the subfamilies that can be reached by deleting only lines that have nine vertices at the moment of deletion. Indeed, the total weight lost is $9(19-d)$ if and only if every deletion costs nine, and this does not depend on the order of the deletions.

\tagt{Conjugacy.} No restriction to at least $13$ lines can be conjugate. From $14$ lines upwards this is \os{3}. At $13$ lines, blocking would require an anchor of order at least five for each of the six missing lines; since $m\le6$, each admitted anchor has order five and receives a single line, and six such vertices would involve at least $30-\binom62=15$ lines. At $12$ lines, conjugacy is possible only if the restriction is already blocked. In particular
\[
  \sum_{X:\,m_X\ge4}(6-m_X)\ \ge7
\]
for the multiplicities taken at $12$ lines, which requires at least four such vertices.

\tagt{Where we start.} At $d=12$ we enumerate directly the families with $X_{12}=31-\nu$, at most nine vertices on each line, and multiplicities at most six. At the following levels the list has two sources. First, the parents from the previous level are extended by a new line of cost nine. Second, we add all possible families with $R\le8$, at which a sequence of deletions of cost nine would stop. A computation starting only from the list at $12$ lines would miss the second source.

\tagt{The stopped cases.} Write $d_0=23-\nu$. For $13\le d\le d_0$, a stopped family $D$ satisfies
\[
 b(D)+(19-d)R(D)\le9d-73+\nu+8(19-d)\le102.
\]
We show that such a family must appear in the list \texttt{b102/Vd.g6}. This is a statement about the algorithm: the weight of the complete arrangement may be larger than $102$.

\unit{Transfer and control of the branches}{24}\label{os17}
On all subfamilies of $D$, inequality \eqn{1} remains valid with budget $102$, and $R\le8$. We repeat the induction of \os{7} only on the restrictions of $D$ that are admissible for $102$. At the levels from $13$ lines upwards, a restriction of an actual critical pair is never conjugate, by \os{16}, so it never receives the verdict \textbf{R}; discarding cases by rigidity at these levels is therefore legitimate.

Level $12$ requires more care. If a subfamily $C$ of $D$ with $12$ lines is conjugate, every line of $D\setminus C$ has at most one anchor in $C$, since otherwise the conjugacy would extend to $13$ lines. The cost of such a line is at most eight and $m\le6$, so the anchor has order five and the cost is exactly eight; this remains true in any order of addition within $D$. Hence
\[
 b(C)=b(D)-8(d-12)=23+d+\nu\le46.
\]
But $C$ has at least four vertices of order at least four, so in the notation of \os{11} we have $c\le3$ and $b(C)+c\le49$, and the filter \texttt{strong.py} keeps such a family. All the selection rules are therefore justified in this application as well. The program \texttt{seed.cpp} extracts from the list computed at $B=102$ the families with the required weight, $R\le8$ and $m\le6$.

\tagt{After $d_0$.} For $d>d_0$ we require that the family still allows $d-d_0$ deletions of cost nine. At $19$ lines this condition is necessary, because there is a sequence of length at least $\nu-4$, as we proved in \pg{21} for the defects $5$, $6$ and $7$. A line of cost nine is \emph{eligible} for the parent test only when such a sequence can be started with it. The finite test in \texttt{tail.cpp} uses the characterization of simultaneous deletions by the absence of a vertex all of whose lines are deleted, double points included. In particular, at $\nu=6$ and $d=19$ we require the tested line to meet another line with nine vertices at a non-double point.

For $d\le d_0+1$ all deletions of cost nine are eligible. In all variants we choose the maximal score, and then the minimal fingerprint, only among the eligible deletions. The computation uses five rounds of fingerprinting instead of three, and the realization filter is applied before or after canonization, with the same justifications.

\unit{How two deletions are combined}{25}\label{os18}
The basic implementation \texttt{corelong.cpp} runs through the partitions of \os{6}. The following variant shortens the computation at the levels $d\le d_0+1$. We start from a parent $D$ with $n=d-1$ lines, to which we want to add a line $L$ with nine vertices. Let $i$ be a line that already has nine vertices in $D$. Then $L$ meets $i$ at an old vertex, since otherwise $i$ would acquire ten vertices. Consequently the families
\[
 K=D\setminus\{i\},\qquad T=K\cup\{L\}
\]
have the property that $T$ is a parent in the same list and that $L$ has nine vertices in $T$; it is essential here that both deletions at level $d$ are eligible.

For each parent $T$ and each possible label of $L$ we compute on $T-L$ the five rounds of \os{6}, recording also the individual values on the lines. If these values are distinct, their order identifies the labels in any isomorphic copy of $K$. We then record the fingerprint and the partition of $K$ induced by $L$, written in this order: group zero lists the singleton labels, and the other groups are the anchors. Four bits per label and at most $16$ labels suffice.

In \texttt{fuse.cpp} we look for a line $i$ for which all values on $K$ are distinct and the corresponding list has fewer than $500$ entries; if there is none, we use the usual enumeration. Otherwise we run through all partitions recorded for the fingerprint of $K$ and place $i$ in turn into each of the nine groups, including each singleton taken separately ($i$ cannot form a tenth group). We check the blocks on $D$, the multiplicity cap and saturation, and then apply the usual score and membership tests.

We call a family \emph{necessary} if it is a restriction of a critical pair of the kind under study; only such families must not be lost. For a necessary child, the copy of $T$ appears in the list and the isomorphism respects the order of the distinct values, so the correct partition appears as well. Coincidences of fingerprints can only introduce additional candidates, and when individual values coincide the algorithm draws no conclusion about the identity of the labels.

\unit{Results for the defects five and six}{26}\label{os19}
The table covers the cases with $m\le6$. We denote by $I_d$ the number of cases coming from the list at $12$ lines or from an addition of cost nine, after the realization test and deduplication, and by $O_d$ the number of stopped cases taken over from the budget $102$. The list $V_d$ used at the next step has $I_d+O_d$ rows.
\begin{center}\small
\begin{tabular}{r rrr rrr}
\toprule
&\multicolumn{3}{c}{$\nu=5$}&\multicolumn{3}{c}{$\nu=6$}\\
$d$&$I_d$&$O_d$&$V_d$&$I_d$&$O_d$&$V_d$\\\midrule
12&0&0&0&33&0&33\\
13&0&115&115&253&1\,349&1\,602\\
14&2\,849&2\,894&5\,743&52\,160&17\,401&69\,561\\
15&55\,582&2\,391&57\,973&764\,341&7\,990&772\,331\\
16&125\,108&69&125\,177&1\,715\,118&282&1\,715\,400\\
17&21\,856&19&21\,875&222\,079&12&222\,091\\
18&373&3&376&1\,240&0&1\,240\\
19&36&0&36&39&0&39\\
\bottomrule
\end{tabular}
\end{center}
At $\nu=5$ the $106$ initial classes are impossible, so without the stopped families the computation would end prematurely. At $19$ lines there are $38$ classes before the geometric test, two of which are eliminated immediately. At $\nu=6$ the one-parameter filter precedes canonization at the last level: of the $54$ records, ten are impossible and the remaining $44$ give $39$ classes.

\tagt{The two-parameter test.} We apply \os{14} to all $75$ classes. In the reconstruction order of \texttt{pairs19.py}, the results are
\begin{center}\small
\begin{tabular}{c r r r r}
\toprule
$\nu$&constant&forced collinearity&unit ideal&inequation in the ideal\\\midrule
5&31&4&1&0\\
6&27&8&3&1\\\bottomrule
\end{tabular}
\end{center}
The last entry is case $38$ at defect six: the Gr\"obner basis of the simplified equations reduces to zero the determinant $ABG$, which is required to be nonzero. Another choice of frame, in \texttt{rev38.py}, forces the same collinearity identically. Therefore none of the classes is realized, and the defects five and six are excluded for $m\le6$. Higher multiplicities are treated in Section~\ref{sec:polar}.

\unit{Implementation details and coverage}{27}\label{os20}
At defect five we use the direct partitions. At defect six, after level $15$, we combine parents up to and including level $18$, and then use the direct partitions with the test on the length of the sequence. The fast variant \texttt{quick.cpp} tries only the first $32$ admissible frames, and all cases in which it finds no plan are kept. The program \texttt{few.cpp} uses the same test, with output compressed by omitting cases that are immediately impossible or rigid at $d\ge13$. Factorization of the polynomial verdicts remains compulsory before any elimination for rigidity.

\tagt{A control of the combination.} At defect five we compared level $17$ computed directly with the list produced by combining parents. After canonization one obtains $28\,867$ and $28\,864$ records respectively; the first count is in \texttt{grow/logs/core5.log}, and the second list is \texttt{grow/logs/glue5.g6}. The three records present only in the first list have four, three and three maximal deletions. In each of them two deletions give the same parent, which is in the list of parents, and the remaining two, one and one deletions give complete canonical codes absent from it; the codes are listed in \texttt{grow/logs/defect5.json} and checked by \texttt{grow/check\_defect5.py}. Thus the difference is explained by collisions of fingerprints in the direct method, and in any case none of the three records can be a necessary subfamily.

\tagt{When combining after $d_0+1$.} If at the level of the child we require two deletions, then the lines $L$ and $i$ of \os{18} form the required pair. If three deletions are needed, we choose $i$ only if $D$ contains another line of cost nine meeting $i$ at a non-double vertex; we then delete first $L$ and then this pair, and by the identity for simultaneous deletions the order of the three deletions can be reversed. In both situations the parent $T$ is eligible. If no suitable pivot is found, we enumerate the partitions directly, and at $19$ lines we always use the direct variant.

The ancillary files separate the data by levels. For the large levels they contain the checksums of the complete lists, the generating code, the transcripts of the runs and the terminal lists. For $B=102$ and for the defects $6$ and $7$ we carried out the separate control described in \S\ref{revisionTwo}.
\section{The polar of a pencil and high multiplicities}\label{sec:polar}

In this section we fix a vertex $M$ of maximal multiplicity and study the curve, given by Lemma~\ref{lem:pencil}, along which $\theta$ points towards $M$. Counting the intersections of this curve with its polar gives the inequalities of \pg{29}, which bound the defect in terms of $m$. Combined with catalogues of the possible configurations of the lines not through $M$, they exclude $m\ge7$ for $\nu\ge5$, and $m=6$ for $\nu\ge8$.

\unit{A bound from the polar of the pencil}{28}\label{polar}
In a critical pair we assume $\nu\ge5$. We fix a vertex $M$ of maximal multiplicity $m$ and write $d'=9-m$ and $n=19-m=d'+10$. We add to the arrangement all additional invariant lines of $\theta$ through $M$, and let $q$ be their number. An old line outside the pencil of $M$ now meets at least $m+q$ distinct lines of the enlarged pencil, and each intersection is a zero of its tangent field of degree nine; hence $q\le d'$. We denote by $r_j$ the number of distinct intersections of the new line $j$ with the old lines, $M$ included; adding the other new lines does not change this number on any of them. We write
\[
 h=d'-q,\qquad \nu'=\nu-\sum_{j=1}^q(9-r_j),\qquad
 S'=\sum_{L\text{ old, exterior}}(9-r'_L),
\]
where $r'_L$ is the number of vertices of $L$ after the additions. On the enlarged arrangement $\theta$ still has no divisorial zeros, because it has no such zero in the tangent bundle, and the formula for $c_2$ shows that its zero scheme has length $\nu'\ge0$.

\tagt{The number of points on a new line.} We claim that $r_j\ge4+q$. Take the new line to be $z=0$, subtract a multiple of the Euler field from a homogeneous representative of $\theta$ to kill the coefficient of $\partial_z$, and restrict the other two coefficients to the line. We obtain two binary forms of degree eight, not both zero. At a point of weight $k$, that is, a point through which $k$ other lines pass, the linear combination of the two forms that annihilates the direction of the point is divisible by the $k$-th power of the equation of the point. Indeed, before restriction this combination is divisible by the $k$ distinct equations of the other lines, normalized so that their coefficients of $x,y$ agree.

After simplifying by the common factor, of degree $g$, the two forms define a map $\PP^1\to\PP^1$ of degree $8-g$, which is not constant: otherwise all weights but one, whose sum is at least $18+q-8$, would be absorbed by the common factor, whose degree is at most eight; here we use that no weight exceeds eight by the bound of nine on the multiplicities in the enlarged family. The total ramification of the map is at least $18+q-r_j-g$, because each weight $k$ contributes at least $k-1$ minus the order of the common factor at that point. Riemann--Hurwitz gives $18+q-r_j-g\le 14-2g$, and the claim follows.

\unit{Counting intersections with the polar}{29}
Let $C$ be the curve of degree $h$ given by Lemma~\ref{lem:pencil} for the enlarged arrangement and the centre $M$. In homogeneous coordinates its equation is obtained from $\det(E,\theta,M)$, where $E$ is the radial vector, by dividing by the product of the equations of the lines of the enlarged pencil. The determinant does not vanish identically, because on an old exterior line the field is tangent and generically nonzero; the same remark shows that no old exterior line is a component of $C$. For $h=0$ we take $C$ to be empty.

The curve $C$ has no linear component through $M$. Such a component would be an invariant line, hence a line of the enlarged pencil. Suppose it were, put $M$ at infinity in the direction of $\partial_x$ and the line at $y=0$; then the normal component of the field would be divisible by $y^2$. At a finite intersection with $k$ exterior lines we use the local product $u=y\prod_{a=1}^k(x-c_ay)$ and write the field in the radial and Hamiltonian basis, with coefficients $a,b$. From the normal component we get $a(x,0)=kx^{k-1}b(x,0)$, so the tangent component has order at least $k$ there. Summing over the intersections we would obtain at least $n>9$ zeros of the tangent field on the line, counted with multiplicity, which is impossible.

We call \emph{exterior} the vertices that do not lie on the enlarged pencil. Their total weight is $h(d'+2)+\nu'$, obtained by subtracting the contribution $(m+q-1)+(m+q)n$ of the pencil from the total weight $98+9q+\nu'$, and they have $nh-S'$ incidences with the $n$ exterior lines. Therefore
\[
 e'=\sum_{\rm ext}(m_X-2)=(d'-6)h+2\nu'+S'.
\]
Each exterior vertex lies on $C$, with contact at least $m_X-1$ with the line towards $M$, by Lemma~\ref{lem:pencil}. If $C$ is reduced, the polar derivative from $M$ has no component in common with it, in characteristic zero. Restricting the two equations to $MX$ shows that their intersection length at $X$ is at least $m_X-2$. Indeed, if $F$ is the equation of $C$ and $t$ a local equation of $MX$ at $X$, the local ring $\OO_X/(F,\partial_MF)$ surjects onto $\OO_X/(F,\partial_MF,t)$, whose length is the smaller of the orders of $F|_{MX}$ and $\partial_MF|_{MX}$ at $X$; the second restriction is the derivative of the first along $MX$, because $M\in MX$, so both orders are at least $m_X-2$. By B\'ezout, $e'\le h(h-1)$; this also holds for $h=0,1$, where there are no exterior vertices of order at least three. Hence
\[
 \boxed{2\nu'+S'\le(5-q)(d'-q)},\qquad
 \boxed{2\nu\le(5-q)(d'+q)},
\]
the second inequality following from the first and from $r_j\ge4+q$.

\unit{Reducedness of the curve and numerical consequences}{30}
\tagt{Why the curve is reduced.} Suppose that $C$ is not reduced. Then $h\ge2$, its support has degree at most $h-1$, and each of the $n$ exterior lines has at most that many exterior vertices. The degree of the support cannot be at most $h-2$, since then $S'\ge2n>17$, whereas the initial sum of the deficits is at most $17$ by inequality \eqn{5}. Therefore $C$ consists of a double line $L$ and a reduced remainder of degree $h-2$, and $S'\ge n$.

Outside $L$ the contribution to $e'$ is at most $(h-2)(h-3)$, by the same polar argument applied to the remainder. On $L$ the exterior vertices use disjoint groups of the $n$ exterior lines, of size at most $m$ since they are old vertices, so their contribution is at most
\[
 U_m=\max_{0\le j\le n}\bigl(\min(n,mj)-2j\bigr).
\]
The table compares the lower bound $(d'-6)h+2\nu'+n$ for $e'$ with the upper bound $U_m+(h-2)(h-3)$, using $\nu'\ge\max(0,5-q(5-q))$, for the possible values of $h$ in increasing order.
\begin{center}
\begin{tabular}{c c c c}
\toprule
$m$&$h$&required minimum&allowed maximum\\\midrule
4&$2,3,4,5$&$13,12,13,20$&$7,7,9,13$\\
5&$2,3,4$&$10,10,16$&$8,8,10$\\
6&$2,3$&$9,14$&$8,8$\\
7&$2$&$14$&$8$\\
\bottomrule
\end{tabular}
\end{center}
In all cases the lower bound exceeds the upper bound, and for $m=8$ we have $h\le1$ anyway. Hence $C$ is reduced.

\tagt{Consequences.} Maximizing the second boxed inequality over $q$, we find that for $m=8,7,6$ the defect is at most $4,6,8$ respectively. For $m=6$ and $\nu=8$ we necessarily have $q=1$, $r_1=5$ and $S'=0$. For $m=5$ and $\nu=9$ the possibilities are $q=0$ with $S'\le2$, or $q=1$ with $r_1=5$ or $6$, or $q=2$ with $r_1=r_2=6$. In all these tests one may use the first boxed inequality, keeping the term $S'$.

\unit{A census with fixed centre}{31}
The inequalities above leave a few configurations around $M$, which we classify by computer. We keep the notation of the polar argument, call \emph{bases} the lines of the enlarged pencil and \emph{transversals} the remaining lines, and write $p=m+q$. On the base $i$ we let $w_i$ be the sum of the values $a-1$ over the groups of $a$ transversals concurrent on it; with $s$ transversals, the base then has $1+s-w_i$ vertices. When a base that was added to the initial pencil is deleted, its groups contribute $w_i$ to the initial exterior weight.

\tagt{The generation principle.} We fix the block of bases and generate by increasing number $s$ of transversals, without deleting bases. At $s=3$ we first list the possibilities up to relabelling: the three transversals are concurrent on a base or outside the pencil, or they form a triangle with zero, one, two or three exterior vertices. For the computation below it suffices to keep the concurrences and the triangles with at most one exterior vertex. Indeed, in the branches with $p=8,9$ there is at most one exterior vertex on each transversal (\pg{32}), and in the branches where two exterior vertices are allowed (the case of the conic) the weight bound of \pg{34} excludes a transversal of cost nine at $s=3$. In the branches with $p=8,9$ we also apply the more restrictive conditions below.

At each step we add a transversal of cost $v$, maximal \emph{among the transversals}, through the partitions of \os{6}; the block of bases cannot be used as an anchor. A base is saturated at nine, an old transversal at $v$, and the maximal multiplicity allowed is $p$. We use the score and tie-breaking of \os{11}, applied only to the eligible transversals, and all eligible deletions are controlled by membership of the fingerprint of the parent. After canonization we try all blocks of order $p$ as centre; losing the marking of the centre in the list may add trials, but the desired centre is always among them.

\tagt{The realization test.} We apply \oss67. For efficiency we choose the first block of maximal size and temporarily omit those of its elements that do not occur in other multiple blocks; a verdict of impossibility on this restriction suffices for elimination. In the two catalogues below every other verdict is kept. We use a version of the program that also handles long \texttt{graph6} codes, for up to $21$ lines.

\unit{The two catalogues of directions}{32}
\tagt{Nine bases.} Each transversal meets the pencil in nine distinct vertices, so there are no exterior vertices. At three transversals we start with two cases, the concurrence on a base and the triangle with all vertices on bases, and all deletions of transversals are eligible.

\tagt{Eight bases.} Here $h=1$, so $C$ is a line not through $M$, and by the jet in Lemma~\ref{lem:pencil} each exterior vertex is a double point; the exterior pairs form a matching. At three transversals we also include the triangle with an exterior double point. We write $k$ for the number of exterior pairs, and from four transversals onwards we require $k\le\max(0,s-6)$. This condition holds for the complete configuration, because $k\le\lfloor s/2\rfloor\le s-6$ for $s\ge11$, and it is preserved if we delete a transversal of maximal cost, since when $k>0$ such a transversal is an endpoint of a pair. We control all other deletions satisfying the same condition. In the partitions, a non-singleton group must contain a base, since otherwise an exterior vertex of order at least three would be created.

\begin{center}\small
\begin{tabular}{r r r r r}
\toprule
&\multicolumn{2}{c}{$p=9$}&\multicolumn{2}{c}{$p=8$}\\
$s$&entries&retained&entries&retained\\\midrule
4&6&5&6&5\\
5&23&21&22&20\\
6&697&433&405&228\\
7&39\,628&2\,839&112\,378&8\,236\\
8&4\,070&1\,028&204\,552&23\,607\\
9&149&134&15\,871&8\,483\\
10&17&15&460&451\\
11&9&9&44&44\\
12&5&5&12&12\\
13& & &4&4\\\bottomrule
\end{tabular}
\end{center}
\tagt{Consequences.} For $m=7$, deleting the added bases must recover the initial exterior weight $B-6-7\cdot12=8+\nu\ge13$. For $p=9$ and $s=12$ the sum of the two largest weights $w_i$ is at most $11$, and for $p=8$ and $s=12$ we have $k+\max w_i\le12$; both are too small. Independently, for $m=8$ one would need $w_i=3+\nu\ge8$ on the added base, whereas for $p=9$ and $s=11$ the maximum is seven; without an added base, the weight would have to be realized with at most five exterior double points. The check for each possible centre is in \texttt{checkends.py}.

\unit{From directions to the residual conic}{33}
\tagt{The case $m\le6$.} If $p=8$, we restrict to $13$ transversals. In each of the four rows of the catalogue there are, for every compatible centre, at least seven transversals concurrent on a base. These seven lines are old, so they would form an old vertex of multiplicity at least seven, which is impossible. If $p=9$, we again consider $13$ transversals and all their subfamilies of $12$. The catalogue at $12$ shows that the only case without seven concurrent transversals has exactly two groups of six. A group of six among the $13$ transversals survives in exactly seven of these subfamilies, so the total number of groups of six counted over the $13$ subfamilies, namely $13\cdot2$, would be a multiple of seven, which it is not. These two exclusions also hold for more than $13$ transversals.

\tagt{The remaining case at $m=7$.} By the above, $q=0$ and $h=2$. From the polar bound $2\nu+S'\le10$ and $\nu\ge5$ we get $\nu=5$ and $S'=0$, so each transversal contains exactly two exterior vertices, and $e'=2$. An exterior quadruple vertex would require a contact of order at least three of the conic $C$ with the line towards $M$, which is impossible since $C$ has no linear component through $M$. There remain two exterior triple vertices and nine exterior double points.

\tagt{A second saturated case.} For $m=6$ and $q=1$, if $\nu=8$ and $r_1=5$, or if $\nu=7$ and $r_1=6$, we have $\nu'=4$ and $h=2$, hence $S'=0$ and $e'=2$. On the $13$ transversals there are then two exterior triple points and ten exterior double points. At this step we single out the situation $r_1=5$, in which one of the seven bases has at most five vertices on every restriction keeping all bases. This base must belong to all blocks of order seven, because the initial multiplicity does not exceed six.

\tagt{The graph.} In both problems we let $N=12$ or $13$ be the number of transversals, and form a graph whose vertices are the exterior points; each transversal gives an edge between its two exterior points. The graph is simple and has $N-1$ vertices, two of degree three and all others of degree two. The components without trivalent vertices are cycles of length at least three, and the two trivalent vertices lie in the same component, by parity.

\unit{The restrictions with seven bases}{34}
\tagt{Types of graphs.} Contracting each string of bivalent vertices shows that the component of the two trivalent vertices consists either of three internally disjoint paths joining them, or of two disjoint cycles joined by a path. In the first case we order the three positive path lengths and allow at most one length equal to one; in the second we order the lengths of the two cycles, each at least three, and the path has length at least one. The additional cyclic components are given by a partition of the remaining number of edges into parts of size at least three. This gives $49$ types for $N=12$ and $73$ types for $N=13$.

\tagt{Preparing the lists.} For a restriction with $s\le8$ transversals and the seven bases we write $d=s+7$ for its number of lines and $b$ for its weight. We consider only exterior blocks of order at most three, with at most two triple ones, and keep for the generation the restrictions with
\[
 b\ge \begin{cases}9d-68& (N=12),\\9d-73&(N=13),\end{cases}
 \quad
 b\le 9d-56-N \quad\text{if there is a transversal of cost nine}.
\]
The first bound is implied by \eqn{1} for $N=12$, and by the analogue of \eqn{1} for the enlarged arrangement when $N=13$, where we use a weaker value. For the second, note that a set of $s$ edges covering all vertices of the graph has exterior weight $2s-(N-1)$, hence $b=9d-56-N$, while a set of edges that does not cover all vertices has larger exterior weight. Both tests are preserved when transversals of maximal cost are deleted; for the second test, if the remaining family has a transversal of cost nine, then the deleted transversal had cost nine as well. Therefore every restriction with $s=8$ that covers the graph is in the enumerated range. At $s=3$ the second bound excludes the presence of a transversal of cost nine, and the four initial cases are those listed in \pg{31}.

\tagt{When rigidity can be rejected.} For $N=12$ all bases are old lines, and a conjugate pair on a restriction with $s\ge5$ transversals and all bases extends to the complete pair. Indeed, in a blocking each of the $12-s$ missing lines would require an anchor of order at least $s-1$ containing at least $s-2$ transversals. At $s=5$ there are at most two such anchors, since three would involve at least $9-3=6$ transversals, and their capacity is at most six additions, fewer than the seven missing lines. At $s=6,7$ there is at most one such anchor, which is insufficient, and at $s\ge8$ the capacity is zero. Hence for $N=12$ we also eliminate the rigidity verdict, provided no label was omitted in the realization test. For $N=13$ we use only the verdict of impossibility.

\unit{The certificate on subsets of edges}{35}
A set $J$ of edges determines the family of groups of edges of $J$ concurrent at vertices of the graph, where groups of cardinality at most one are omitted. These groups are exactly the exterior vertices of the corresponding restriction, double points included. We compute an invariant fingerprint by five rounds as in \os{6}, with the edges as labels and the groups of cardinality at least two as blocks. The fingerprint serves only to select restrictions; we do not deduplicate by it.

\tagt{The selection rule.} For each size $s\ge8$ a list of fingerprint values is given in the ancillary files. A set $J$ is \emph{selected} if it covers all vertices, its fingerprint is in the list, and, when $s>8$, it admits a deletion producing a selected set. Such a deletion automatically has cost nine; equivalently, in the inverse step we add an edge both of whose endpoints are already incident to old edges.

With \texttt{checkgraphs.py} we verify this rule independently of the arrangements: on each of the $49$ or $73$ graphs we enumerate all subsets of cardinality at least eight, in increasing order. The test also verifies that at nine edges the covering and fingerprint conditions alone ensure the existence of a selected parent. The numbers of selected subsets, summed over the graphs, are
\begin{center}\small
\begin{tabular}{r r r r r r r}
\toprule
$N\backslash s$&8&9&10&11&12&13\\\midrule
12&913&826&506&213&49&\\
13&2\,367&3\,225&3\,137&879&347&73\\\bottomrule
\end{tabular}
\end{center}
In particular, the set of all edges is selected in every graph, so it suffices to grow from eight edges only along selected sets. Uniqueness of the fingerprint is not assumed, and different graphs need not have the same order of deletions.

\tagt{The induction.} At each growth step we control all selected parents and use the score only among the deletions towards them; the existence of such a parent is part of the definition. In the programs \texttt{pairtail.cpp} and \texttt{tail6.cpp}, for $s>9$ the selected status of a parent is checked recursively by the function \texttt{reachable}. All checks start from a family covering the graph and follow only deletions of cost nine. A collision between fingerprints is harmless, since selection is defined through the fingerprints themselves and the rule has been verified on all graphs.

\unit{Verification of the remaining transversals}{36}
At $s=9$ we also check the parents obtained by two deletions of cost nine, without imposing any fingerprint of the exterior groups at seven transversals; two transversals of cost nine can be deleted simultaneously exactly when their intersection is not a double point.

In \texttt{verify8.cpp} we control at each stage all restrictions to eight transversals that cover the graph, even if they do not pass the selection test, using the complete list at eight transversals and the identity for the cost of a simultaneous deletion. The covering condition is exactly the equality $b=9\cdot15-56-N$, because for eight edges the exterior weight is $16$ minus the number of vertices touched.

For $N=13$, when continuing beyond eight transversals, we also impose the existence of a base with at most five vertices that is common to all blocks of order seven; this condition is preserved by any deletion of a transversal. If the same row admits several possibilities for the centre or for this base, it suffices that it passes the test with one of them. We never identify two different arrangements on the basis of the fingerprint alone.

\begin{center}\small
\begin{tabular}{r r r r r}
\toprule
&\multicolumn{2}{c}{$N=12$}&\multicolumn{2}{c}{$N=13$}\\
$s$&entries&retained&entries&retained\\\midrule
4&14&13&14&13\\
5&87&84&87&84\\
6&2\,845&1\,748&2\,999&2\,230\\
7&172\,036&19\,798&95\,885&22\,787\\
8&3\,092\,830&175\,029&2\,817\,106&207\,722\\
9&47\,922&10\,726&142\,995&18\,912\\
10&27\,487&1\,886&148\,850&1\,451\\
11&12&8&11&4\\
12&1&1&0&0\\\bottomrule
\end{tabular}
\end{center}
The entries are counted after the combinatorial tests, and the retained records before the selection of the next step. For $N=12$ and $s\le8$ the counts come from the original run of \texttt{extreme.cpp}; its transcript is not included, but the retained lists at $s=7,8$ are the checkpoints \texttt{small/V14.g6} and \texttt{small/V15.g6}, with $19\,798$ and $175\,029$ rows, whose digests are recorded in \texttt{pencils/quick.sha256}. For $N=13$ the last transversal is never reached. For $N=12$ a single record survives, and it is excluded in the next subsection.

\unit{The unique final type with seven old bases}{37}
In the alphabetical labelling convention, the multiple blocks are
\[
\begin{gathered}
ABCDEFG,\quad AHIJM,\quad EILNP,\quad GJKNS,\\
FJLOQ,\quad DIKOR,\quad BHLRS,\quad CHKPQ,\\
NQR,\quad OPS,\quad CMN,\quad BMO,\quad EMS,\quad DMQ,\\
GMR,\quad FMP,\quad ANO,\quad AQS,\quad APR.
\end{gathered}
\]
This type can be excluded by a few incidences. In the dual plane we take $ABCDEFG$ as the line at infinity, with $A$ the horizontal and $E$ the vertical direction. Using $AHIJM$ and $EMS$, a translation and two scalings give
\[
 M=(0,0),\qquad I=(1,0),\qquad S=(0,1),\qquad J=(j,0).
\]
From $EILNP$, $AQS$ and $APR$ we obtain
\[
 P=(1,p),\qquad Q=(q,1),\qquad R=(r,p).
\]
Here $p\ne0$, since $P\ne I$. The parallels given by $FMP,FJLOQ$, by $DMQ,DIKOR$ and by $GMR,GJKNS$ successively impose
\[
 p(q-j)=1,\qquad r=1+pq,\qquad r=-pj.
\]
Substituting, we obtain $r=2+pj=2-r$, hence $r=1$ and then $q=0$, which would give $Q=S$. This contradiction excludes the type.

As a separate check, the two-parameter reconstruction of \texttt{pairs19.py}, with the frame $M,A,N,P$ and the free choices $O$ on $AN$ and $Q$ on $NR$, gives $p_{CHP}\mid p_{ABJ}$ with $p_{CHP}$ a nonzero polynomial. Since $CHP$ must be collinear while $ABJ$ must not, this again shows that the record is impossible.

\unit{Extending the test to multiplicity six}{38}\label{pencil}
\tagt{The case $\nu=7$ and $q=1$.} Here $m=6$, and the polar bound gives $r_1=5$ or $6$. When $r_1=6$, we are in the second saturated case of \pg{33}, and we widen the previous test with $13$ edges: the added base may now have six vertices instead of five. Since the first eight levels do not impose this bound, we restart the generation from the $207\,722$ records at eight transversals. The computations after the widening appear in the table of \pg{39}.

When $r_1=5$, we have $\nu'=3$, exterior weight $13$ and $e'=S'\le2$. As before, no exterior point can have order four, by the bound for the contact. Let $t\le2$ be the number of exterior triple points; there are then $13-2t$ exterior double points. For each transversal that does not touch two exterior vertices we add a formal vertex of degree one for each missing endpoint (two distinct formal vertices if both are missing); there are $t$ such endpoints in total.

The resulting graph is simple and has $13$ edges and $13$ vertices: $t$ of degree one, $t$ of degree three, and the rest of degree two. To generate it we separate the cyclic components as before, contract the paths between the $2t$ vertices of degree different from two, pair the $4t$ edge-ends at these vertices, and assign positive lengths to the paths with the prescribed total. A loop requires at least three edges, and between two distinct endpoints at most one path has length one. In the deduplication, permutations of vertices of the same degree are allowed. The computation in \texttt{semi.py} gives $10$, $52$ and $425$ types for $t=0,1,2$ respectively.

In each type, testing all subsets of eight edges, we find one that covers all $13$ vertices. For such a covering the weight of the restriction with $s$ transversals is $b=9d-70$, where $d=s+7$, since the formal vertices do not contribute to the weight. Thus the initial table with $N=13$ still applies, because $9d-73\le b\le9d-69$. From eight transversals upwards we now keep all coverings that can descend to eight edges by deletions of cost nine, and we no longer impose any fingerprint of the exterior groups.

\unit{The result of the two extensions}{39}
For the bound six on $r_1$ we use the $73$ graphs themselves and the selection above. For the bound five on $r_1$ and $b=9d-70$, every addition of cost nine preserves the covering, and the recursive check of the deletions of cost nine decides whether a given covering can descend to eight edges; equivalently, in the generation we use only parents obtained by such deletions. At each step we again control every restriction to eight transversals with the required weight, regardless of the order of the additions. In both branches we impose the existence of a base with at most $r_1$ vertices that is common to all blocks of order seven.

In the table, $Y$ is the number of records after canonization, $D$ the number remaining after the check of the restrictions to eight transversals, and $V$ the number that also passes the realization test, in which only the verdict of impossibility allows elimination. We count by the number $s$ of transversals, that is, by $7+s$ lines, the added line included.
\begin{center}\small
\begin{tabular}{r rrr rrr}
\toprule
&\multicolumn{3}{c}{$r_1=6$}&\multicolumn{3}{c}{$r_1=5$}\\
$s$&$Y$&$D$&$V$&$Y$&$D$&$V$\\\midrule
9&2\,704\,312&367\,245&37\,056&3\,011\,747&3\,011\,747&39\,745\\
10&9\,508\,789&311\,550&5\,016&131\,491&131\,491&4\,032\\
11&9\,105&150&26&48&48&48\\
12&1\,219&0&0&1&1&1\\
13& & & &0&0&0\\\bottomrule
\end{tabular}
\end{center}

The programs are \texttt{tail66.cpp} with \texttt{v66.cpp}, and \texttt{semigrow.cpp} with \texttt{vsfast.cpp}, respectively. In the last branch the test on restrictions no longer reduces the list, since all deletions admitted by the recursion are already checked during generation.

\tagt{Conclusion.} For $\nu\ge5$ there is no critical pair with $m\ge7$. For $m=6$, the polar bound and the tests above exclude $\nu\ge8$, and at $\nu=7$ only the case $q=0$, without additional invariant lines through the centre, remains; it is treated in Section~\ref{sec:sext}.
\section{A triangle of additional lines}\label{sec:triangle}

The following lemma is purely combinatorial and holds for any arrangement of $19$ lines with at most nine vertices on each line. It will be used several times in the study of the inflection quintic, where invariant residual lines must be compared with the arrangement.

\unit{A triangle of additional lines}{42}
\begin{lemma}[Triangle lemma]\label{lem:triangle}
Assume that each of the $19$ lines of $\A$ contains at most nine vertices. Then there are no three additional lines forming a triangle with vertices outside $\A$ such that each side meets $\A$ in at most five distinct points.
\end{lemma}

\tagt{Reduction to a small computation.} We take the sides of the triangle as coordinate axes. Since no line of $\A$ passes through a vertex of the triangle, the dual points of the lines of $\A$ have the form $(1,x,y)$ with $xy\ne0$. The intersections of a line of $\A$ with the three sides are determined by $x$, $y$ and $z=y/x$ respectively, so each of these coordinates takes at most five values. We place the $19$ points in a table with rows indexed by $x$ and columns indexed by $y$, and write in each occupied cell the index of the value of $z$. Since two of the three coordinates determine the third, the indices $z$ are not repeated in a row or a column.

We complete the table with empty rows and columns up to size five, and associate with each coordinate the decreasing sequence of its five frequencies. By permuting the axes we may assume that the sequences for $x,y,z$ are in decreasing lexicographic order; inverting some of the ratios does not change the frequencies. In \texttt{shapes.py} we generate all multisets of five masks on five bits with $19$ occupied positions in total. We order the rows by the number of positions, then by mask, and keep the lexicographic minimum under permutations of the columns. After comparing the first two sequences, $40$ shapes remain. In \texttt{all.cpp} we fill them in row order, numbering the symbols at their first occurrence. There are $934\,520$ fillings, and $465\,652$ after comparing the last two sequences.

\tagt{The multiplicative relations.} By two independent scalings of the coordinates we fix $x_1=z_1=1$. The bipartite graph of rows and columns defined by the occupied cells is connected after omitting isolated vertices, since two nonempty components would allow at most $4^2+1=17$ cells. Along a spanning tree we write all values $x_i,y_j$ as Laurent monomials in $z_2,\dots,z_c$, using $y_j=x_i z_k$; the remaining cells then give relations in $\mathbb Z^{c-1}$. In \texttt{torus.cpp}, unimodular Euclidean operations give an echelon basis of the module of relations. A filling is rejected if the relations force two distinct symbols, two nonempty rows or two nonempty columns to coincide, which is detected by reducing exponents modulo this basis.

\unit{Closing the computation for the triangle}{43}
All $3\,843$ remaining fillings, which we call words, have $c=5$. We count them by the free rank of the quotient of $\mathbb Z^{4}$ by the relations and, in rank zero, by its order.
\begin{center}
\begin{tabular}{c r r r r r}
\toprule
rank&0&0&0&0&1\\
order&5&6&7&8&$\infty$\\
words&3\,003&730&5&104&1\\\bottomrule
\end{tabular}
\end{center}
In rank zero all values $x_i,y_j$ are roots of unity. Then every dual line through at least three points of the configuration is given by fixing one of $x$, $y$ or $y/x$. Indeed, for a line $y=ax+b$ with $a\ne0$, three of its points would give three distinct points common to the unit circle and to its image under $x\mapsto ax+b$, which forces $b=0$. Thus the multiple points of $\A$ are the rows, the columns and the classes of $z$ with at least three elements, and each of them contains at most five lines. For a line of $\A$ to have at most nine vertices, the reduction from $18$ must be at least nine, while each of the three groups containing the line contributes at most $5-2=3$. Hence all nonempty groups would have size five, which is impossible because $5\nmid19$.

The only word of rank one is
\[
 12345,\quad31520,\quad24103,\quad53010,\quad40201 ,
\]
where zeros denote empty cells. In order, the basic relations are $z_2z_5=z_3$, $z_3^2=z_5$, $z_4z_5=1$. With $z_3=t$ we obtain exactly the points
\[
 (1,t^i,t^j),\qquad |i|,|j|,|i-j|\le2 .
\]
The program \texttt{free.py} computes all $\binom{19}{3}=969$ determinants, multiplies them by $t^4$ and factors them over $\Q$. The roots of $t(t^3-1)(t^4-1)$ are excluded, since the five values of each coordinate are distinct. For general $t$, the identically vanishing determinants give weight $129$ and a line with $13$ vertices. The $14$ remaining irreducible factors are tested separately, by adding all corresponding triples and rebuilding the blocks through each pair; the maximal number of vertices on a line is then $11$ or $13$. Both values exceed nine, and the lemma follows. \hfill$\square$
\section{The residual inflection quintic at defect nine}\label{sec:quintic}

From now on we treat the defects $\nu=8,9,10$, for which only $m\le5$ remains by Section~\ref{sec:polar}. The main tool is the inflection divisor of $\theta$, the curve of degree $24$ along which the leaves of the foliation have contact of order at least three with their tangent lines. It contains the $19$ lines of the arrangement, and the residual curve is a quintic $F$. Two facts relate $F$ to the zero scheme of $\theta$: the equation of $F$ lies in the square of the local ideal of zeros (\pg{45}), and consequently the delta invariant of $F$ at a zero dominates its local length. Together with the genus formula this leaves very few shapes for $F$. In this section we show that at $\nu=9$ the quintic is reduced and consists of five lines; the case of five lines is excluded in Section~\ref{sec:nine}, after the defect ten has been treated in Section~\ref{sec:ten}.

Throughout this section $\nu=9$. By \pg{19} we then have $S=\sum_i(9-r_i)\le3$, and by \pg{30} we have $m\le5$.

\unit{The reduced residual quintic}{44}\label{inflect}
\begin{proposition}\label{prop:reduced5}
If $\nu=9$ and the residual inflection quintic is reduced, then it consists of five lines.
\end{proposition}

\tagt{The inflection divisor.} For a homogeneous representative $D$ of the field $\theta$, of degree eight, the determinant with rows $(x,y,z)$, $D(x,y,z)$ and $D^2(x,y,z)$ has degree $24$. In affine coordinates its equation is
\[
 J=\det(\theta,\mathrm d\theta\cdot\theta).
\]
Indeed, in passing to inhomogeneous coordinates the additional terms in the last row are combinations of the first two. The determinant does not vanish identically. Otherwise all regular leaves would be open subsets of lines, since the derivative of the slope along a leaf would vanish in any convenient chart. These lines would form a pencil, because any two of them meet in the finite set of singularities, and the field would be a rational multiple of the radial field of degree zero of the pencil. Since the latter has no divisorial zeros, the multiplier would be a regular section of $\OO(8)$ without zeros, which is impossible. Every invariant line divides the determinant, and removing the product of the $19$ equations of the arrangement we obtain the \emph{residual quintic} $F$.

No old line is a component of $F$. Indeed, take $y=0$ as an old line and write $\theta=(A,yB)$. We have
\[
 J/y=A^2B_x+AB(B+yB_y-A_x)-yB^2 A_y .
\]
If $y=0$ were a component of $F$, the restriction of $J/y$ to the line would vanish identically, which gives the equation $u'+u^2=0$ for $u=B(x,0)/A(x,0)$. Then $u$ is $0$ or $1/(x-c)$, so it has at most one finite pole. On the other hand, at a vertex of order at least three the linear part of the field is scalar, and if the scalar is nonzero, $u$ has a simple pole there; we put all vertices in the affine part. Since $S\le3$, at most one vertex of order at least three can have zero scalar, and it is a triple point, because each incident line has a zero of order at least two there and uses one unit of deficit. But on the chosen line we have $\sum (m_X-2)=18-r_i\ge9$ and $m_X\le8$, so at least two multiple vertices with nonzero scalar remain, a contradiction.

\unit{Local length and the delta invariant}{45}
Let $I$ be the local ideal of the zero scheme of the logarithmic section at a point $P$, of local length $\ell>0$. We claim that a local equation $f$ of $F$ satisfies $f\in I^2$. Outside the arrangement this follows from the determinant, and at smooth points of an old line from the previous formula, with $I=(A,B)$. At a vertex of order $m\ge2$ we use the local homogeneous product $h$ of the equations of the incident lines, $R=(x,y)$, $T=(h_y,-h_x)$ and $\theta=\alpha R+\beta T$, so that $I=(\alpha,\beta)$. Here $\det(R,T)=-mh$, and Euler's formula for the forms $h_x,h_y$ of degree $m-1$ gives $\det(R,\mathrm dT\cdot T)=0$; hence $\mathrm dT\cdot T=cR$ with $c$ a polynomial. Hence
\[
 \frac J{mh}=\beta\theta(\alpha)-\alpha\theta(\beta)
             -(m-1)\alpha^2\beta+c\beta^3\in\mathfrak m I^2 .
\]

\tagt{The local inequality.} When $F$ is reduced, $\delta_P(F)\ge\ell$, with strict inequality at an old vertex. To see this, take $A_0=\mathcal O/(f)$, with normalization $B_0$, and a general element $g$ of the span of the two generators of $I$. Then $gB_0=IB_0$, because $g$ attains the minimum of the orders on all branches. We complete $g$ to $I=(g,h_1)$. Modulo $g$, the equation $f$ has the form $h_1^2 w$, with $w\in\mathfrak m$ at an old vertex. Hence
\[
 \ell(B_0/IB_0)=i_P(f,g)=2\ell+i_P(w,g).
\]
The first equality follows by applying multiplication by $g$ to the normalization sequence, since on the finite cokernel the kernel and the cokernel have the same length. Since $f\in I$, the module $A_0/IA_0=\OO/I$ has length $\ell$, and the cokernel of the map $A_0/IA_0\to B_0/IB_0$ is a quotient of $B_0/A_0$, so it has length at most $\delta_P(F)$. Hence $2\ell+i_P(w,g)\le\ell+\delta_P(F)$, which gives the claim, with strict inequality when $w\in\mathfrak m$.

By the genus formula for a reduced quintic with $c$ irreducible components, $\sum_P\delta_P=5+c-\sum_j g_j$, where the $g_j$ are the genera of the normalizations. Since $\sum_P\ell_P=\nu=9$, the local inequality gives $c\ge4$. If $c=4$, then $F$ consists of three lines and an irreducible conic $K$, all the inequalities above are equalities, and every singularity of $F$ lies in the zero scheme and outside the old vertices. It remains to exclude this case.

\unit{The singularities in the case of the conic}{46}
\tagt{All of them are nodes.} The singular points of $F$ are the intersections of its smooth components. Outside the arrangement, the quadratic part of $f$ at a zero is proportional to $\det(Mv,M^2v)$, where $M$ is the linearization of $\theta$ and $v=(x,y)$; if this quadratic part is nonzero, $M$ has rank two, so $\ell=1$. At a smooth point of an old line, the quadratic part is, up to a unit,
\[
 A_1(A_1 B_x(0)-B_1 A_x(0)),
\]
where the index one denotes linear parts. If it is nonzero, $A_1,B_1$ are independent and again $\ell=1$. In both situations $\delta_P=1$ means here the transversal intersection of two smooth branches.

Suppose now that $r=3$ or $4$ components pass through the point. Then $\ell=\delta=\binom r2+e$, where $e=1$ if two of the components are tangent and $e=0$ otherwise. The ideal $I$ has a smooth generator $u$, since if both generators had order at least two, the determinant formula or the formula for $J/y$ would give $f$ order at least five. We choose formal coordinates $u,v$ with $I=(u,v^\ell)$. From $f\in I^2$ we get
\[
 \operatorname{ord}_v f(0,v)\ge2\ell,\qquad
 \operatorname{ord}_v f_u(0,v)\ge\ell .
\]
The first inequality requires a contact of order more than two between the curve $u=0$ and some branch, possibly equal to it. Indeed, if all orders are at most two, at most two of them can exceed one and the sum is at most $r+2<2\ell$. Such a branch is unique. The others have contact of order one, with at most one exception of order two in the case of a tangent pair. In the derivative of the product, the term in which we differentiate the branch of maximal contact has strictly minimal order, at most $r-1+e<\ell$. Contradiction.

Hence the singularities of $F$ are nine distinct nodes. By the formula for the quadratic part, the second factor of which is proportional to $y$, a node at a smooth point of an old line has the old line itself as the tangent of one of its branches. Since no old line is a component, this branch must belong to the conic. In particular, the intersections of the three residual lines lie outside the arrangement.

\unit{Excluding the conic}{47}
\tagt{Each residual line $L$ is invariant.} First let $L$ pass through a node at a smooth point of an old line. We take the old line to be $y=0$ and $L$ to be $x=0$. Then the linear part of $A$ is $a x$ and $B_1=cx+dy$ with $ad\ne0$. If $A(0,y)$ had finite order $t\ge2$, the only term of minimal order in the restriction of $J/y$ to $L$ would be $-ABA_x$, of order $t+1$ (note that $yABB_y$ has order at least $t+2$); this is impossible, since $L$ is a component of $F$. Hence $A(0,y)\equiv0$ and $L$ is invariant.

It remains to treat a line $L$ all four of whose nodes lie outside the arrangement. Suppose it is not invariant. At a node we choose $L$ given by $y=0$ and the other tangent given by $x=0$; by the determinant formula, these are the two distinct eigendirections of $M$. After a constant scaling we write $\theta=(A,B)$ with linearization $(x,\mu y)$, where $\mu\ne0,1$. If $B(x,0)$ has finite order $t\ge2$, then in
\[
 J=A^2 B_x+AB(B_y-A_x)-B^2 A_y
\]
the coefficient of order $t+1$ on $L$ forces $\mu=1-t$.

At a node with the conic $K$ we have $x=\kappa y^2+O(y^3)$ on the conic, where $\kappa\ne0$. Writing $A(0,y)=ay^2+O(y^3)$, the vanishing of $J$ on the conic at order three gives
\[
 (\mu-1)\kappa=(\mu+1)a .
\]
Hence $\mu\ne-1$ and $t\ge3$. The two intersections with the conic and the two with the other lines require total order at least $3+3+2+2=10$ for the normal component of the field on $L$, a section of $\mathcal O_L(8)$. Contradiction.

Thus all three residual lines are invariant. On such a line the tangent field has nine zeros counted with multiplicity. Each of the four nodes uses at least one of them, and a node lying on an old line uses at least two, as the computation of $yB(0,y)$ in the first paragraph shows. Since all intersections with the old lines are zeros, each residual line meets the arrangement in at most five points. The three residual lines therefore form a triangle that contradicts Lemma~\ref{lem:triangle}. \hfill$\square$

\unit{Multiple components of the quintic}{48}
\begin{proposition}\label{prop:reduced}
At $\nu=9$ the residual quintic $F$ is reduced.
\end{proposition}

We use the notation of the previous proof and recall that $S=\sum_{i=1}^{19}(9-r_i)\le3$. For an old line, the deficit $9-r_i$ counts, with multiplicities, the zeros of the tangent field on the line in excess of one simple zero at each vertex. In particular, every zero of the field at a smooth point of the arrangement uses at least one unit, and a vertex with zero linearization uses at least one unit for each incident line.

\tagt{The invariant components.} A smooth invariant conic cannot be a component of the inflection divisor, since at its regular points the leaf has contact of order exactly two with its tangent. If an additional invariant line were a multiple component of $F$, the argument with $u'+u^2=0$ would allow on it at most one vertex of the arrangement of order at least two with nonzero scalar linearization; note that at every intersection with at least two old lines the linearization is scalar, because the direction of the additional line is also invariant. That vertex covers at most eight old lines, and the intersections with the remaining old lines use at least one unit of $S$ each, which is impossible.

\tagt{The idea for non-invariant components.} Along a non-invariant component $Y$ of $F$ we measure the direction of the field by the quotient $P$ of its components along $Y$ and across $Y$. If $J$ vanishes to order $n$ along $Y$, then the restriction $P_0$ of $P$ to $Y$ determines the first $n$ coefficients of the expansion of $P$ in the normal direction, by the recursion \eqn{7} below. The poles of $P_0$ are the points at which the normal component of the field vanishes to higher order than the tangential one. The recursion amplifies these poles, and this forces the normal component to vanish there to high order (\pg{49}). When $Y$ is a conic, the degree of the normal component then requires at least three poles, whose residues are incompatible with the residue theorem (\pg{50}--\pg{52}). When $Y$ is a line, the map that sends a point of $Y$ to the direction of the field there forces poles of total order at least two, and these need more contact than the degree of $F$ allows (\pg{53}--\pg{56}).

\tagt{The local equation.} Let $Y$ be a non-invariant component of exact multiplicity $n\ge2$ in $F$; it is a line or an irreducible conic. At each point studied we choose affine coordinates such that $Y$ has the equation $v=y-e x^2=0$ with $e=0$ or $1$, and the point is the origin. We write the field in the coordinates $x,v$ as $(A,B)$ and put $P=A/B$. Computing the determinant $J$ in the original coordinates $x,y$ we get
\[
 J=B^3(2eP^3-P P_x-P_v).
\]
We write $P=\sum_{j\ge0}P_j(x)v^j$, with coefficients meromorphic in $x$, and similarly for $A,B$. Since $B_0$ is not identically zero, for $0\le j<n$ we obtain
\[
 (j+1)P_{j+1}=[v^j](2eP^3-P P_x). \tag{7}
\]

\unit{Order estimates}{49}
We write $\tau=\operatorname{ord}_0 B_0$ for the order of the normal component of the field on $Y$, and $b=\operatorname{ord}_0((J/v^n)|_Y)$. If $P_0$ is regular, then $P_1,\ldots,P_n$ are regular by \eqn{7}. In the coefficient of order $n$ of the determinant we can eliminate $B_0P_{n+1}$ through the relation $A=BP$. This gives $b\ge2\tau$.

In the case of a pole of order $k\ge1$ we put $w=k+1$ for $e=0$, and $w=2k$ for $e=1$. Then $p_j=x^{k+jw}P_j$ is regular for $0\le j\le n$, by \eqn{7}. We write $c_j=p_j(0)$, $c=c_0\ne0$, $D_i=x^{iw}B_i$. We have
\[
 x^{k+jw}A_j=\sum_{i=0}^j D_i p_{j-i}\quad (0\le j\le n).
 \tag{8}
\]
The coefficient $[v^n](2eP^3-P P_x)$ has order at least $-k-(n+1)w$. Eliminating $B_0P_{n+1}$ again we obtain
\[
 b\ge 2\tau-k-(n+1)w+
 \min\bigl(k+(n+1)w,\ \min_{0\le i\le n+1}\operatorname{ord}_0D_i\bigr). \tag{9}
\]
The following values of $c_1,c_2$ follow directly from \eqn{7}; in the case of a conic with $k\ge2$ only the term $2eP^3$ contributes to the leading coefficients, while for $k=1$ both terms do.
\begin{center}\small
\begin{tabular}{c c c}
\toprule
case&$c_1$&$c_2$\\\midrule
line&$kc^2$&$k(3k+1)c^3/2$\\
conic, $k\ge2$&$2c^3$&$6c^5$\\
conic, $k=1$&$c^2(2c+1)$&$c^3(2c+1)(3c+2)$\\\bottomrule
\end{tabular}
\end{center}
When $c_1^2-cc_2\ne0$, the relations \eqn{8} for $j=1,2$ force $\tau,\operatorname{ord}_0D_1\ge k+w$, since $2w>k+w$. Here $c_1\ne0$, so if $\tau>k+w$, the second relation also forces $\operatorname{ord}_0D_1>k+w$. If $\tau=k+w$, putting $\beta=[x^\tau] B_0$ we get
\[
 A_1(0)=\beta(c_1-cc_2/c_1)\ne0.
\]
In this last case the linearization is nonzero nilpotent, with the tangent to $Y$ as its unique eigendirection, because $\operatorname{ord}_0 A_0=w\ge2$ and $\operatorname{ord}_0 B_1\ge k$.

\unit{Excluding a double conic}{50}
Let $Y$ be a non-invariant irreducible conic. Since $\deg F=5$, we have $n=2$, and the normal component of the field on $Y$, a section of $\OO_Y(4)\otimes\OO(7)|_Y$, has degree $4+14=18$ on $Y\cong\PP^1$. At each point of $Y$, $b$ is the sum of the intersection multiplicities of $Y$ with the old lines and with the residual line of $F-2Y$. If $h$ is the number of old lines through the point, then $b\le h+2$, because only one line through the point can be tangent to $Y$. A pole with $\tau>k$ is a singular point of the field, since $A_0=B_0P_0$ then vanishes as well; this holds in all the cases below in which the linearization is used. If the linearization there is not a nonzero scalar, then $h\le3$: for $h\ge3$ the linearization must be scalar, and a zero linearization uses $h$ units of $S$.

For $k\ge2$ we have $\tau\ge3k$. In the case of equality, $b\ge2k\ge4$ by \eqn{9}, but the nonzero nilpotent linearization forces $h\le1$, hence $b\le3$. For $\tau>3k$ we get $b\ge2k+3\ge7$, and the linearization cannot be a nonzero scalar because $A_0$ has order at least three, so $h\le3$ and $b\le5$. Both cases are impossible.

Now let $k=1$. If $c=-1/2$ or $-1$, then $\tau\le4$. Indeed, for $\tau\ge5$ the first relation \eqn{8} with $j=1$ forces $\operatorname{ord}_0D_1\ge3$, hence $b\ge2\tau-4\ge6$, while $h\le3$. For the other values of $c$ we have $\tau\ge3$. If $\tau\ge4$ we obtain $b\ge2\tau-3\ge5$. The only possibility would be $h=3$, $b=5$, with zero linearization and the residual line passing through the point. The quadratic part $T$ of the field is nonzero on each of the three old directions, since the three units of $S$ are already used. The polynomial $\det(z,T(z))$ is a nonzero multiple of the product of the equations of the three directions, or it vanishes identically. The latter case would give $T(z)=\ell(z)z$ with $\ell$ linear; it is treated at the beginning of \pg{51}. In the first case the components of $T$ have no common factor: such a factor would divide $\det(z,T(z))$, hence vanish on one of the three old directions, on which $T$ does not vanish. Two binary forms of the same positive degree have identically vanishing Jacobian only if they are proportional, by Euler's formula; hence $\det(\mathrm dT)\ne0$ identically, and
\[
 \det(T,\mathrm dT\cdot T)=\tfrac12\det(\mathrm dT)\det(z,T)
\]
gives order five for $J$, whereas it should be at least six.

\unit{Residues on the conic}{51}
We continue with $k=1$ and $c\notin\{-1/2,-1\}$. We normalize $[x^\tau]B_0=1$ by scaling the field.

\tagt{The remaining case $\tau=4$.} We have $h=3$, $b=5$ and $T$ radial. No old line is tangent to $Y$, because $A_0$ has order three and $A_1(0)=0$, so $A(x,-x^2)$ has order at least three, exceeding the available deficit. Hence the residual line is the tangent $y=0$. Since $T(1,0)=0$, we have $T=(\gamma xy,\gamma y^2)$. Write $d=[x^2] B_1$. From \eqn{8} we obtain
\[
 \gamma=c_1+dc,\quad 0=c_2+dc_1+\gamma c,\qquad
 d=-\tfrac32c(2c+1),\quad\gamma=-\tfrac12 c^2(2c+1).
\]
In the coordinates $x,y$, on $y=0$, the coefficients of the terms of degrees three and four of the two components are $a=c-\gamma$ and $f=1-d+\gamma+2a$. The $y$-derivatives begin with $\gamma x$ and $d x^2$ respectively. The coefficient of $x^9$ in $J(x,0)=0$ gives
\[
 0=f(a^2+ad-f\gamma)=
 \tfrac14 (c+1)(c+2)(2c+1)c^4(4c^2+4c+9).
\]
Hence $-\Re c\ge1/2$.

\tagt{The case $\tau=3$.} The linearization is nonzero nilpotent, and $b\ge2$. If an old line is present, it is the tangent $y=0$. In its absence, the residual line itself is tangent. In both cases $J(x,0)=0$. From \eqn{8} we obtain $d=[x]B_1=-c_2/c_1=-c(3c+2)$ and $\gamma=A_1(0)=c_1+dc=-c^2(c+1)$. On $y=0$ the possible initial terms are $a x^2$ and $f x^3$, where $a=c-\gamma$, $f=1-d+2a$, and the $y$-derivatives begin with $\gamma$ and $(d+2\gamma)x$. At order six we get
\[
 0=f(a^2+a(d+2\gamma)-f\gamma)
 =c^4(c+1)^2(2c+1)(c^2+2c+3).
\]
In particular $-\Re c\ge 1/2$.

\unit{The sum of the indices}{52}
We identify the conic with $\mathbb P^1$ via the parametrization $t\mapsto(t,t^2)$. To a regular point we associate the second intersection of the conic with the line giving the direction of the field. This defines a rational function $H$ on the conic, and
\[
 H(t)=t+1/P_0(t),
\]
since the slope of the chord with endpoints $t,s$ is $t+s$. The identity is understood generically, with the second intersection at infinity in the case of a vertical line. The function $H$ is not the identity, because the conic is not invariant. We choose the point at infinity outside the fixed points and the zeros of the normal component. If $H$ is constant we can make the same choice. Then $P_0=1/(H(t)-t)$ is asymptotic to $-1/t$ at infinity, and the sum of its finite residues is $-1$. The local coordinates used at each finite pole are obtained by translating the parameter and by the affine change $(x,y)\mapsto(x-t_0,y-2t_0 x+t_0^2)$, which preserves $v$.

At a zero of the normal component that is not a pole we have $b\ge2\tau$. The point is singular for the field. If $h\ge3$, a nonzero scalar linearization would make $A_0$ of order one and $B_0$ of order at least two. Hence $h\le3$ and $\tau\le2$. For $h=1$ at least one unit of $S$ is used. For $h=2$ an invertible linearization is impossible. Indeed, the order of $J$ is at least four, so in this case $\det(Mz,M^2 z)=0$ identically would imply a nonzero scalar linearization. Hence here, too, at least one unit is used, as for $h=3$. For $h=0$ the residual line must be tangent, so there is at most one such point, with $\tau=1$.

From the degree $18$, the poles therefore cover at least $18-2S-1\ge11$ units. Each has $\tau\le4$ and $-\Re c\ge1/2$. Thus there are at least three poles and the sum of the real parts is strictly less than $-1$. This contradiction excludes the double conic.

\unit{A multiple linear component}{53}
Suppose that $Y$ is a line, written $y=0$. The normal component has degree eight. Each of its zeros is a singularity of the field. Indeed, at a zero of order $\tau$ with $A_0$ a unit we would have a pole of order $k=\tau$, which is impossible by $\tau\ge2k+1$.

Let $h_Q$ be the number of old lines through such a zero $Q$, and put $l=\sum_Q h_Q$. At a singularity with nonzero scalar linearization, $A_0$ would have order one and $B_0$ at least two, contradicting the same estimate. At an old double point with invertible linearization the quadratic part of $J$ would vanish in at least three directions, which again forces a scalar linearization. Thus for $h_Q\ge3$ at least $h_Q$ units of $S$ are used, and for $h_Q=1,2$ at least one. Hence $l\le2S\le6$.

For $n\ge4$ we even have $l\le S\le3$. The only situation to check is a double point with one nonzero and one zero eigenvalue. Here we take the axes along the two old lines and write the field as $(xU,yV)$ with $U(0)=1$, $V(0)=0$. On $x=0$ we have
\[
 J/(xy)=UV(V+yV_y-U)-y V^2 U_y.
\]
The order is that of $V(0,y)$ and must be at least $n$, which is too much for the deficit on the line $x=0$.

\tagt{The number of poles.} Put $K=\sum_{\tau_Q>0}\max(0,\tau_Q-\operatorname{ord}_Q A_0)$ in regular local coordinates. We shall show that $K\ge2$; the proof ends in \pg{54}. Consider the map that associates to each regular point of $Y$ the line of the field at that point; we call it the \emph{map of directions}. In homogeneous coordinates on $Y$, the components of this map into the dual plane have degree nine before removing common factors. In an affine chart they are
\[
 \bigl(B_0(x),-A_0(x),-xB_0(x)\bigr).
\]
We choose at infinity a point where the normal component is nonzero, so that no common factor or pole appears there in regular local coordinates. After simplification the degree of the system is
$9-\sum_Q\min(\operatorname{ord}_Q A_0,\tau_Q)=1+K$.

\unit{The remaining intersections on the multiple line}{54}
The map is generically injective, because the line associated with a point recovers the point by intersection with $Y$. Its image passes through at least $19-l\ge13$ old dual points, since every regular intersection with an old line corresponds to that line. For $K=0$ the maximal multiplicity eight would be exceeded. For $K=1$ an irreducible conic would give at least $13$ lines with no three concurrent, hence at least $12$ vertices on each. Therefore $K\ge2$.

At every point of $Y$ we let $h_Q$ be the number of incident old lines. Then $b-h_Q\ge0$ and these differences add up to $5-n$. In the sums restricted to the zeros of the normal component we therefore have $\sum b\le5-n+l$. At a point of contact with a pole of order $k$ we use $w=k+1$. We may scale the coordinates so that $c=1$.

\tagt{The case $n=2$.} For $\tau=2w-1$, \eqn{9} gives $b\ge2k$, and the nonzero nilpotent linearization forces $h_Q=0$, because no old line coincides with $Y$. For $\tau\ge2w$ we have $\operatorname{ord}_0 D_1\ge 2w$, hence $b\ge2k+3$. Since $h_Q\le3$, in both situations $b-h_Q\ge2k$. This would give $3\ge2K$, which is impossible.

\tagt{The estimate for $n\ge3$.} From \eqn{7},
\[
 c_3=k(4k+1)(4k+2)/6 .
\]
The equality $\tau=2w-1$ would require, by \eqn{8} at $j=2,3$, that $c_1c_3=c_2^2$. This is impossible for $k\ge1$. Hence $\tau\ge2w$. From the same two relations, inverting the matrix whose determinant at the origin is the constant $c_1^2-c_2\ne0$, we obtain
\[
 \operatorname{ord}_0 D_1,\ \operatorname{ord}_0D_2\ge\min(\tau,3w-1),
 \qquad
 b\ge2\tau+1-(n+2)w+\min(\tau,3w-1).
 \tag{10}
\]
In particular for $n=3$ we have $b\ge k+2$, and for $n=4$ we have $b\ge1$. For $\tau>2w$ these bounds increase by at least three.

\unit{Poles of maximal and minimal order}{55}
At $\tau=2w$ we normalize $[x^\tau] B_0=1$. For the weights $1,w$ on $x,y$, the terms of minimal weight of $A,B$ are
\[
 x^{w+1}+a xy,\qquad x^{2w}+d x^w y+f y^2 .
\]
Indeed, \eqn{8} at the indices two and three gives $c_2+dc_1+f=c_3+dc_2+fc_1=0$. Hence
\[
 d=-\frac{7k+2}{3},\qquad f=\frac{k(5k+1)}6,\qquad
 a=k+d=-\frac{2(2k+1)}3.
\]
The ordinary quadratic part has the form $(a xy+\eta y^2,f y^2)$. Since $a\ne f$, apart from $Y$ at most one direction can be invariant. Hence $h_Q\le1$. If $h_Q=1$, the old line uses at least two units of $S$, because it has a zero of order at least two at a point that is not an old vertex.

For $n=3$ we now get $b-h_Q\ge k+1$ from \eqn{10}, both for $\tau=2w$ and for higher order. The sum of these differences is at most two and $K\ge2$, a contradiction.

\tagt{The lengths at $\tau=2w$.} The two polynomials of minimal weight have no common zero outside the origin, because
\[
 1-d/a+f/a^2=-9k(k+1)/(8(2k+1)^2)\ne0.
\]
The ordinary local length of the zeros of the field is $2(w+1)$. Indeed, the substitution $y=t^w$ is finite and free of rank $w$, and after substitution the homogeneous parts of degrees $w+1$ and $2w$ have no common factor. If $h_Q=1$, passing to the logarithmic length lowers the length by exactly two. In coordinates in which the old line is $u=0$, the components are $uC,D$, so the difference is $i_Q(u,D)$, which equals two because the quadratic part restricts nontrivially to that direction.

\unit{The last possibilities for a multiple line}{56}
Let $n=4$ or $5$. Since $\sum\tau_Q=8$ and $\tau\ge2k+2$ at the poles, either there are two simple poles with $\tau=4$ each, or a single pole of order two or three.

With two simple poles, the logarithmic length produced by each is six or four. The value four can occur at most once, since it requires two units of $S$. The total would be at least ten. With a pole of order three we have $\tau=8$. It gives length ten or eight. In the second case there can be no other logarithmic zero, because $F$ is not singular outside $Y$ and $f\in I^2$ at every logarithmic zero. On $Y$ all logarithmic zeros are zeros of the normal component, and the pole has already used up the whole degree. None of the values is nine.

There remains a pole of order two, so $w=3$ and $6\le\tau\le8$. The other zeros of the normal component are not poles. Therefore they contribute at least $2(8-\tau)$ to the sum of the orders $b$. For $n=4$, \eqn{10} gives at the pole
\[
 b\ge 2\tau-17+\min(\tau,8).
\]
In total this would be at least five, but on the normal zeros $\sum b\le(5-n)+l\le4$.

For $n=5$ we have $b=h_Q$ everywhere on $Y$. There are no zeros of the normal component apart from the pole. Indeed, at such a zero we would need $h_Q\ge2\tau_Q\ge2$, with zero linearization by the deficit argument for $n\ge4$. Then $\tau_Q\ge2$, which is impossible because $h_Q\le3$. Hence $\tau=8$, and \eqn{10} gives $b\ge4$, again impossible.

We have excluded multiple components, so at $\nu=9$ the residual quintic consists of five distinct lines. \hfill$\square$
\section{Defect ten}\label{sec:ten}

At defect ten all lines have nine vertices, $S=0$, $m\le5$, and every additional invariant line meets the arrangement in exactly five vertices (Proposition~\ref{prop:nu10m5}). We first reduce, as at defect nine, to a residual quintic consisting of five lines in general position. The five lines give five plane quintics through the $19$ dual points of the arrangement, with prescribed quadruple points and tangents; a dimension count and two explicit minors show that such quintics cannot exist.

\unit{Defect ten through the same quintic}{57}
\begin{proposition}\label{prop:ten}
There is no critical pair with $\nu=10$.
\end{proposition}

\tagt{Reduction to five distinct lines.} We now have $S=0$. The proof of Proposition~\ref{prop:reduced} (\pg{48}--\pg{56}) applies without change up to its last step, which used $\nu=9$. For $\nu=10$ one still has to exclude the case of a single pole of length ten at an exterior point. More precisely, two contacts of order $\tau=4$ would give length $6+6=12$, since there can be no zero at a smooth point of the arrangement. There remains a pole with $k=3$, $w=4$, $\tau=8$, which has length ten at an exterior point $Q$.

In the notation of the local computation we have $a/f=-7/12$, and the homogeneous part of degree five of $J$ is a nonzero multiple of
\[
 y^4((a-f)x+\eta y).
\]
Indeed, this follows from the identity $\det(T,\mathrm dT\cdot T)=\frac12\det(\mathrm dT)\det(z,T)$ applied to the quadratic part $T$ of the field. Since $Q$ is exterior, the residual quintic must consist of four copies of $y=0$ and a transversal line $M$ through $Q$. Taking $M$ as the axis $x=0$ by a shear, we write the field as $(A,B)$ with quadratic part $(a xy,f y^2)$. If $A(0,y)$ had finite order $t\ge3$, the term of order $t+3$ in $J(0,y)=0$ would give $t=2-a/f=31/12$, which is impossible. Hence $M$ is invariant, and by Proposition~\ref{prop:nu10m5} it contains exactly five old vertices. At these vertices the zeros of the tangent field on $M$ are simple, because the linearization is a nonzero scalar, owing to the at least three invariant directions and to $S=0$. Apart from them, $M$ has only the double zero at $Q$. The total number of zeros is then seven, which contradicts the degree nine.

For a reduced quintic, the delta inequality of \pg{45} forces five lines, with local equality everywhere, and there are no logarithmic zeros on the arrangement. Concurrences of three or four residual lines are impossible by the local argument of \pg{46}. At a concurrence of five lines, a smooth generator of the ideal of zeros would give the same contradiction, with $r=5$; otherwise the field has order exactly two, because $J$ has order five there. In that case the components of the quadratic part are coprime, since a common factor would produce a repeated factor in the initial form of $J$, so the length is four instead of ten, which is impossible. Hence the five residual lines meet in ten distinct nodes, all of which are simple exterior zeros of the field.

\unit{Five quintics in the dual plane}{58}
We denote the residual lines by $L_i$, their dual points by $S_i$, and the set of the $19$ dual points of the old lines by $Z$. On each $L_i$ there are four nodes, at which the two branches give the two distinct eigendirections of the linearization. If $L_i$ is invariant, it meets the old lines in exactly five distinct points, by Proposition~\ref{prop:nu10m5}. By Lemma~\ref{lem:triangle}, at most two of the $L_i$ are invariant.

\tagt{The construction.} To each $i$ we associate a quintic $C_i$ through $Z$. If $L_i$ is invariant, we take the product of the five lines dual to the old vertices on it. If $L_i$ is not invariant, the normal component of the field, a section of degree eight on $L_i$, has a zero of order at least two, hence exactly two, at each of the four nodes, and does not vanish elsewhere. The map of directions on $L_i$ from \pg{53}, which sends a point to the line spanned by the field there, has degree $9-4=5$ after simplification. Its image is an irreducible quintic $C_i$, and it passes through $Z$ because at the intersection with an old line the field is tangent to that line.

For a non-invariant line, the curve $C_i$ has a point of multiplicity four at $S_i$, with tangents $S_i S_j$, $j\ne i$. Indeed, for $L_i$ given by $y=0$, we write the components of the field on it as $A_0=Wa$ and $B_0=Wd$, where $W$ is the product of the four linear factors of the nodes and $d$ is proportional to $W$. The image of the point $x$ in the dual plane is $(d,-a,-xd)$, so the points over $S_i$ are exactly the four simple roots of $d$. Projection from $S_i$ retains the parameter $x$, and at the roots of $d$ it gives precisely the directions towards the points $S_j$. By the genus formula, the rest of the curve is smooth.

In all cases $C_i(S_j)\ne0$ for $j\ne i$. In the invariant case this follows from the fact that $L_i\cap L_j$ is exterior, so $L_j$ passes through none of the old vertices on $L_i$. In the irreducible case, the line $S_i S_j$ already meets the quintic at $S_i$ with multiplicity at least five.

\unit{The dimension of the system of quintics}{59}
\tagt{Claim.} We have $h^0(\mathcal I_Z(5))\le3$.

\tagt{Proof of the claim.} At least three of the $L_i$ are non-invariant, so we may fix an irreducible quintic $C$ among those above. We write $H$ for the class of a plane section on $C$. The points of $Z$ are smooth on $C$, and $K_C=2H$. By restriction and Riemann--Roch on the integral Gorenstein curve $C$,
\[
 h^0(\mathcal I_Z(5))=1+h^0(5H-Z)=2+h^0(Z-3H).
\]
Suppose that $h^0(Z-3H)\ge2$, and take an effective divisor $T\sim Z-3H$, of degree four. By the same computation, at least three independent conics contain the scheme $T$, and this forces $T$ to be collinear: if it were not, the images in its coordinate ring of the polynomials of degree at most one in an affine chart would have dimension three, and those of degree at most two would have dimension four. For a collinear scheme of length four, every conic through it contains the line. Therefore $h^0(Z-3H)=2$, and the fifth intersection point of this line with $C$ is an effective divisor of degree one linearly equivalent to $4H-Z$. By surjectivity of the restriction we obtain a quartic $G$ through $Z$.

The four-dimensional space of quintics through $Z$ is then spanned by $C$ and by the products of $G$ with all linear forms. No $C_i$ is a multiple of $G$: in the reducible case, removing any component loses the old points on it. Hence $G(S_i)\ne0$ for all $i$, since otherwise all quintics through $Z$, which are combinations of $C_i$ and multiples of $G$, would vanish at $S_i$, whereas $C_j(S_i)\ne0$ for $j\ne i$.

We choose vectors representing the $S_i$ with $G(S_i)=1$. For $i\ne j$, some combination of $C_i$ and $C_j$, with both coefficients nonzero, is the product of $G$ with a linear form. On the line $S_i+tS_j$ this combination has only terms of degrees zero and five in $t$, with nonzero coefficients, by the tangencies already proved. Hence the restriction of $G$ divides a binomial $\alpha+\beta t^5$, and the normalization at $t=0$ and $t=\infty$ gives
\[
 G(S_i+tS_j)=1+ut+u^2t^2+u^3t^3+u^4t^4,\qquad u^4=1.
\]
Consequently the matrix $\bigl(\mathrm dG(S_i) S_j\bigr)_{1\le i,j\le4}$ has diagonal entries $4G(S_i)=4$ and all other entries of modulus one. It is strictly diagonally dominant, hence invertible, which is impossible because it is the product of a $4\times3$ and a $3\times4$ matrix. This proves the claim.

\unit{An incompatibility of coefficients}{60}
We can number the points so that the first three quintics span the space generated by all five, and the last two are irreducible. Indeed, the reducible quintics, of which there are at most two, are independent by evaluation at the points $S_i$, so we may complete them to a spanning set of at most three quintics. No three points $S_i$ are collinear, because no three residual lines are concurrent, so we can put them, in order, in the positions
\[
 e_1,\ e_2,\ e_3,\ (1,1,1),\ (1,a,b),
 \qquad ab(a-1)(b-1)(a-b)\ne0.
\]
We write $x_i$ for $x,y,z$ and $s_i$ for $1,a,b$, and take $(i,j,k)$ cyclic in $\{1,2,3\}$. For $i\le3$, the quintic $C_i$ is the sum of a binary form in $x_j,x_k$ and a multiple of
\[
 xyz(x_k-x_j)(s_jx_k-s_kx_j).
\]
This expresses exactly the multiplicity at least four at $e_i$ and the four tangency conditions.

For a quintic $P$ we denote by $A_i$ the coefficient of $xyz x_i^2$ and by $B_i$ that of $xyz x_j x_k$. We define
\[
 c_i=\frac{s_j A_j+s_k A_k-s_i A_i}{2s_j s_k},\quad
 R_i=B_i+(s_j+s_k)c_i .
\]
On $C_i$, $i\le3$, the operator $c_i$ recovers the coefficient of the special term above, while $c_j$ and all $R_j$ vanish; hence all $R_j$ vanish on the span of the first three quintics. We denote by $T(P)$ the vector of the four coefficients of $y^m z^{5-m}$ for $m=1,\ldots,4$, followed by $c_1$. This operator annihilates $C_2$ and $C_3$, so $T(C_4)$ and $T(C_5)$ are both multiples of $T(C_1)$, hence proportional.

Put $u=y-x$, $v=z-x$, $U=y-ax$, $V=z-bx$. For $C_4$ we use the five forms
\[
 u^m v^{5-m}\ (1\le m\le4),\qquad
 xuv(v-u)((a-1)v-(b-1)u).
\]
For $C_5$ we use
\[
 U^m V^{5-m}\ (1\le m\le4),\qquad
 xUV(aV-bU)((1-a)V-(1-b)U).
\]
The quintic $C_4$ is a combination of these five forms and of the two pure powers $u^5,v^5$, and similarly for $C_5$. In each case the two pure powers are annihilated by $R$ and $T$, and the coefficient of the last form is nonzero, because the multiplicity is exactly four.

\unit{Two explicit minors}{61}
We write $R_4,T_4$ for the matrices of the operators $R=(R_1,R_2,R_3)$ and $T$ on the five forms chosen for $C_4$. We define $R_5,T_5$ similarly. The matrix
\[
 \begin{pmatrix}
 R_4&0\\ 0&R_5\\ T_4&-T_5
 \end{pmatrix}
\]
has $11$ rows and $10$ columns, and it must have a nonzero kernel. Indeed, we multiply the coefficient vectors of $C_4$ and $C_5$ on the chosen forms by two scalars, not both zero, which make their images under $T$ equal; since the last coefficients are nonzero, the resulting vector is nonzero, and it is annihilated by $R$ because $C_4,C_5$ lie in the span of $C_1,C_2,C_3$.

However, the maximal minors obtained by deleting rows seven and ten are, in order,
\[
\begin{aligned}
 &32b(a-1)(a+1)(a-b)^2(b-1)(b^2-b+1),\\
 &-32a(a-1)(a-b)^2(b-1)(b+1)(a^2-a+1).
\end{aligned}
\]
The files \texttt{space.py} and \texttt{minors.py} verify these identities by exact symbolic computation; they are also easily checked with any computer algebra system.

Since $ab(a-1)(b-1)(a-b)\ne0$, the simultaneous vanishing of both minors forces $a$ and $b$ to be the two roots of $t^2-t+1$. Permuting the first two coordinates and the first two labels preserves all hypotheses and replaces $(a,b)$ by $(1/a,b/a)$, so $b/a$ would also be a root of $t^2-t+1$. But $b/a$ is a primitive cube root of unity, a contradiction. This proves Proposition~\ref{prop:ten}. \hfill$\square$

\section{Defect nine: five distinct residual lines}\label{sec:nine}

We now complete the case $\nu=9$. By Propositions~\ref{prop:reduced5} and \ref{prop:reduced}, the residual quintic consists of five distinct lines. Compared with defect ten, there is one unit of slack: the delta invariants add up to ten while the logarithmic zeros have total length nine. We show that this slack is concentrated at a single node, use a residue computation on a variable line to locate it, and then reduce to the computation in the dual plane of Section~\ref{sec:ten}. A lemma on fixed points of multiplier two (\pg{65}) controls the invariant residual lines.

\unit{Defect nine with five distinct lines}{64}
\tagt{Hypotheses.} We have $\nu=9$, $S\le3$, and $m\le5$ by the argument with the polar of the pencil. The residual inflection quintic consists of five distinct lines, all different from the old lines. The sum of the delta invariants is ten, while the sum of the lengths of the logarithmic zeros is nine. Hence there is a single point at which $\delta-\ell=1$, with equality everywhere else.

\tagt{Local types.} At a point of multiplicity $r\ge3$ of the five lines we have $\ell\ge\binom r2-1$. If the ideal $I$ has a smooth generator, the argument with $I=(u,v^\ell)$ of \pg{46} gives $\ell\le r-1$. Indeed, $2\ell>r$ requires a contact of order more than one with a single branch, and $f_u(0,v)$ has order $r-1$. Hence $r=3$ and $\ell=2$.

If both generators have order at least two, outside the arrangement we use the argument of \pg{57}: the only possibility with $J$ of order at most five would give $\ell=4$ at $r=5$, which is insufficient. At an old vertex the formula with $\alpha,\beta$ of \pg{45} gives order at least six. At a smooth point of the arrangement, in the notation of \pg{46}, the order is at least five, with part of degree five
\[
 A_2(A_2 B_{2,x}-B_2 A_{2,x}).
\]
If this is a product of five distinct factors, $A_2$ and $B_2$ have no common factor. Then $\ell=4$, again insufficient.

The nodes with $\ell=1$ are all exterior, as we saw in \pg{46}, since no tangent of a node can be an old line. Two situations remain: either all ten intersections are nodes and exactly one of them is not a logarithmic zero, or there is a triple concurrence of length two and seven exterior nodes of length one.

We call a residual line \emph{complete} if it has four exterior nodes with $\ell=1$. On a complete non-invariant line all four normal contacts have order two, since the normal component has degree eight. In particular, at each of the four nodes the two eigenvalues are opposite, by the relation $\mu=1-t$ of \pg{47}.

\unit{A test for the multiplier two}{65}
\begin{lemma}[Multiplier lemma]\label{lem:mult}
Let $\nu=9$. An additional invariant line $L$ meeting the arrangement in at most five distinct points does not contain a simple exterior zero of the field with opposite eigenvalues.
\end{lemma}

\tagt{The rational map.} We put $L$ at infinity and subtract a multiple of the Euler field to kill the last component of the homogeneous representative. Restricting the first two components to $L$ gives two binary forms of degree eight, not both zero. As in \pg{28}, at a point of $L$ through which $m_i$ old lines pass, the combination annihilating the direction of the point is divisible by the $m_i$-th power of its equation. The weights satisfy $\sum m_i=19$ and $m_i\le5$. After dividing by the common factor, of degree $g$, the map cannot be constant, since then at least $19-5$ orders would have to be absorbed by that factor. Riemann--Hurwitz gives
\[
 19-r-g\le14-2g
\]
for $r$ distinct points. Hence $r=5$ and $g=0$. If $P/Q$ is the map in the affine coordinate $t$ on $L$, then at each finite point $u$ of weight $m_i$ we have
\[
 (t-u)^{m_i}\mid P(t)-u Q(t).
\]
Zeros of the field on $L$ correspond to fixed points of the map $P/Q$, and a simple exterior zero is a fixed point other than the five marked points. In local projective coordinates around it, the tangent and normal eigenvalues are $Q(t)((P/Q)'(t)-1)$ and $-Q(t)$, up to the same factor. Opposite eigenvalues would therefore require a fixed point of multiplier $(P/Q)'=2$.

\tagt{Reduction to two variables.} The weights form one of the eight partitions of $19$ into five parts at most five, listed in the table of \pg{66}. We order them as $r,s,l,u,v$ increasingly and place the five points at $x,y,1,0,\infty$ in this order. We choose $P$ divisible by $t^u$, with $\deg P\le8$ and $\deg Q\le8-v$, and $P-Q$ divisible by $(t-1)^l$; these linear conditions leave $n=r+s-1$ free coefficients. The conditions at the points $x,y$, written by evaluating divided derivatives starting from order zero, give a matrix $\Lambda$ with $n+1$ rows and $n$ columns, which must have a nonzero kernel, so all its maximal minors must vanish.

\unit{Exact verification of the multiplier}{66}
We form the rational algebra $A$ in $x,y$ modulo these minors, after removing the factors of $h=xy(x-1)(y-1)(x-y)$, and obtain its dimension $D$ by reduction to a Gr\"obner basis over $\Q$. We denote by $m_0$ the sum of the dimensions of the quotients of $A$ by the sixth powers of the ideals of the points of $\{0,1\}^2$, computed with Taylor truncations of degree at most five; these points do not correspond to admissible configurations.

From the matrix $\Lambda$ we remove the first and last rows and take the vector of signed minors of size $n-1$, from which we build $P,Q$. At an admissible point this vector is either zero or spans the kernel of $\Lambda$. A fixed point of multiplier two would therefore force a common zero of
\[
 U=(P-tQ)/t,\qquad V=P'-tQ'-2Q.
\]
In the first case both polynomials vanish identically; in the second the fixed point sought is finite and nonzero.

We check the rank of the map of rational vector spaces
\[
 A[t]_{<7}^2\longrightarrow A[t]_{<14},\qquad
 (f,g)\longmapsto h^6(fU+gV).
\]
The image vanishes on all the truncations above, since $h^6$ does, so by the Chinese remainder theorem the rank is at most $14(D-m_0)$. A common zero of $U$ and $V$ at a specialization with $h\ne0$ would impose an additional independent linear condition on the image, given by evaluation at that point after extension to $\CC$. But the upper bound is attained in all eight cases.

\begin{center}\small
\begin{tabular}{c r r r c r r r}
\toprule
weights&$D$&$m_0$&rank&weights&$D$&$m_0$&rank\\\midrule
13555&60&0&840&24445&82&4&1092\\
14455&60&0&840&33355&84&6&1092\\
22555&72&0&1008&33445&84&6&1092\\
23455&85&5&1120&34444&84&12&1008\\\bottomrule
\end{tabular}
\end{center}
The script \texttt{dynam.py} uses the rank modulo the prime $1\,000\,003$ only as a lower bound for the rational rank. The monic Gr\"obner basis is computed over $\Q$, and the reduction steps for the multiplication matrices use only coefficients whose denominators are invertible modulo this prime. This proves the lemma. \hfill$\square$

\unit{The triple concurrence}{67}
A complete invariant line meets the arrangement in at most five points, since four of the nine zeros of its tangent field are already exterior. Thus, by Lemma~\ref{lem:mult}, no complete invariant line can meet a complete non-invariant line at a node of length one.

Suppose there is a triple concurrence $Q$ of length two. It cannot be an old vertex, because the linear parts of $\alpha,\beta$ are proportional, and the part of degree three of the formula with $\alpha,\beta$ of \pg{45} has a square factor or vanishes. Indeed, the linear parts are multiples of the same form $u$, the part of degree two of the field is divisible by $u$, and each term of degree three of the formula is therefore divisible by $u^2$.

Outside the arrangement, the linearization $M$ has rank one. If it is nilpotent, we may take $\theta=(A,B)$ with $(A_1,B_1)=(0,x)$, and the cubic part of $J$ is $-x^2 A_{2,y}$, which is impossible. Otherwise we take $(A_1,B_1)=(x,0)$. Then the cubic form is $x(x B_{2,x}-B_2)$. The line $x=0$ is residual, and $B_2(0,y)\ne0$ by the distinctness of the factors. It is invariant. If $A(0,y)$ had finite order $t\ge2$, the term $-ABA_x$ would have strictly minimal order $t+2$ in the restriction of $J$, a contradiction.

At a smooth point of an old line $y=0$ we work with $(A,yB)$ and $I=(A,B)$. The linear part of $A$ is nonzero, since otherwise $J/y$ has order at least four. The linear parts are proportional to the same form $u$, and the cubic part of $J/y$ is divisible by $u$. If $u$ were proportional to $y$, this would give an old component. We therefore choose $A_1=x$, $B_1=cx$. We have $B_2(0,1)-cA_2(0,1)\ne0$ by the length two. Again $x=0$ is invariant. Otherwise put $t=\operatorname{ord}A(0,y)\ge2$. In the formula for $J/y$ on $x=0$, the term $A(AB_x-BA_x)$ has order $t+2$, while $AB^2+yABB_y-yB^2 A_y$ has order at least $t+4$, because $B(0,y)=O(y^2)$.

\unit{From five residues to two}{68}
In both cases the invariant line found through $Q$ has at $Q$ a zero of order at least two if the point is exterior, and at least three if it lies on an old line, and it has two further exterior nodes. Hence it meets the arrangement in at most five points. The two residual lines not through $Q$ are complete, so by Lemma~\ref{lem:mult} they are both invariant. Together with the line found, they form a triangle forbidden by Lemma~\ref{lem:triangle}. Hence there is no triple concurrence.

There remain ten distinct nodes, with a single node $Q=L_4\cap L_5$ outside the scheme of logarithmic zeros. The three complete lines $L_1,L_2,L_3$ are non-invariant: an invariant and a non-invariant one would contradict Lemma~\ref{lem:mult}, and three invariant ones would contradict Lemma~\ref{lem:triangle}.

\tagt{Residues on a variable line.} The rest of the proof uses the residue theorem on a variable line $H$. We construct a meromorphic form on $H$ with poles only on the five residual lines, show that its residues on the three complete lines vanish (\pg{69}), and deduce strong restrictions on the other two lines (\pg{69}--\pg{71}). On a general line $H$ we take the normal component of the field, a section of degree eight, and divide it by $F|_H^2$. The result is a meromorphic differential form on $H$ (a section of degree $-2$), defined up to a constant, with possible poles only at the five intersections with the residual lines. In an affine chart in which a residual line $L$ is given by $y=0$, we write $\theta=(A,B)$, $W=F/y$, and parametrize $H$ by $(x+ct,t)$. The form is proportional to
\[
 \frac{(A-cB)(x+ct,t)}{t^2 W(x+ct,t)^2}\,dt .
\]
The residue at $t=0$ is therefore
\[
 \mathcal R(x,c)=
 \frac{A-cB}{W^2}\left(c\,U+V\right)\bigg|_{(x,0)},\qquad
 V=\frac{A_y}{A}-2\frac{W_y}{W},
\]
\[
 U=\begin{cases}
 B_x/B-2W_x/W,&L\ \text{non-invariant},\\
 (A_x-B_y)/A-2W_x/W,&L\ \text{invariant}.
 \end{cases}
\]
In the non-invariant case, the identity between this expression and the derivative of the form is exactly the equation $J|_L=0$, after comparing the coefficients of $c$. We choose the coordinates so that $A|_L$ is not identically zero.

\unit{Vanishing of the first three residues}{69}
For a complete line, $B|_L$ is proportional to $W|_L^2$, so $U=0$. The function $V$ is regular at every finite point. At a point with $B\ne0$ we use
\[
 A_y/A=\big(A B_x+B(B_y-A_x)\big)/B^2 .
\]
At each node we have $A_x=\lambda$, $B_y=-\lambda$, $B_x=0$ with $\lambda\ne0$. Let $x-c_0 y=0$ be the other line through the node, after translation. Its direction is an eigendirection, so $A_y=-2c_0\lambda$. The residue of $A_y/A$ in the variable $x$ is $-2c_0$, exactly that of $2W_y/W$. We choose the line at infinity avoiding the nodes and with its intersection with $L$ regular for the field. We have $\deg B|_L=8$, $\deg A_y|_L\le8$, and we can ensure $\deg A|_L=9$ by choosing the line at infinity not tangent to the field at that point. Indeed, the part of degree nine of the affine field is a multiple of the radial field by a form of degree eight, given by the normal component at infinity. Hence $V=O(1/x)$; being a polynomial, $V$ vanishes identically. We have shown that the residues at the three complete lines vanish identically.

\tagt{Regularity of the other two.} Take $L=L_4$ or $L_5$. At each of the three intersections with the complete lines we choose a chart in which the abscissa of the node is finite and the direction of $H$ is general. Then the residue $\mathcal R(x,c)$ is regular as a function of $x$ at the node. Indeed, by the residue theorem and the vanishing of the three residues above, it is the opposite of the residue at the other line among $L_4,L_5$. The intersection with that line remains simple and away from the others when $H$ passes through the node. We can choose the direction so that the intersection also remains finite. The residue there is computed in the same parametrization and depends regularly on $x$. If the other line is the line at infinity itself, the same conclusion follows from the expansion in $1/t$ for a general direction.

\unit{The remaining node is singular for the field}{70}
At the three nodes of $L$ with the complete lines, $A-cB$ has a simple zero on $L$ for general $c$, while $W^2$ has a double one. Since $\mathcal R(x,c)$ is regular there, $cU+V$ must vanish at each of these nodes for general $c$. In particular $U$ is regular and vanishes at them.

Suppose first that $L$ is non-invariant, and take the other incomplete line as the line at infinity. Then $W|_L$ has degree three, and $B|_L$ is divisible by $W|_L^2$, by the contacts of order at least two. The function $U$ is the logarithmic derivative of the polynomial ratio $B|_L/W|_L^2$, which has degree at most two; since its derivative vanishes at three distinct points, the ratio is a nonzero constant. Hence the normal component has orders exactly two at the three finite nodes and a zero of order two at $Q$. The point $Q$ is then a singular point of the field: at a finite contact of order two of a non-invariant component of the inflection divisor, if $A$ were a unit, the term $A^2B_x$ would have strictly minimal order in $J|_L$.

Suppose now that $L$ is invariant. We choose a chart with all the singularities and nodes on $L$ in the affine part; as above we can ensure that $A|_L$ has degree nine. Then $U=O(x^{-2})$, because the part of degree nine of the field is radial and $W|_L$ has degree four.

All zeros of $A|_L$ outside the three nodes with the complete lines lie on the arrangement, since an additional exterior zero would be a logarithmic zero, even if it were $Q$. At a smooth point of an old line, the component normal to the old line has nonzero logarithmic coefficient, because there is no logarithmic zero there. This is precisely the eigenvalue in the direction of $L$, so the zero of $A|_L$ is simple. At an old vertex the linearization is scalar, because $L$ adds a direction. The scalar is nonzero. At a double point we would otherwise have a logarithmic zero. At a vertex of order at least three, the Hamiltonian factor vanishes at the point because of the presence of the additional line, since this direction does not annihilate the product of the old equations. Again a zero scalar would give a logarithmic zero.

\unit{An exceptional triple vertex}{71}
Continuing with an invariant $L$: at an old vertex with nonzero scalar linearization, $(A_x-B_y)/A$ is regular. Hence $U\,dx$ has only simple poles, at most $S+1\le4$ of them, coming from the zeros at smooth old points and from $Q$. Since $U\,dx$ is regular at infinity and has the three zeros found above, it vanishes identically. Comparing residues at $Q$, where $W$ has a simple zero, we would need $A(Q)=0$, and $B_y=-A_x\ne0$ there if this zero of $A$ is simple. If it were multiple, then $A_x(Q)=0$, and the three distinct eigendirections found below would make the linearization at $Q$ the zero scalar; as shown in \pg{70}, a zero scalar at a point of the arrangement lying on the additional invariant line $L$ gives a logarithmic zero, which is excluded at $Q$. The direction of the other residual line through $Q$ is also an eigendirection: by definition if this line is invariant, and because of the order two of its normal component otherwise. Since $Q$, a zero of the field that is not a logarithmic zero, lies on at least one old line, we obtain three distinct eigendirections at $Q$ with two opposite nonzero eigenvalues, a contradiction.

Hence $L_4$ and $L_5$ are both non-invariant, and $Q$ is a singular point of the field lying on the arrangement. At $Q$ the linearization is scalar, because of the three eigendirections, and a nonzero scalar would contradict the relation $\mu=1-t$ for a contact of order two. Since $Q$ is not a logarithmic zero, a zero linearization excludes both smooth old points and double points. By $S\le3$, the only remaining situation is an old triple vertex at which all three units of deficit are used.

\tagt{Two quartics.} In local coordinates $L_4:x=0$, $L_5:y=0$, we write $T$ for the quadratic part of the field at $Q$. The polynomial $\det(z,T(z))$ is proportional, by a nonzero scalar, to the product of the three equations of the old lines through $Q$, because the Hamiltonian coefficient is nonzero in the logarithmic basis. In the three directions $T$ does not vanish, by the deficit computation. The components of $T$ are therefore coprime. The identity for the part of degree five of $J$ gives $\det(\mathrm dT)\sim xy$. If we write $T=U x^2+V xy+W y^2$, the coefficients of $x^2,y^2$ force $\det(U,V)=\det(V,W)=0$, while $\det(U,W)\ne0$. Hence $V=0$.

\unit{The same five tangency conditions}{72}
For $i=4,5$ the map of directions on $L_i$ has to be simplified by one linear factor at each of the three exterior nodes and by a factor of order two at $Q$. There are no further simplifications, since the normal component has exactly one double zero at each of the four nodes, which exhausts its degree eight. We obtain an irreducible quartic $G_i$, which has multiplicity exactly three at the dual point $S_i$ of $L_i$, with tangents towards $S_1,S_2,S_3$. This is seen as in \pg{58}: after simplifying the five factors, with multiplicities, the normal component retains exactly the three simple zeros at the exterior nodes.

The quartics pass through the $16$ dual points of the old lines not passing through $Q$. They do not pass through all of the other three, because the dual line $Y$ of $Q$ passes through $S_i$ and meets the quartic in at most one further point. We put $C_i=Y G_i$ for $i=4,5$, that is, $C_i$ is the divisor $Y+G_i$. For the three complete lines we use the irreducible quintics constructed in \pg{58}.

Thus the five quintics pass through the $19$ old dual points, and each of them has, at its own point $S_i$, multiplicity exactly four with tangents towards the other four points. For the first four quintics we have $C_i(S_j)\ne0$ for $i\ne j$ in this group, by intersecting with the line $S_iS_j$; for $C_4$ we use the fact that this line is not its component $Y$. (Note that $C_4(S_5)=0$, which is why we use only the first four quintics below.)

The proof of the bound $h^0(\mathcal I_Z(5))\le3$ in \pg{59} applies without change, using only the first four quintics in the diagonal dominance argument; note that a quartic through all the old points cannot divide $C_4$, whose only quartic factor is $G_4$. We then choose three spanning quintics among the five and apply the two minors of \pg{61}. That computation uses only the exact multiplicities four, the tangencies and the position of the five points, all of which are available here, and does not require irreducibility. This excludes the last case at $\nu=9$, and completes the proof that there is no critical pair with $\nu=9$. \hfill$\square$
\section{Defect eight with \texorpdfstring{$m\le5$}{m <= 5}}\label{sec:eight}

At defect eight the same strategy applies, but there are two units of slack instead of one, the total deficit $S$ may be as large as seven, and the residual quintic may a priori be irreducible or have components of higher degree. We first show that the quintic is reduced (\pg{73}--\pg{76}), then that it is a product of five lines (\pg{80}, \pg{81}); Lemma~\ref{lem:addline} on additional invariant lines (\pg{77}--\pg{79}) replaces the triangle lemma in several places. The configuration of five lines is then analysed through its \emph{missing nodes}, the nodes that are not zeros of $\theta$ in the logarithmic bundle (\pg{82}--\pg{102}). There are two units of slack, hence two missing nodes when all ten intersections are distinct, and the cases are distributed as follows.
\begin{center}\small
\begin{tabular}{p{112mm}l}
\toprule
Configuration of the five lines&Excluded in\\\midrule
Ten nodes, no invariant line, both missing nodes on one line&\pg{85}\\
Ten nodes, no invariant line, missing nodes on disjoint pairs of lines&\pg{85}--\pg{87}\\
Ten nodes, some invariant line, both missing nodes on one line&\pg{88}--\pg{90}\\
Ten nodes, some invariant line, missing nodes on disjoint pairs of lines&\pg{95}--\pg{102}\\
Two triple points, or a triple point of length one&\pg{92}\\
One triple point of length two and one missing node&\pg{93}, \pg{94}, \pg{101}\\\bottomrule
\end{tabular}
\end{center}

\unit{The reduction at defect eight for \texorpdfstring{$m\le5$}{m <= 5}}{73}\label{eight}
\begin{proposition}\label{prop:eightreduced}
At $\nu=8$ and $m\le5$, the residual quintic is reduced.
\end{proposition}

\tagt{The budget.} Write $s_i=9-r_i$. We have $S=24-W\le7$ and $P^2=S-8$. From \eqn{4}, with $y_i=s_i/(8-s_i)$, or by expanding the squares without taking positive parts, we have
\[
 8-S\ge\sum_i\frac{s_i^2}{8-s_i}+\sum_{ij\ \mathrm{double}}(y_i+y_j)^2.
\]
The weights are admissible because each $r_i\ge2$ and $S\le7$. Thus for $S=7$ all positive deficits equal one. At a double point no deficit can be four or more.

At an old vertex of order $h\ge3$ with zero linearization, the class $P$ can be replaced by $P+E_X$ in the argument of \os{8}. Indeed, the radial coefficient $\alpha$ vanishes at the point and lowers the pole by one, while the term with $dh/h$ is already logarithmic. Hence $2h-5\le8-S$, and $h\le4$ because $S\ge h$. For $h=4$ we have $S=4$. Otherwise $S=5$ and $P+E_X$ would have square zero, hence nonnegative intersection with all old strict transforms. This would allow deficit at most one on the four incident lines and zero on the rest, which is impossible.

No old line divides the residual quintic. On each of them there must be at least two multiple vertices with nonzero scalar, because the contribution of those with zero scalar to $\sum_X(m_X-2)$ on the line is at most three, and any other vertex contributes at most three. The argument with $u'+u^2=0$ applies. Nor are multiple additional invariant lines possible, since $5+S<19$.

At an old double point with linearization of rank one and one nonzero eigenvalue, the formula for $J/(xy)$ of \pg{53} shows that on the kernel axis the deficit is at least the order of $F$, hence at least two at any contact with a multiple component. Indeed, the equation of the component is not divisible by that axis, and the order of the restriction is at least the total order.

\unit{The double conic at defect eight}{74}
We apply the computation \eqn{7}--\eqn{9}. A pole of order $k\ge2$ is excluded for $\tau=3k$ by nilpotency, and for $\tau>3k$ because $b\ge2k+3>4+2$. For a simple pole with $c\notin\{-1/2,-1\}$, the case $\tau=3$ is treated as in \pg{51}, without changes, and $\tau\ge5$ is impossible because $b\ge2\tau-3>6$. For $c=-1/2,-1$ the bound becomes $\tau\le5$, because $b\ge2\tau-4$ for $\tau\ge5$. In the case of equality we need $h=4$ and $S=4$.

We check $\tau=4$ when $c\notin\{-1/2,-1\}$. We have $b\ge5$ and $h=3$ or $4$. From \eqn{8} we obtain $\operatorname{ord}_0 B_1\ge2$, $\operatorname{ord}_0 A_1\ge1$. In the coordinates $x,y$ the quadratic part of the field is $(\gamma xy+\eta y^2,\lambda y^2)$. Its determinant with $(x,y)$ has at most two directions of vanishing, or vanishes identically. The three or four old lines force the second alternative, so $\lambda=\gamma$ and $\eta=0$.

If an old line or the remaining residual line is tangent to the conic, we have $J(x,0)=0$, and the computation at order nine of \pg{51} applies, including for $\gamma=0$, giving $-\Re c\ge1/2$. Otherwise $b\ge5$ requires $h=4$, with the remaining line through the point. We write $\theta=\alpha R+\beta T$ for the local old product $h_0$, with $T$ the Hamiltonian field of degree three. On the conic
\[
 -4\beta h_0=\det(R,\theta)=xB_0+x^2A_0
\]
has order at least five, while $h_0$ has order four. Hence $\beta(0)=0$, so the cubic part is also radial. In the notation of \pg{51} this gives $d=a$, since $a$ and $d$ are the coefficients of $x^3$ and $x^2y$ in the two components. But $d-a=-c(c+1)(2c+5)/2$, so again $-\Re c\ge1/2$.

\unit{Conclusion of the non-reduced case at defect eight}{75}
At normal zeros without a pole, $2\tau\le b\le h+2$. For $h=1$ at least one unit of deficit is used. For $h=2$ the linearization is singular, so at least two are used. For $h=3,4$, at least $h$ units are used. For $h=0$ a single point with $\tau=1$ is possible. Thus the poles cover at least $18-S-1\ge10$ units. If one pole has $\tau=5$, together they cover at least $13$. In both cases there are at least three poles, contradicting the sum of the residues as in \pg{52}.

\tagt{The multiple line.} With the notation of \pg{53}--\pg{56}, we have $l\le S\le7$, because even at a double point at least two units are used. Hence the image, which recovers $19-l\ge12$ dual points, forces $K\ge2$. We have $h_Q\le4$ at each normal contact.

For $n=2$ we obtain $b-h_Q\ge2k$, with the possible exception $h_Q=4,\ \tau=2w$, where $b-h_Q\ge2k-1$. Indeed, for $\tau>2w$ the bound in \eqn{9} increases by at least two. The exception uses $S=4$, so it is unique. Since $\sum(b-h_Q)=3$, we must have $K=2$ and all bounds attained. The exception must therefore occur; at it $h_Q=4$ with zero linearization, which forces $S=4$ by \pg{73}, so all units of deficit are used there and $h_Q=0$ at every other zero of the normal component. In particular every other pole has $\tau=2w-1$. The normal use at the poles is six or seven, and an additional zero without a pole would have $h_Q=0$ and $b\ge2$, which is impossible.

For $n=3$ and $\tau=2w$ we have $h_Q\le1$, by the computation of the quadratic part in \pg{55}. For $\tau>2w$, \eqn{10} gives $b\ge k+5$. Thus $b-h_Q\ge k+1$ at each pole, incompatible with the sum two.

\unit{The normal order at multiplicity at least four}{76}
\tagt{A general estimate.} On a linear component of multiplicity $n\ge4$, each pole of order $k$ satisfies $\tau\ge3w-1=3k+2$. This observation would also shorten the argument of \pg{56}.

Indeed, take $c=1$ and use \eqn{8} at the indices two, three and four. For the unknowns $D_0,D_1,D_2$ we obtain a system whose free terms have order at least $3w-1$, because $k+2w=3w-1$ and $D_j$ has order at least $jw$ for $j\ge3$. The matrix at the origin has the rows $(c_j,c_{j-1},c_{j-2})$ for $2\le j\le4$. It is invertible. Indeed, the first two rows have the kernel spanned by $(1,d,f)$, with $d,f$ as in \pg{55}. From \eqn{7} we get
\[
 c_4=k(5k+1)(5k+2)(5k+3)/24,\qquad
 c_4+d c_3+f c_2=\frac{k(k+1)(17k^2+17k+2)}{72}\ne0.
\]
In particular all three unknowns have order at least $3w-1$.

Since $K\ge2$ and the sum of the normal orders is eight, the only possibility is a pole of order two with $\tau=8$. For $n=4$ we have $b\ge7$ from \eqn{10}, but $b\le h_Q+1\le5$. For $n=5$ we have $b\ge4$ and $b=h_Q$, so $h_Q=4$, $S=4$. We have $\operatorname{ord} B_1\ge5$, $\operatorname{ord} B_2\ge2$, $\operatorname{ord} A_0=6$ and $\operatorname{ord} A_1\ge3$ by \eqn{8}. The quadratic part is $(\eta y^2,0)$, which must vanish because of the four invariant directions. At least eight units of deficit would then be needed. This excludes the last possibility as well. \hfill$\square$

\unit{Excluding an additional invariant line}{77}
\begin{lemma}[Additional invariant lines]\label{lem:addline}
On an arrangement of $19$ lines with $m\le5$, a field of degree eight tangent to the arrangement and without divisorial zeros cannot have an additional invariant line meeting the arrangement in at most five points.
\end{lemma}

\tagt{Proof.} We take the additional line as the line at infinity $Z=0$. By the Riemann--Hurwitz argument in the proof of Lemma~\ref{lem:mult}, which uses only the bound $m\le5$, there are exactly five marked points, with weights $m_1,\ldots,m_5$ from the table of \pg{66}. In the coordinates $X,Y,Z$ we kill the $Z$-component by subtracting a multiple of the Euler field. The other two components form a vector
\[
  D=D_0(X,Y)+Z D_1(X,Y)+\cdots+Z^8 D_8,\qquad \deg D_j=8-j .
\]
The binary map $D_0=(P,Q)$ has degree eight, without common factor. For a marked point with coordinate $a_i$ we write $l_i=X-a_iY$, and $l_i=Y$ at infinity in the parameter $X/Y$. Let $G_{ij}=l_i(D_j)$. By tangency to the $m_i$ lines of direction $i$ we have
\[
 \sum_j Z^jG_{ij}=
 \left(l_i^{m_i}+\sum_{j=1}^{m_i}\sigma_{ij} Z^j l_i^{m_i-j}\right)
 \left(\sum_{j\ge0} Z^j H_{ij}\right).
\]
The first factor is the product of the normalized equations of these lines. Each $H_{i0}$ is nonzero at the marked point, by the equality in the ramification bound. Coefficients that do not exist are taken to be zero.

\tagt{Centring.} The two vectors $\partial_XD_0,\partial_YD_0$ and the vector $D_1$ satisfy $l_i(V)\equiv0\bmod l_i^{m_i-1}$. The determinant of any pair of them is a constant multiple of the product of the five powers, of total degree $14$. The Jacobian of $D_0$ is not the zero polynomial, since the binary map is not constant. By Cramer's rule, $D_1$ is a linear combination with constant coefficients of the derivatives. An affine translation kills it. Then $\sigma_{i1}=0$ and $H_{i1}=0$ for all $i$.

\unit{The systems for the transversal coefficients}{78}
For $2\le j\le5$ we form the linear system $M_j$ in the coefficients of $D_j$ and in the $\sigma_{ij}$ with $m_i\ge j$, given by
\[
    G_{ij}-\sigma_{ij} l_i^{m_i-j}H_{i0}\equiv0 \pmod{l_i^{m_i}},
\]
with the second term omitted if $m_i<j$. There are $19$ equations, given by the coefficients of orders $0,\ldots,m_i-1$ in $s=l_i$ after dehomogenizing by $Y=1$, respectively $X=1$ in the direction at infinity. The system is necessary when all lower positive orders vanish. In particular, at order two it is necessary without further hypotheses, after centring.

\tagt{Compatibility between orders two and four.} Let $u$ be the vector of unknowns at order two. At order four we use the more general equation, with the right-hand side of the previous congruence replaced by $\sigma_{i2}s^{m_i-2}H_{i2}$. This does not require the vanishing of order three, because $\sigma_{i1}=H_{i1}=0$. Here $H_{i2}=(G_{i2}-\sigma_{i2}s^{m_i-2}H_{i0})/s^{m_i}$ depends linearly on $u$. Concretely, for the coefficient of order $q<m_i$ in the right-hand side we have zero if $q+2<m_i$, and otherwise
\[
 \sigma_{i2}\bigl([s^{q+2}]G_{i2}-\sigma_{i2}[s^{q+4}]G_{i0}\bigr).
\]
In the cases where the system of order two is not already injective we have $m_i\ge2$ for all $i$. We introduce five vectors $u_i=\sigma_{i2}u$, replacing all products in this formula by their coordinates. We impose $M_2u_i=0$ and
\[
    (u_i)_{\sigma_{j2}}=(u_j)_{\sigma_{i2}}\qquad(i<j).
\]
These and the modified equations of order four form a single linear system. If it is injective, all $u_i$ vanish, so $\sigma_{i2}^2=0$. The determinants of $D_2$ with the derivatives of $D_0$ then have degree $13$ and are divisible by the same product of degree $14$ as in the centring. Hence $D_2=0$.

\unit{Arithmetic control for the coefficients}{79}
We use the algebra $A$, the polynomial $h$ and the notation $D,m_0,P,Q$ of the verification of the multiplier two. In the ideal $V=h^6A$ we work with multiplication operators. We have $\dim V\le D-m_0$, by the Taylor truncations of that verification. Modulo $p=1\,000\,003$, the matrix of multiplication by $h^6$ has rank exactly $d=D-m_0$. We choose a minor of order $d$ that is nonzero modulo $p$ and work on $V$ in the coordinates given by the columns of that minor, with row vectors. The coefficients obtained in characteristic zero can thus be reduced modulo $p$. The sum of the signed minors used for $P,Q$ acts invertibly on $V$, which is also checked modulo $p$. Therefore at every admissible specialization these minors give the nonzero solution, up to a scalar.

We replace each scalar in the systems by the multiplication matrix on $V$. At every admissible point, evaluation is a nonzero linear form on $V$, since $h\ne0$. Its column is a common eigenvector of the matrices, with eigenvalues given by evaluation. Every scalar solution therefore lifts to a solution of the block system, by multiplying each coordinate by this column.

In \texttt{jets.py} we compute the ranks modulo $p$. For the combined system we may restrict each $u_i$ to the modular kernel of order two and test injectivity of the remaining system. This is only a way of verifying injectivity of the whole system modulo $p$, hence also in characteristic zero. The table gives the modular nullity $k$ of $M_2$ and the number $N$ of columns after the restriction. In all cases with $k>0$ the rank obtained is $N$.
\begin{center}\small
\begin{tabular}{c r r r c r r r}
\toprule
weights&$d$&$k$&$N$&weights&$d$&$k$&$N$\\\midrule
13555&60&0&--&24445&78&0&--\\
14455&60&0&--&33355&78&30&1086\\
22555&72&24&1056&33445&78&6&1044\\
23455&80&0&--&34444&72&24&1128\\\bottomrule
\end{tabular}
\end{center}
The systems $M_3,M_4,M_5$ have maximal column rank. By induction all the coefficients $\sigma_{ij}$ vanish. We would then have coincident lines in the groups of at least two, which is impossible. \hfill$\square$

\unit{Eliminating the reduced case with three components}{80}
\begin{proposition}\label{prop:eightthree}
If $m\le5$ and $\nu=8$, the residual quintic is not the product of an irreducible cubic and two lines, nor of a line and two irreducible conics.
\end{proposition}

\tagt{Proof.} No old line is repeated in the inflection determinant. Indeed, for $S\le7$ the multiple vertices with zero linearization contribute in total at most three to $\sum(m_X-2)$ on any line, and a single nonzero scalar linearization at multiple vertices would allow at most three more, which is insufficient for the minimal sum nine.

\tagt{The contacts.}
By the genus formula and the local inequality we have equality $\delta_P=\ell_P$ everywhere, all components are rational, and no singularity of the quintic is an old vertex. At multiplicity two we have $\ell=1$ by the computation of the quadratic part, so two smooth branches meet only transversally.

We exclude multiplicities three and four. As in \pg{46}, we write $I=(u,v^\ell)$ and use the lower bounds $2\ell$ and $\ell$ for the orders of $f$ and $f_u$ on $u=0$. If the branches are smooth, let $d$ be the maximal contact of a pair. Contacts $c(\cdot,\cdot)$ of smooth branches satisfy $c(\beta,\gamma)\ge\min(c(\beta,\alpha),c(\alpha,\gamma))$. With three branches, numbered so that $c_{12}=d$, this gives $c_{13}=c_{23}$ and $\ell=\delta=d+2c_{13}$; note that $d$ may exceed two here (an inflectional tangent of the cubic, or two tangent conics). With four branches we have a node of the cubic and two lines, so $d\le2$ by B\'ezout and $\ell\ge6$. Suppose that all contacts $e_i$ of the branches with $u=0$ are at most $d$. For three branches, the same inequality gives $e_3\le c_{13}$ or $e_1,e_2\le c_{13}$, so $\sum e_i\le2d+c_{13}<2\ell$; for four branches $\sum e_i\le8<12\le2\ell$. Hence a unique branch has contact larger than $d$ with $u=0$, and the contact of every other branch with $u=0$ equals its contact with this branch. Differentiating this branch in the product gives a term of strictly minimal order, equal to the sum of its contacts with the other branches, strictly below $\ell$.

In the case of a cusp of the cubic and $s=1,2$ further lines, the contact of the cusp with $u=0$ is two or three, according to the direction of the tangent. If no line has contact larger than three with $u=0$, the sum is at most $s+5$, while $2\ell\ge2(1+2s+\binom s2)$. The possible equality at $s=1$ would require the same tangent at the cusp and for the line, raising $\ell$ to four. Thus some line has contact strictly larger than three, and differentiating it again gives order strictly below $\ell$, since the cusp itself contributes one to $\delta$.

\tagt{The lines and the inflections.}
Each residual line therefore has four distinct nodes. A node on an old line forces it to be invariant, as in \pg{47}. Otherwise, if it is non-invariant, the order of the normal contact is two at each node and the eigenvalues are opposite. The formula $(\mu-1)\kappa=(\mu+1)a$ of \pg{47}, applied with $\mu=-1$ at each intersection with a non-linear component, gives $\kappa=0$, that is, an inflection of that component. A conic has no inflections. If both lines next to the cubic were non-invariant, the cubic would have six distinct inflections, which is impossible: on the rational normalization, in a chart containing the six points, the Wronskian of the three cubics of the parametrization is nonzero and has degree at most $1+2+3-3=3$.

There is therefore an invariant line. It sees at most five old points, by the same count of zeros as in \pg{47}. This contradicts Lemma~\ref{lem:addline}. \hfill$\square$

\unit{A conic and three lines at defect eight}{81}
\begin{proposition}\label{prop:eightfive}
For $\nu=8$ and $m\le5$, the residual quintic is a product of five distinct lines.
\end{proposition}

\tagt{Proof.} By Proposition~\ref{prop:eightreduced} the quintic is reduced, and the delta inequality gives $5+c-\sum_jg_j\ge8$, so it has at least three components and they are rational if there are three. By Proposition~\ref{prop:eightthree}, the only case to exclude is an irreducible conic and three lines. We have $\sum\delta_P=9$, so there is exactly one point $Q$ with $\delta_Q-\ell_Q=1$, and equality elsewhere. All singularities outside $Q$ are nodes of length one, by the computations of \pg{46}, which use only the local equality.

If one of the three lines does not pass through $Q$, then it has four distinct nodes, two of them with the conic. By the contact computation of \pg{47} it is invariant. Each node uses one unit of the degree nine in addition to the number of distinct intersections with the old arrangement. Hence the line meets the arrangement in at most five points, which contradicts Lemma~\ref{lem:addline}.

The three lines must therefore pass through $Q$. If the conic also passed through $Q$, we would have $\ell_Q\ge5$. Since the order of the equation is four, the local ideal has a smooth generator $u$, as above. Indeed, if both generators had order at least two, the local determinants would give order at least five, also at an old vertex by the formula with $\alpha,\beta$. In the coordinates $I=(u,v^{\ell_Q})$, the order of $f(0,v)$ is at least ten. Some branch therefore has contact strictly larger than two with $u=0$. Since the mutual contacts are at most two and at most one pair is tangent, differentiating that branch gives in $f_u(0,v)$ a term of strictly minimal order, at most four, which is impossible.

There remains an ordinary triple point with $\ell_Q=2$. The local computation of \pg{67} applies without change, since all three branches are lines. We obtain an invariant line with a zero at $Q$ of order at least two if $Q$ is exterior, and three at a smooth old point. An old vertex is impossible, because of the square factor of the cubic part. The two nodes with the conic each use one more unit beyond the number of distinct intersections with the old lines. Again there are at most five such intersections, a contradiction. \hfill$\square$

\unit{Five lines at defect eight}{82}
Assume $m\le5$, $\nu=8$, and that $F$ consists of five distinct lines. We use Lemma~\ref{lem:addline} throughout. We say that a node is \emph{good} if it has logarithmic length one; such a node is exterior, by the computation of the quadratic part. A line with four good nodes is called complete; it meets the arrangement in at most five points if it is invariant, so by Lemma~\ref{lem:addline} it is non-invariant, and its residue vanishes identically, by the computation of \pg{69}.

\tagt{Local observation.} On a non-invariant residual line, a simple zero of the normal component lying outside the other residual components is impossible. Indeed, the field is singular at the point because $J$ vanishes on the line. For $\tau=1$ the ratio $P_0$ is therefore regular. Applying \eqn{7} with $n=1$ we get $b\ge2$. Since $b=h$, we have an old vertex. A scalar linearization is impossible because of the order one of the normal component. Hence the point is a double point, with linearization of rank one, because the part of degree two of $J$ vanishes. In coordinates along the old axes we write the field as $(xU,yV)$ with $U(0)=1$, $V(0)=0$. The part of degree one of $J/(xy)$ is $-yV_y(0)$, which is incompatible with a component transversal to both axes.

If a non-invariant line $L$ meets a line with zero residue at a good node, then $U\,dx$ is regular and vanishes there, by the residue theorem on a variable line, as in \pg{69} and \pg{70}: all the other residues remain regular for a general transversal through the node. The same argument applies when $L$ is invariant.

\tagt{Change of coordinate on an invariant line.} On $L:z=0$ we write the field as $(A,B)$, so $B(t,0)=0$, and $W=F/z$. The expression used in \pg{68},
\[
 U=\frac{A_t-B_z}{A}-2\frac{W_t}{W},
\]
is computed on $L$. For $t=1/s$, $z=w/s$, the change of frame of $\mathcal O(7)$ contributes $s^7$. By the chain rule, on $w=0$ we have
\[
 \widetilde A=-s^9 A,\qquad
 \widetilde B_w=s^7 B_z-s^8 A,\qquad
 \widetilde W=s^4 W.
\]
In the first ratio the additional term $8/s$ appears, compensated by the derivative of $s^4$ in the second. Thus $\widetilde U\,ds=U\,dt$. For affine changes of the coordinate on $L$ the check is immediate. In particular we can compute the residues also when a node is at infinity. At a simple zero of $A$ the residue is $1-\alpha-2\operatorname{ord}W$, where $\alpha$ is the ratio of the normal eigenvalue to the tangent one. On a non-invariant line, $B/W^2$ is the ratio of two sections of degree eight, defined up to a scalar.

\unit{Ten distinct nodes}{83}
From $\sum\delta=10$ and $\sum\ell=8$, exactly two nodes do not belong to the scheme of logarithmic zeros. We call them \emph{missing nodes}. There is at least one complete line. Let $L$ be non-invariant with three good nodes and a remaining node $Q$. Taking $Q$ at infinity on $L$, the ratio $B/W^2$ is a polynomial of degree at most two, and its logarithmic derivative vanishes at the intersection with the complete line. If the ratio is not constant, it must have degree two and two simple roots, because the logarithmic derivative of a power of a linear factor has no finite zeros. Both must be good nodes, by the local observation. At each of them the normal component has order three. Then the other line through that node is necessarily invariant, because two non-invariant lines at a node force the orders two by $\mu=1-t$ in both directions. Consequently, an exception to constancy requires two invariant neighbours, by the local observation.

If the ratio is constant, then $Q$ is a singularity of the field with normal order two on $L$, and it lies on the arrangement, since it is not a logarithmic zero. We claim that $Q$ is an old vertex of order at least three, with zero linearization. In the proof we do not assume that the other residual line through $Q$ is invariant.

Suppose first that at least two old lines pass through $Q$. Together with $L$ they give three eigendirections, so the linearization is scalar. It is zero, because a nonzero scalar has $\mu=1$, whereas the contact of order $t=2$ requires $\mu=1-t=-1$. At a double point a zero linearization would give a logarithmic zero, so the order of $Q$ is at least three.

Suppose now that $Q$ is a smooth point of an old line. The eigenvalue normal to the old line is nonzero, since $Q$ is not a logarithmic zero. If the linearization is invertible, then either $J$ has order two, which is impossible because the old line and two residual lines pass through $Q$, or the linearization is a nonzero scalar, which we have just excluded. If the linearization has rank one, then the eigenvalue of the old line is zero, so the eigendirection $L$ has a nonzero eigenvalue and the eigenvalue normal to $L$ is zero. Thus $\mu=0$, which again contradicts $\mu=-1$. This proves the claim.

\unit{Consequences of an old node}{84}
The vertex has order three. Otherwise the quadratic part of the field is radial, contradicting the normal order two on $L$. The Hamiltonian coefficient is nonzero, because the point is not a logarithmic zero. No direction other than the three old ones can be invariant. In coordinates with the residual components as axes, the computation of \pg{71} gives
\[
 T=U_0 x^2+W_0 y^2,\qquad \det(U_0,W_0)\ne0
\]
for the quadratic part. Indeed, $\det(z,T)$ is proportional, by a nonzero scalar, to the product of the three local old equations. The term of degree five of $J$ then forces $\det(\mathrm dT)\sim xy$, whence the conclusion by comparing coefficients. The vanishing of the mixed coefficient in $T$ shows that the function $V$ in the residue formula of \pg{68} is regular here as well. On $L:y=0$ the coefficient of $x^2$ in the first component is nonzero after choosing a general transversal direction. In the coordinates with both residual axes we pass, if necessary, to $x'=x+cy$. Now the residue of $A_{y'}/A$ is $-2c$, the same as that of $2W_{y'}/W$, because the other axis is $x'-cy'=0$.

Therefore, if the ratio $B/W^2$ is constant and $Q$ is the only missing node on $L$, the function $V$ vanishes identically, as in \pg{69}. The same argument applies if there are two missing nodes of this kind. Indeed, at each missing node one may choose the same general transversal direction, for which the initial coefficient of $A$ is nonzero, and at the other points the regularity computation and the estimate at infinity apply without change.

\tagt{The case without additional invariant lines.} Whatever the position of the missing nodes, each of them belongs to a line with three good nodes. Thus both are old triple vertices with zero linearization. Let $E_1,E_2$ be the exceptional curves over them. As in \pg{73}, the class $P+E_1+E_2$ may replace $P$, so $0\ge(P+E_1+E_2)^2=S-6$; since six units of deficit are already used at the two points, $S=6$. On every residual line the normal component has order exactly two at each of the four intersections. If $b$ missing nodes lie on it, the map of directions now gives an irreducible curve of degree $5-b$. Adding the lines dual to the missing nodes on that line, we again obtain quintics $C_i$ with multiplicity exactly four and the four prescribed tangents.

\unit{Four points with no two missing nodes among them}{85}
If the missing nodes lie on the same line, we choose the other four lines for the diagonal dominance argument of \pg{59}. Each of the two quartics that occur misses at least two old points, by intersection with the line dual to the missing node. Exactly as in \pg{72} it follows that $h^0(\mathcal I_Z(5))\le3$, and the two minors of \pg{61} exclude this case.

\tagt{The reduction for two disjoint pairs.} If the missing nodes lie on disjoint pairs of lines, the same argument with the minors forces the existence of a quartic through all old dual points. More precisely, if the space of quintics has dimension at least four, we use the irreducible quintic corresponding to the unique complete line and deduce the existence of the quartic by Riemann--Roch. For orientation we record the numerical data of this case, which are not used below. We have $S=6$ and $(P+E_1+E_2)^2=0$. The multiple vertices other than the two special triple ones have the counts
\[
  t_3'=9+3p,\qquad t_4=18-3p,\qquad t_5=p .
\]
On each old line the sum of the numbers $m_X-2$ over the remaining vertices is nine.

\unit{Four points with a single exceptional pair}{86}
\tagt{Excluding the quartic.} Assume that the two missing nodes lie on disjoint pairs and that there are no additional invariant lines. We have shown that there is a quartic $G$ through $Z$. As in \pg{59}, the space of quintics through $Z$ is then spanned by the irreducible quintic and the multiples of $G$ by linear forms. No quintic $C_i$ is a multiple of $G$. Indeed, for the reducible ones the only quartic factor is the irreducible curve of degree four, which does not cover the three old points corresponding to the missing node. We can therefore scale all quintics so that their differences are multiples of $G$.

We choose four dual points of residual lines. The first two are the point corresponding to the complete line and a point of the first pair. The last two form the other pair. We denote them $P_1,P_2,P_3,P_4$. By the argument of \pg{59}, $G(P_i)\ne0$, because for each $i$ there is a $j$ with $C_j(P_i)\ne0$. We choose representatives with $G(P_i)=1$.

For every pair other than $(3,4)$, the restriction to the corresponding line is
\[
 G(sP_i+tP_j)=g(s,\zeta_{ij}t),\qquad
 g(s,t)=s^4+s^3t+s^2t^2+st^3+t^4,\qquad \zeta_{ij}^4=1.
\]
Indeed, the difference of the two quintics restricts to two pure powers with nonzero coefficients. On the line $Y=P_3P_4$ both quintics are divisible by $Y$. They are distinct even after scaling, because after division the two irreducible quartics have distinct triple points, and a single irreducible quartic cannot have both triple points, by B\'ezout. Since $Y$ does not divide $G$, it follows that $(C_3-C_4)/Y$ is proportional to $G$. To see that $Y$ does not divide $G$, note that $G(P_3)=1$. The quotients $C_3/Y,C_4/Y$ have order three at $P_3,P_4$ respectively. Therefore the coefficient of $s^2t^2$ in $G(sP_3+tP_4)$ is zero.

\unit{A univariate computation in 16 cases}{87}
Rescaling $P_2,P_3,P_4$ by fourth roots of unity we obtain $\zeta_{1j}=1$. We use $P_1,P_2,P_3$ as a basis. Put $a=\zeta_{23}$, $b=\zeta_{24}$ and $P_4=(A,B,t)$. The coefficients linear in the second variable of the restrictions for the pairs $(1,4),(2,4)$ force
\[
 4A+B+t=1,\quad A+4B+at=b,\qquad
 A=\frac{4-b+(a-4)t}{15},\quad B=\frac{4b-1+(1-4a)t}{15}.
\]
In particular $ABt\ne0$, because no three points are collinear. We write
\[
 D=g(x,y)+g(x,z)+g(y,az)-x^4-y^4-z^4 .
\]
The quartic $G$ differs from $D$ only in the coefficients of the terms $u xyz$, for $u=x,y,z$. Comparing the quadratic terms on the three lines through $P_4$ we obtain
\[
 G=D+\sum_{u=x,y,z}
 \frac{e_u-\frac12D_{uu}(P_4)}{(xyz/u)(P_4)}\,u xyz,
 \qquad(e_x,e_y,e_z)=(1,b^2,0).
\]
In these formulas $t$ is a parameter and we differentiate only with respect to $x,y,z$. The three expressions
\[
 G_x(P_4)-1,\qquad G_y(P_4)-b^3,\qquad G(P_4)-1
\]
must vanish. However, their reduced numerators in $\mathbb Q(i)[t]$ have greatest common divisor one for all $4^2$ choices of $a,b$. The script \texttt{fourpoint.py} reproduces the computation, using only exact arithmetic. This excludes the case of two disjoint pairs without additional invariant lines. \hfill$\square$

\unit{Missing nodes on the same line}{88}
\tagt{The mixed case.} We now assume that the two missing nodes lie on the same residual line and that at least one residual line is invariant. There are two complete lines. If one of the two lines with exactly three good nodes is non-invariant, its ratio is constant, by the existence of the two complete lines. Hence its residue vanishes. The line common to the two missing nodes is also non-invariant, since the first missing node is an old triple point without an additional invariant direction. By assumption some residual line is invariant, so it must be the other line with three good nodes. By Lemma~\ref{lem:addline} it has at least six distinct old intersections, and since its tangent field has nine zeros and three of them are good nodes, it has exactly six. At most two of these are smooth old intersections, because $3+3\cdot5<19$. All zeros on the line are simple. At an old vertex the linearization is a nonzero scalar, and $U\,dx$ is regular unless the vertex is the missing node. The differential therefore has at most three simple poles and three zeros, so it vanishes.

\unit{Counting the poles on the invariant line}{89}
The vanishing of the differential $U\,dx$ on this invariant line is impossible. Indeed, at the missing node $W$ has a simple zero. The vanishing of $U$ therefore forces a zero of the tangent component $A$ there, to compensate the pole. The missing node thus lies on the arrangement, because all the zeros on the invariant line are the three good nodes and the six old intersections. The residue condition $1-\alpha-2=0$ forces $\alpha=-1$. The two nonzero opposite eigenvalues would give order exactly two for $J$, although two residual lines and an old line also pass through the node.

Hence, in the remaining mixed case, both lines with three good nodes are invariant. On each of them $U\,dx$ has two zeros and does not vanish identically, by the same argument. It therefore has at least four poles, all simple. These can lie only at smooth old points, at the missing node, and at the intersection of the two invariant lines. Exactly two smooth old points are needed. Here we do not assume that the missing node lies on the arrangement. If it is exterior and regular, the term $-2W'/W$ already provides a pole.

\unit{Two fixed points of multiplier two}{90}\label{repair}
We fix one of these invariant lines. The two complete lines determine two distinct good nodes on it. At each node the eigenvalues are opposite, so the map on the invariant line has two distinct fixed points of multiplier two.

There are six old intersections, two of them smooth, and three good nodes. All nine zeros of the field on the invariant line are simple. The four old vertices have weights summing to $17$, each between two and five. The linearization at each of them is a nonzero scalar, because of the three invariant directions and the simplicity of the zero. Thus the binary forms have no common factor at these vertices. The reduced map fixes four distinct points and has total ramification at least $17-4=13$ there. By Riemann--Hurwitz it has degree eight.

We can therefore use the interpolation of \S\ref{interpTwo}, which depends here only on the four marked points. We choose the coordinates $x,1,0,\infty$ for them. For the forms $P,Q$ and the polynomials $R,V$ defined there, the two nodes give two distinct finite common roots of $R$ and $V-2Q$.

At infinity the weight is five, so $\deg Q\le3$. The degrees in $t$ are five and seven, with leading coefficients $P_8$ and $8P_8$. At the corresponding value of $x$, the image of the Sylvester map of order $12$ is annihilated by the two independent evaluations. All cofactors of the square matrix therefore vanish. Differentiating the determinant, it follows that both the resultant and its derivative in $x$ vanish. Removing factors that are nonzero at this specialization preserves the order of vanishing. But for the weights $2555,3455,4445$ the resultants so obtained have degrees $66,80,78$, and in each case $\gcd(Z,Z')=1$, by the exact computation of \S\ref{interpTwo}. This contradiction excludes the whole branch. \hfill$\square$
\unit{Triple concurrences and local lengths}{91}
\tagt{The concurrences.} When there is a concurrence of at least three lines, it is triple. Indeed, the computation of \pg{64} with a smooth generator gives $\ell\le r-1$, too little for $r\ge4$ because $\ell\ge\binom r2-2$. Without a smooth generator one needs either $r=5$ with length four, or order above five, which is impossible. A triple point has length one or two. A triple point of length two gives an invariant line through the point having there a zero of order at least two if the point is exterior, or of order at least three at a smooth old point, by \pg{67} and \pg{68}. Only this direction can be invariant. Indeed, it is the direction of the kernel of the linearization. Outside the arrangement, in the cubic form $x(xB_{2,x}-B_2)$ the other factor is $a x^2+b y^2$ with $ab\ne0$, so the other two directions are not eigendirections. At a smooth old point the second eigendirection is the old line itself.

\unit{The triple point of length one}{92}
If there are two triple points, both have length two, since there are only two units of slack. Every invariant line obtained from them sees at most five old intersections: if it is the line common to the two triple points, these use together at least four zeros in addition to the old intersections, and otherwise its triple point uses at least two such zeros and there are two further good nodes. This contradicts Lemma~\ref{lem:addline}.

If there is a triple point of length one, all other intersections are good nodes. The two lines not passing through the triple point are complete. Outside the arrangement, the linearization at the triple point must be a nonzero scalar, by the length and the absence of a quadratic part. Hence all three lines are invariant, by the computation $\mu=1-t$. On each of them there are six distinct old intersections, all zeros being simple. The differential $U\,dx$ has two or more zeros and at most three simple poles, as above. But at the triple point its residue is $-4$, which is impossible.

At a smooth old point, length one forces a nonzero quadratic part in the formula for $J/y$. At an old vertex of order at least three, independent linear parts of $\alpha,\beta$ give, in the formula for $J/(mh)$, a cubic part proportional to $\alpha_1^2\beta_1$. Indeed, the field has radial quadratic part $\alpha_1 R$, and $c(0)=0$ in the notation of the formula. Both situations are impossible.

At an old double point the quadratic part of the field is $(xU_1,yV_1)$ for two independent linear forms. At most one of the directions of the three residual lines can be an eigendirection of this quadratic map, because its determinant with the radial vector is $xy(V_1-U_1)$. On another residual line through the point the normal order is exactly two there. The ratio $B/W^2$ therefore has a single pole, of order two. In the coordinate with that point at infinity the ratio would be a polynomial of degree two whose derivative vanishes at the intersections with the two complete lines. Contradiction.

\unit{Excluding the last concurrence}{93}
\tagt{A local strengthening.} On a non-invariant component of $F$ we study the normal zeros lying outside the intersections with the other components. Simple zeros have been excluded. At any other zero the field is singular and the residual direction is an eigendirection. The point does not belong to the scheme of logarithmic zeros, because $F$ is smooth there. In particular it lies on the arrangement. At a smooth old point the eigenvalue in the residual direction is nonzero, being the logarithmic coefficient normal to the old line. Hence $\mu=1-t$ implies two nonzero eigenvalues. This situation is not excluded by this computation alone, and in this case one unit of deficit is used.

At an old vertex the linearization is scalar, hence zero by the same computation. A double point would give a logarithmic zero. At a triple point the order of the determinant would have to be four, but it is at least five. At a quadruple point, the quadratic part being radial, the order is at least six. At a vertex of order five, zero linearization is excluded by the budget. Hence an additional normal zero can occur only at a smooth old point, using at least one unit of deficit.

\tagt{A single triple point of length two.} There is one further missing node. The invariant line $L$ given by the triple point $T$ must contain that node, since otherwise it would see at most five old intersections. Hence $L$ sees six old intersections. We denote by $M$ the other line through the missing node, by $N$ the complete line, and by $A,B$ the other two lines through the triple point. The latter are not eigendirections of the linearization, as we have already seen. Hence $A,B$ are non-invariant and both have normal order one at the triple point.

\unit{The orders imposed on the two lines}{94}
The line $M$ is invariant. Otherwise, having three good nodes and meeting the complete line, its ratio is constant, because $A,B$ are non-invariant. The missing node would then be an old triple point without an additional invariant direction, which is impossible because of $L$.

On $A$ we put the triple point $T$ at infinity. The ratio $B_{\rm normal}/W^2$ is now a polynomial of degree three. Its logarithmic derivative vanishes at $A\cap N$. A single triple root is impossible. There are no simple roots outside $A\cap M$, by the local observation. The roots are therefore $A\cap M$, of order one, and one further double root, at a smooth old point. The same conclusion applies to $B$. In particular, at the two intersections with $M$ the normal order on $A,B$ is three. On $M$ the map of degree at most eight therefore has two multipliers three and one multiplier two at the three good nodes. Indeed, the ratio of the eigenvalue tangent to $M$ to the normal one is $-2$ at the first two nodes and $-1$ at the last.

The invariant line $M$ sees exactly six old intersections. The missing node lies on the arrangement, because $L$ and $M$ are invariant and there is no logarithmic zero there. Having two additional eigendirections, the linearization is a nonzero scalar.

\unit{Balance for the five lines}{95}
With ten nodes, two disjoint pairs and at least one invariant line, each of the four incomplete lines is either invariant or has a non-constant ratio. Indeed, a constant ratio would force an old triple point at the missing node, without an additional invariant line. The other line of the pair would also have normal order two there, hence constant ratio and zero residue. A possible non-invariant line of the opposite pair would have constant ratio, because it does not meet two invariant lines at good nodes. The second missing node would then also be an old triple point without an additional invariant direction, contrary to the existence of an invariant line. Hence the opposite pair would consist of two invariant lines. On each of them we would then have three intersections with non-invariant lines with zero residue, so $U\,dx$ would have three zeros and at most three simple poles. Identical vanishing is impossible, as we have already seen.

It follows that, if an incomplete line is non-invariant, the other pair consists of two invariant lines. Moreover, both its intersections with them have normal contact three. In particular, the values required for the multipliers of the fixed points on each of these invariant lines include the multiplier two and one multiplier three for each non-invariant incomplete line of the opposite pair.

In conclusion, in the case of five lines, two triple points and any triple point of length one are excluded. For a single triple point of length two the configuration with two invariant lines described above remains. The case of two missing nodes on the same line was excluded in \S\ref{repair}. For two disjoint pairs, at least one of the pairs consists of two invariant lines.

\unit{Six old intersections on an invariant line}{96}
\begin{lemma}\label{lem:sixold}
Let $L$ be an invariant residual line meeting the other four residual lines in four distinct points. Assume that three of them are good nodes, including the intersection with a complete line, and that the fourth, denoted $q$, lies on the old arrangement and on another invariant residual line. Then $L$ meets the old arrangement in exactly six points, and each of them is an old vertex.
\end{lemma}

By the exclusion of invariant lines with at most five old intersections and by the three good nodes, the number of old intersections is exactly six. All nine zeros of the field on $L$ are simple. At every intersection with at least two old lines the linearization is a nonzero scalar, because of the three invariant directions. This also applies at $q$.

Let $h$ be the number of smooth old points among the six. We have $h\le2$. As in the proof of Lemma~\ref{lem:mult} we consider the map given by the binary forms $P,Q$ of degree eight. We mark only the points lying on at least two old lines. Their weights $m_i$ count the old lines through them. Thus the sum of the weights is $19-h$ and the number of marked points is $6-h$. At each marked point the two forms do not vanish simultaneously, because the normal eigenvalue is nonzero. Even after simplification the map cannot be constant, having at least four marked fixed points. By Riemann--Hurwitz, the ramification at these points, at least $\sum (m_i-1)=13$, excludes any common factor.

Suppose $h=1$ or $2$. On $L$, in the coordinate $t$, we put
\[
 A=P-tQ,\quad V=P'-tQ',\quad
 R=A\big/\prod_{u_i\ne\infty}(t-u_i),
\]
where the $u_i$ are the marked points. We place three of them at $1,0,\infty$. The point at infinity has weight at least two, so $\deg Q\le6$, and $P_8\ne0$ by the absence of common factors. We have $\deg R=3+h$, and the roots of $R$ are simple.

\unit{Vanishing of the differential at the complete node}{97}
At the intersection with the complete line, with coordinate $c$, we have $V(c)=2Q(c)$ and $A'(c)=Q(c)\ne0$. Let $u,v$ be the other two good nodes on $L$. The formula for $U$ gives
\[
  \frac{Q'(c)}{2Q(c)}
       =\frac1{c-u}+\frac1{c-v}+\frac1{c-q},                       \tag{11}
\]
with the term corresponding to $\infty$ equal to zero. Indeed, in the transversal chart $t=X/Y$, $z=Z/Y$, with $L:Z=0$ and the representative having zero $Z$-component, the field has tangent component $A$ on the line and normal derivative $-Q$. The expansion of $(A'+Q)/A$ at $c$ has principal part $2/(t-c)$ and constant term $Q'(c)/Q(c)$. The differential $U\,dt$ vanishes at $c$, by the vanishing of the residue on the complete line. This gives \eqn{11}.

If $q$ is unmarked, it must be another root of $R$ at which $V=0$, by the scalar linearization at that point. We exclude this possibility separately.

\tagt{The interpolation.} For $h=2$ we order the weights increasingly and place the points at $x,1,0,\infty$. For $h=1$ we use $x,y,1,0,\infty$. As in the proof of Lemma~\ref{lem:mult}, we first impose the conditions at $1,0,\infty$ through a basis, and then add in turn the conditions at the remaining points. For $h=1$ we omit the last condition, of highest order at $y$. This gives $17$ equations in total in the $18$ unknowns of the initial pair. The rank is $17$ at every admissible specialization. Indeed, for any two solutions the exterior product vanishes at the marked points with total order at least $17$, but has degree $16$. Since the required pair has no common factor, all solutions are proportional to it.

\unit{Two smooth points. A univariate computation}{98}\label{interpTwo}
Recall $R=(P-tQ)/(t(t-1)(t-x))$ and $V=P'-tQ'$ for $h=2$. We use the vector of signed minors, divided by their common divisor, to compute $P,Q$. Every common factor removed is nonzero at an admissible specialization, by the rank established.

For $h=2$ the weights are $2555,3455,4445$. We compute
\[
  Z(x)=\operatorname{Res}_t(R,V-2Q)
\]
and remove all powers of factors in common with
\[
 x(x-1)P_8 Q(0)Q(1)Q(x),\qquad P_8=[t^8]P.
\]
The remaining degrees of $Z$ are $66,80,78$ in the order above. For each $Z$ so cleaned, \texttt{rev/h2u.py} also verifies $\gcd(Z,\partial_x Z)=1$. For this test we used only the weights, the rank $17$ and the normalization of the marked points. The position of $q$ and formula \eqn{11} play no role. In all cases the common divisor with $\operatorname{Res}_t(R,V)$ is constant, which excludes an unmarked $q$.

For marked $q$, put $j=Q'(t)/(2Q(t))-1/(t-q)$ and $s_i=R^{(i+1)}(t)/((i+1)!\,R'(t))$, $1\le i\le4$. At $t=c$ these four functions $s_i$ are the elementary symmetric functions of the four numbers $1/(c-w)$, for $w$ a root of $R$ different from $c$. By \eqn{11}, $j(c)$ must be the sum of two of these numbers. For $d=j^2-s_1 j+s_2$ this implies
\[
 d^3-s_2d^2+(s_1s_3-4s_4)d-(s_1^2s_4+s_3^2-4s_2s_4)=0.
\]
The identity follows immediately by expansion, the three roots being the sums of the products over the three partitions into two pairs. We clear denominators and reduce the numerator modulo $R$ by pseudo-division with leading coefficient $P_8$. The common divisor with $Z$ of the resultant with $R$ is constant for each of the four choices of $q$ and for each list. The computation is in \texttt{h2u.py}.

\unit{One smooth point. Elimination in two variables}{99}
For $h=1$ the possible weights are
\[
 22455,\quad 23355,\quad 23445,\quad 24444,\quad 33345,\quad33444.
\]
We denote by $D$ the determinant imposed by all $18$ conditions, after using the basis for $1,0,\infty$, and put $H=\operatorname{Res}_t(R,V-2Q)$. From $D,H$ we remove the powers of the factors of $xy(x-1)(y-1)(x-y)$ and take $Z=\operatorname{Res}_y(D,H)$. From $Z$ we remove the powers of $x$ and $x-1$. For each irreducible factor $f$ of the result we work in $K=\mathbb Q[x]/(f)$. We normalize $D$ as a monic polynomial in $y$. When necessary we remove from it the factors in common with
\[
 y(y-1)(y-x)P_8 Q(0)Q(1)Q(x)Q(y).
\]
We obtain a monic $D_0\in K[y]$. Every admissible value of $y$ annihilates both $D_0$ and $H$.

\tagt{The finite test.} We choose a prime $p$ and a root $a$ of $f$ modulo $p$ such that all rational denominators in the coefficients of $D_0$, expressed in the power basis of $x$, are invertible. We reduce modulo $p$ by $x\mapsto a$ and compute $g=\gcd_y(D_0,H)$. If $g$ is constant we are done. Otherwise we check that it splits into distinct linear factors. For each root $b$ we substitute $x=a$, $y=b$ in $P,Q,R$ and check
\[
 \deg R=4,\qquad \gcd(R,V)=1 .
\]
This also excludes an unmarked $q$ here. We compute $\gcd(R,V-2Q)$, which is constant or linear. In the latter case we use its root $c$, checking that it differs from all finite marked points and that $Q(c)R'(c)\ne0$.

\unit{Justification of the modular reduction}{100}
For each marked $q$ we compute
\[
 k=\frac{R''(c)}{2R'(c)}-\frac{Q'(c)}{2Q(c)}+\frac1{c-q}.
\]
In \eqn{11} two of the three roots of $R$ different from $c$ occur. Hence $k$ must equal $1/(c-w)$ for the last root $w$. The test verifies in all cases that either $k=0$ or $R(c-1/k)\ne0$.

This is a certificate in characteristic zero. Indeed, we choose $f$ primitive with integer coefficients. The specialization $x\mapsto a$ modulo $p$ defines a morphism from the subring of $K$ obtained from $\mathbb Z[x]/(f)$ by inverting the denominators used. If there were a solution in characteristic zero, $y$ would be integral over this ring by $D_0$. By lifting prime ideals, the reduction would extend to $y$ with values in the algebraic closure of the residue field. The image must be a root of $g$. Since the leading coefficient of $R$ has nonzero image, we can invert it and extend the reduction in the same way to all roots of $R$. The root $c$ remains simple. All differences with $c$ in \eqn{11} are invertible after reduction, by the previous tests and the simplicity of $c$. In particular, $k(c-w)=1$ would be preserved, which is impossible.

The script \texttt{h1r.py} redoes the eliminations and the tests. Each line \texttt{ok} records the degree of the irreducible factor, the degrees of the monic $D$ and of $D_0$, the numbers $p,a$ and the degree of $g$. The auxiliary modular reductions used to avoid certain exact divisions can only keep more factors in $D_0$. The factors to be removed are computed by common divisors in $K[y]$ or obtained from pseudo-remainder sequences, with exact verification of both divisibilities before removal. In the order of the six lists, $12,16,15,16,15,21$ distinct irreducible factors are checked. In each list a single modular test requires the case $\deg g=1$; in all others $\deg g=0$. \hfill$\square$

\unit{Conclusion of the case of five lines}{101}
On an invariant line $L$ satisfying the hypotheses of Lemma~\ref{lem:sixold} we associate to each zero the ratio $\alpha$ of the normal eigenvalue to the tangent eigenvalue. At the six old intersections $\alpha=1$. At the three good nodes the residue of $U\,dt$ is $-1-\alpha$. At the old intersection $q$ it is $-2$, and at the others it is zero. For this count we may use a coordinate in which all points are finite, with $U=O(t^{-2})$ at infinity, as at defect nine. Hence the sum of the three ratios at the good nodes is $-5$. At the node with the complete line we have $\alpha=-1$, and $U\,dt$ vanishes there.

In the case of a triple point of length two we apply this to the line $M$ of \pg{94}, which satisfies the hypotheses of Lemma~\ref{lem:sixold}. Besides the ratio $-1$, the other two ratios are $-1/2$, because the normal orders on the two non-invariant lines are three. The sum is not $-5$.

We therefore consider two disjoint pairs. At least one pair consists of two invariant lines $C,D$. Lemma~\ref{lem:sixold} applies to both, their common node being old because it is singular without being a logarithmic zero. We denote by $A,B$ the other two incomplete lines and by $N$ the complete line. If both $A,B$ are non-invariant, we again have on $C$ the ratios $-1,-1/2,-1/2$, which is impossible.

We take the line through the two missing nodes as the line at infinity and place $C,D$ at $x=0,1$, and $A,B$ at $y=0,1$. If among $A,B$ only $A$ is non-invariant, then on $C,D$ the ratios are $-1/2,-7/2,-1$, in the order $A,B,N$. On each vertical line the differential $U\,dy$ therefore has exactly the finite poles $0,1$, with residues $-1/2,5/2$. Its only finite zero is $y=-1/4$. The line $N$ would be horizontal, concurrent with $A,B$ at infinity, which is impossible.

\unit{Four invariant residual lines}{102}
If all four are invariant, we write the ratios on the vertical lines at the intersections with the horizontal ones in the form
\[
 \begin{pmatrix}a&b\\ c&d\end{pmatrix}.
\]
All of them are nonzero, and on the horizontal lines their inverses are used. We obtain
\[
 a+b=c+d=-4,\qquad 1/a+1/c=1/b+1/d=-4.
\]
By substitution, $a^2+4a+1=0$ and $d=a$, $b=c=1/a$.

On $C$ the differential in the coordinate $y$ is
\[
 \left(\frac{-1-a}{y}+\frac{-1-b}{y-1}\right)dy.
\]
There can be no further term, because it has at most simple poles, including at infinity. Hence $N$ meets $C$ at $(0,t)$ with $t=-(1+a)/2$. On $D$ the two coefficients are interchanged, so $N$ passes through $(1,1-t)$. On $A$ one obtains in the same way the point $(1-t,0)$. But $t^2-t=1/2$, and the ordinate on the line through the first two points at the abscissa $1-t$ is
\[
 t+(1-2t)(1-t)=2.
\]
This contradiction excludes the last configuration of five lines. \hfill$\square$
\section{Four deletions at defect eight}\label{sec:fourdel}

The results of this section and of \pg{110}--\pg{112} are not needed for the proof of Theorem~\ref{thm:main}, since the defect eight is settled for $m\le5$ by Section~\ref{sec:eight}. They provide an independent, largely computational check of part of that case, through an enumeration at defect eight with multiplicities at most four, and they show that the method of Section~\ref{sec:fivesix} extends to this defect.

\unit{Four deletions at defect eight}{103}\label{extra}
\begin{proposition}\label{prop:eightdel}
In a critical pair on $19$ lines with $\nu=8$, four lines can be deleted successively, each at cost nine. There remain $15$ lines of weight $70$.
\end{proposition}

\tagt{Proof.} By the polar bound we have $m\le6$. We write $s_i=9-r_i$ and call the $a$ lines with $s_i=0$ \emph{active}, the other $b=19-a$ \emph{short}. We have $S=24-W\ge0$ and $a\ge19-S=W-5$. Moreover $17\le W\le24$: the value $W=16=8+\nu$ would force $S=0$ by \eqn{5} for small $y$, whereas $S=24-W=8$. For the numbers of vertices of each order we have
\[
 t_4=W-3t_5-6t_6,\quad t_3=65-3t_4-6t_5-10t_6,\quad
 t_2=3W-24-t_5-3t_6.
\]
On the line $i$ we denote by $d_i$ the number of double points and by $c_{im}$ the number of vertices of order $m\ge3$. Then
\[
 c_{i3}=9+s_i-2c_{i4}-3c_{i5}-4c_{i6},\qquad
 d_i=c_{i4}+2c_{i5}+3c_{i6}-2s_i.
\]
We have $s_i\le5$, because a vertex covers at most five partners, and $d_i\le8-s_i$, because not all vertices are double points. On an active line $d_i\le6$.

Let $D$ be the graph of double points among the active lines, with $e$ edges and degrees $g_i$. Suppose the four deletions do not exist. Then every independent set of four elements of $D$ contains a complete triple vertex or is a complete quadruple vertex. By \emph{complete} we mean that all lines of the arrangement through that vertex belong to the set. Two such distinct blocks have at most one element in common. There are no five independent elements. On five elements there is room for a single block of four and no other block, or for at most two triples, which together would cover at most four of the five subsets of cardinality four.

A non-double vertex therefore contains $j\le3$ active lines, or $j=4$ and it is a complete quadruple point. In a block of four, every active line outside it has at least two neighbours in $D$ inside the block. Otherwise, together with three non-neighbours, we would have four deletions. At a vertex of order at least four with $j=3$, every active line outside has at least one neighbour among the three, for the same reason.

\unit{The system of linear constraints}{104}
Let $B_{mj}$ be the number of vertices of order $m\ge3$ with $j$ active lines. On the active line $i$ we count by $k_i,l_i,u_i$ the vertices with $(m,j)$ equal to $(4,4)$, $(m\ge4,3)$, $(3,3)$ respectively. Put $h_i=a-1-g_i$. The number $v_{ij}$ of non-double vertices with $j$ active lines on $i$ is given by
\[
 v_{i4}=k_i,\quad v_{i3}=l_i+u_i,\quad
 v_{i2}=h_i-3k_i-2(l_i+u_i),\quad v_{i1}=9-d_i-\sum_{j=2}^4v_{ij}.
\]
In particular $k_i\le c_{i4}$, $l_i+k_i\le\sum_{m\ge4}c_{im}$ and $u_i\le c_{i3}$. The inequalities of the previous subsection give
\[
 \sum g_i k_i\ge2(a-4)B_{44},\qquad
 \sum g_i l_i\ge(a-3)\sum_{m\ge4}B_{m3},
\]
with sums over the active lines.

Let $\omega_j$ be the number of undirected paths of length two in $D$ with non-adjacent endpoints whose intersection contains $j$ active lines. Write $\omega=\sum_{j=2}^4\omega_j$. For a vertex with $j$ active lines, if an exterior active line has $c$ neighbours among them, its contribution is $\binom c2\ge rc-\binom{r+1}2$. Thus for $j=2,3,4$ and $r=1,2,3$ we have
\[
 \omega_j\ge r\sum_i g_i v_{ij}-\binom{r+1}2(a-j)\sum_m B_{mj}.
\]
After deleting $i$, the $h_i$ remaining active lines with nine vertices do not admit three deletions. In the graph of non-double points, the triangles have disjoint edges. There are at least $k_i$ vertex-disjoint triangles, coming from complete quadruple points through $i$. Removing a triangle from such a graph on $h$ vertices removes at most $h$ edges. Applying then Mantel's bound, modified at three vertices, gives at least
\[
 F(h,k)=\binom h2-kh+3\binom k2-M(h-3k)
\]
double points, where $M(z)=\lfloor z^2/4\rfloor$ for $z\ne3$ and $M(3)=3$.

\unit{Integer certificates for the linear constraints}{105}
Summing over $i$, the number of occurrences of old double points is $ae-\sum g_i^2+3T_D$, where $T_D$ counts the triangles of $D$. Using $\omega=\sum_i\binom{g_i}2-3T_D$ and adding $3B_{33}$ new double points we get
\[
 2\sum_i F(h_i,k_i)+2\omega\le\sum_i g_i h_i+6B_{33}.
\]
We use two further tests from \eqn{4}. In the expanded form we bound each $(y_i+y_j)^2$ on a double point from below by $4\lambda(y_i+y_j)-4\lambda^2$ and take $y_i=(s_i+2\lambda d_i)/(8-s_i)$. For $\lambda=0,1/8$ we have $\sum y_i\le7/3+19/4<9$. Hence
\[
 \sum_i \left(\frac{(s_i+2\lambda d_i)^2}{8-s_i}-2\lambda^2d_i\right)\le W-16.
\]
Here the sum runs over all lines.

For fixed $W,a,t_5,t_6$, the unknowns are the frequencies of the line profiles, the $B_{mj}$, the $\omega_j$, and the number of double points between short lines. We equate the incidences by $m$ on active and on short lines, by $j$ on active lines, and for each of the types $k,l,u$. We equate the sum of $d_i-g_i$ over the active lines with the sum of $d_i$ over the short lines minus twice the number of double points between short lines. We impose the counts $a,b,t_m$, the sum $S$ and the inequalities above.

The file \texttt{bounds.py} verifies in integer arithmetic $474$ certificates from \texttt{cert.json}. We write the conditions as equalities and inequalities of the form $\ge$. Multiplying the rows by the integer coefficients of the certificate, nonnegative on the inequalities, we obtain $\sum c_j x_j\ge R$ with $R>19^3\max(0,\max_j c_j)$. This is impossible, because the sum of the frequencies, of the numbers of vertices and of the paths counted once is at most $19+\binom{19}2+19\binom{18}2<19^3$. The procedure excludes whole profiles, or separately excludes the two ends of the range of $e=\sum g_i/2$. The approximate computation used in the search for multipliers plays no role in the verification.

\unit{Generating the graphs of double points}{106}
The remaining ranges are given in the table. In the rows without vertices of order six, the pairs in the last column are the bounds for $e$, in the order of the values of $t_5$.
\begin{center}
\begin{tabular}{ccccc}
\toprule
$W$&$a$&$t_6$&$t_5$&$[e_{\min},e_{\max}]$\\\midrule
18&13&0&$0,1,2,3,4$&$[21,26],[21,25],[21,24],[21,23],[21,21]$\\
18&13&1&0&$[22,22]$\\
18&14&0&$0,1$&$[25,27],[25,25]$\\
19&14&0&$0,1,2$&$[25,28],[25,27],[25,25]$\\
20&15&0&0&$[30,30]$\\\bottomrule
\end{tabular}
\end{center}
For a clique of $D$, the vertices of order $\ge4$ of the lines of the clique are distinct. Hence $\sum_{\rm clique}g_i\le\sum_{\rm clique}d_i\le W\le a+5$.

We use \texttt{geng} from nauty 2.8.8 \cite{MP14} with \texttt{filter.cpp}. For $a=13,14,15$ the degree bounds are $6,5,4$ and the ranges of edges are $[21,26],[25,28],[30,30]$. For $a=14,15$ the degree bound follows from $2d_i\le9+t_5$ in the absence of sextuple points. On every intermediate induced subgraph with at least seven vertices we check the bound on cliques, the absence of independent sets of five, and the existence of a family of triples without repeated pairs covering all independent sets of four by inclusion. The last condition is necessary because a complete quadruple point can be represented by any three of its elements. The test chooses the first uncovered set and tries each of the four possible triples. All these conditions pass to induced subgraphs.

This gives $15\,977$, zero and one graph, respectively. For $a=15$ the result is the disjoint union of three cliques of order five. For $a=13$ we also use
\[
 \sum_i(2g_i-9)_+\le3(t_5+2t_6)\le3(26-e).
\]
Indeed, $c_{i3}=9-2d_i+c_{i5}+2c_{i6}$ on the active lines, each vertex of order five or six sees at most three active lines, and the last bound follows from the table.

\unit{Completion on the thirteen active lines}{107}
Let $K=B_{44}$ and $L=\sum_{m\ge4}B_{m3}$. Over all vertices of order at least four we sum $(j-2)_+\ge m-2-(m-j)$. Since $\sum_{m\ge4}(m-3)c_{im}=d_i+2s_i$, we obtain
\[
 2K+L\ge 2t_4+3t_5+4t_6-\sum_{\rm short}d_i-2S
 \ge 2e-2W-t_5-2t_6\ge3e-62.
\]
We have used $\sum_{\rm short}d_i\le2t_2-2e$.

In \texttt{complete.cpp} we again cover the independent sets of four, now by complete triples or by the quadruple point itself. A quadruple point requires at least two neighbours in it for each element outside it. An additional triple of active lines at a vertex can be chosen only among the maximal independent triples. Indeed, in an independent set of four it would already have a pair in common with the chosen block. We add such triples without repeated pairs, imposing the bound above, where all additional triples are provisionally counted towards $L$.

If the active line $i$ carries $f_i$ triples of active lines and $k_i$ quadruple points, then $2k_i+f_i\ge3$, because in the restriction it has $12-2k_i-f_i\le9$ vertices. We also have $k_i+f_i\le9-g_i$. When the first bound is not attained, we choose such a line and branch on the first remaining triple through it. Without such a deficit we branch on the first remaining triple, also testing the present configuration if it satisfies the global bound. Each additional triple on $i$ uses two partners still available, which justifies the upper bound in the code.

Ten graphs remain, with $365\,680$ choices, of which $25\,936$ have $e=24$ and $339\,744$ have $e=25$. The code verifies $K=0$ in all of them. From the table, $t_6=0$ and $t_5\le26-e$.

\unit{The last incidences and the net of order five}{108}
For each choice on the thirteen active lines, there remain $12-g_i-2f_i$ vertices with two active lines on $i$ apart from the double points, and $f_i-3$ vertices with a single active line. Each such vertex requires at least one short line. Of the six short partners of $i$ there remain
\[
 6-(12-g_i-2f_i)-(f_i-3)=g_i+f_i-3
\]
to be distributed additionally among its vertices. We try these numbers exhaustively, common to all active lines through the same vertex. The complete triples used for the covering remain unchanged. Each final order is at most five, and at most $26-e$ vertices can have order five. We choose a line, fix all still free unknowns on it with the prescribed sum, and continue. No choice passes this test, even without identifying the short lines individually.

\tagt{The fifteen active lines.} Here $t_4=20$, $t_3=5$, $t_2=36$, and $g_i=d_i=4$ on each active line. Each of them has four quadruple vertices and one triple vertex. The four short lines each have $s_i=1$ and $d_i\le3$. The sum of the double points incident to them is $72-60=12$, so each has three double points and five quadruple points. There are no four independent active lines. Each quadruple point therefore contains three active lines, one from each clique, and one short line. All triple points are on active lines.

The products of the lines of the first two cliques are two completely reducible quintics meeting transversally in $25$ points, and through each of these points passes one line of the third clique. The four short lines cover $20$ of the $25$ points, and the other five are collinear, by the Cayley--Bacharach theorem. Indeed, otherwise take three of the five points that are not collinear. The line through the first two of them, together with one line through each of the two remaining points chosen to avoid the third point, gives with the four short lines a septic through $24$ of the $25$ points but not through the last one, which is impossible. Since each active line contains exactly one of the five remaining points, the line through them, together with the four short lines, completes a $(4,5)$-net. By \cite[Prop.~4.1]{KNP}, the cross-ratio $\kappa$ of this net would satisfy $\kappa^{20}=(\kappa-1)^{20}=1$. Over $\CC$ this gives $|\kappa|=|\kappa-1|=1$, so $\kappa$ is a primitive sixth root of unity, and then $\kappa^{20}=\kappa^{2}\ne1$, a contradiction; see also \cite[Thm.~4.2]{KNP}. \hfill$\square$

\section{Computations at defects seven and eight}\label{sec:comp78}

At defect seven, Proposition~\ref{prop:four} allows the method of Section~\ref{sec:fivesix} to be carried out; here we report the case $m\le5$, while vertices of order six are treated in Section~\ref{sec:sext}. The computations at defect eight in this section are supplementary.

\unit{The computation at defects seven and eight}{109}\label{seven}
\tagt{Two closed ranges.} At $\nu=7$ we use the method of \oss{16}{20} with $m\le6$ up to $15$ lines, and then continue here only with $m\le5$. For $\nu=8$ we require $m\le4$ on the whole branch of this table, and we start from the four deletions of Proposition~\ref{prop:eightdel}, since then $d_0=15$. We say that a list has \emph{cap} $c$ if it contains the families with all multiplicities at most $c$. The columns are taken after adding the stopped families and before the last two-parameter test.
\begin{center}\small
\begin{tabular}{r r r r}
\toprule
$d$&$\nu=7$, $m\le6$&$\nu=7$, $m\le5$&$\nu=8$, $m\le4$\\\midrule
12&172&&138\\
13&16\,046&&223\\
14&608\,721&&8\,603\\
15&9\,013\,101&1\,372\,580&192\,481\\
16&&2\,625\,852&539\,923\\
17&&141\,068&120\,805\\
18&&1\,591&2\,819\\
19&&80&50\\\bottomrule
\end{tabular}
\end{center}
At defect seven, the $66\,472\,694$ records produced at the step towards $15$ lines are attempted additions that pass the score and membership filters; before adding the stopped cases, $8\,958\,491$ classes remain. Together with the stopped cases, their decomposition by the number $0,1,2,3$ of sextuple vertices is $1\,372\,580$, $6\,516\,306$, $1\,124\,180$ and $35$ respectively. Only the first group is continued here.

The program \texttt{bivar.py} closes all terminal cases. At defect seven we have $66$ contradictions by simplification of factors, nine forced collinearities and five contradictions by a Gr\"obner basis; at defect eight the corresponding numbers are $31$, $15$ and four. The control rule of \os{14} remains valid, so none of these $130$ classes can be realized. In particular, there is no critical pair with $\nu=7$ and $m\le5$.

\unit{When a single deletion removes all quintuple points}{110}
This subsection and the next two are supplementary. At $\nu=8$ and $m=5$ we can use the lists with cap four to obtain a further exclusion. Let $J$ be a set of four lines that can be deleted simultaneously at cost nine, and suppose that some $L\in J$ passes through all vertices of order five.

Then $D=\A-L$ has maximal multiplicity at most four and admits the three remaining deletions. It is therefore in the list with $2\,819$ rows at $18$. From there we try all partitions of cost nine with the new cap five. For the test of the other parents, as well as for the choice of the score, we use only the lines with nine vertices that pass through all quintuple points and with which a sequence of four deletions can begin.

Indeed, for each such line, deleting it alone produces a parent in the same list at $18$, regardless of the order preferred by the generation. We ignore children without quintuple points and require $17\le W\le24$. The results of \texttt{rise.cpp} are
\begin{center}\small
\begin{tabular}{lr}
\toprule
partitions&1\,210\,313\\
records before canonization&6\,067\\
classes after canonization&5\,446\\
impossible at the first test&5\,445\\
impossible at the two-parameter test&1\\\bottomrule
\end{tabular}
\end{center}
The last test uses the frame $O,P,F,G$ and the free choices $Q$ on $OP$ and $I$ on $AF$. An equation reduces to a nonzero constant after removing the forbidden factors.

Hence no line of an admissible set $J$ can pass through all quintuple points. The condition on $J$ is essential for this check. Mere membership in the pencil of a quintuple point does not guarantee that the line can be deleted at cost nine, nor that the sequence can continue.

\unit{Two deletions that remove all quintuple points}{111}
At $\nu=8$, $m=5$ we now assume that there is a pair $L,I$ in an admissible set $J$ of four deletions that covers all points of order five, while each of them separately misses at least one such point.

\tagt{At 18 lines.} We start from the $120\,805$ types at $17$ lines with cap four. We try adding $I$, at cost nine. We keep the cap five and require the existence of a quintuple point. We compare among themselves the initial deletions of cost nine which remove all quintuple points and with which a sequence of three can begin. We require $11\le W\le24$. Indeed, in passing from $18$ to $19$ lines, the increase of $W$ is $c_4+2c_5\le6$ on the last line, from $c_3+2c_4+3c_5=9$.

\tagt{At 19 lines.} In each parent we choose, when possible, a pivot $I$ among the previous deletions on which the colours of the restriction to $17$ are distinct. Every new line $L$ meets $I$ at a non-double point, since $I$ was already saturated. Deleting $I$ instead of $L$ therefore gives another acceptable parent. Indeed, it admits $L$ as initial deletion and, after it, the two deletions that could follow $I$. If this parent had no quintuple points, we would be in the excluded case with a single line.

Thus the overlap of \os{18} applies, with the partitions on $17$ labels written in base ten. In the absence of a usable pivot we try all ordinary partitions. For the parent and score tests only the first deletions of a pair satisfying the conditions of this subsection are taken.

\unit{The results of the two additions}{112}
At the last stage we further require $17\le W\le24$ and at least $W-5$ saturated lines. For \texttt{rise18.cpp} and \texttt{link2.cpp}, the numbers after the score and membership filter, and then after the algebraic test and canonization, are
\begin{center}\small
\begin{tabular}{r r r r}
\toprule
$d$&records&after test&classes\\\midrule
18&23\,506\,889&213\,424&210\,819\\
19&20\,178&1\,459&1\,437\\\bottomrule
\end{tabular}
\end{center}
By \texttt{bivar.py} we obtain $1\,087$ contradictions using forbidden factors, $245$ forced additional collinearities and $105$ contradictions by Gr\"obner bases. This excludes the whole branch.

\tagt{Scope of the conclusion.} In every admissible set of four deletions, every pair misses at least one point of order five. This is a necessary combinatorial condition, which can be used together with the geometric description of the inflection quintic. On its own it does not exclude the case in which the points of order five cannot be covered in this way.

\tagt{Control at earlier stages.} For the $80$ and $50$ terminal classes of the table of \pg{109} we also ran \texttt{pairs19.py}, using SymPy. The numbers of verdicts by constant factor, additional collinearity, unit basis and ideal test are $(66,9,4,1)$ and $(31,15,3,1)$ respectively, so we have two symbolic treatments of the same incidences. For the $1\,437$ rows of the present table we also ran the independent computation \texttt{terminal\_new.py}.
\section{Sextuple centres at defect seven}\label{sec:sext}

It remains to treat $\nu=7$ with $m=6$, where by \pg{39} there is no additional invariant line through a vertex of order six, so $q=0$. We distinguish according to the number and position of the vertices of order six: a single one (\pg{113}--\pg{117}), two (\pg{118}, \pg{119}), three collinear ones (\pg{119}, \pg{120}), and three non-collinear ones (\pg{121}, \pg{122}). In this section a line of cost nine, that is, with nine vertices, is called \emph{saturated}.

\unit{A single vertex of order six at defect seven}{113}\label{sext}
We assume $\nu=7$, $m=6$ and $q=0$, and consider first the case in which there is a single vertex $M$ of order six. The six lines through it are the bases and the other $13$ are the transversals. The polar curve of the pencil of $M$ is a cubic without a linear component through $M$, so outside the bases the multiplicities are at most four. The exterior weight is $22$, and $S'\le1$ by the polar bound.

\tagt{A saturated base.} Deleting it we reach $18$ lines of weight $96$ and maximal multiplicity at most five. We use all $1\,591$ records of the list at this level, \texttt{p7/V18.g6}. We check that the deletion can be continued by two more of cost nine, as required by the list at $18$. The $13$ transversals are divided into eight groups according to their intersection with the deleted base. In a group of size at least two, all saturated transversals remain saturated. If a group has at least three elements, we can delete two saturated ones from it, because $S'\le1$ and one element still remains. Otherwise there are five groups of two, at least four of them with both elements saturated. A transversal of such a pair meets at least six transversals of other such pairs. It has at most three double points outside the bases, so we find a non-double intersection between the pairs. The two corresponding transversals can be deleted successively, at cost nine each.

We add a line of cost nine creating a single block of order six. Among the saturated bases we choose by score and fingerprint of the parent, checking membership of all parents so obtained. We also impose $S'\le1$, $e'=5+S'$ and the bound four outside the bases. The program \texttt{single.cpp} gives seven records before canonization and five after it. Four are excluded by reconstruction. In the last one, with the frame $R,S,O,P$, we take $Q$ free on $OP$ and $D$ free on $AB$. The symbolic reconstruction of \texttt{pairs19.py} forces the forbidden collinearity $DKL$.

\tagt{No saturated base.} For every restriction keeping the bases, these have cost at most eight. At weight $9d-66$, where $d$ is the number of lines, we use as initial list the $9\,013\,101$ rows of \texttt{n7/V15.g6}. We impose uniqueness of the centre, at most eight vertices on each base and, outside the bases, multiplicity at most four and excess at most six. $5\,549\,348$ rows are kept.

\unit{Choosing the transversals to delete}{114}
We put an edge between two transversals that meet at an exterior double point. We mark separately the exterior triple and quadruple points as subsets of labels. Let $\epsilon=S'\in\{0,1\}$. Each label occurs in three groups, except for a single label of degree two when $\epsilon=1$. If there are $u$ quadruple points, the numbers of triple and double points are
\[
 t=5+\epsilon-2u,\qquad s=12-2\epsilon+u.
\]
Indeed, $t+2u=e'=5+\epsilon$ and $s+2t+3u=22$.

\tagt{The test at 16.} We look for three saturated transversals that can be deleted simultaneously and leave at least five saturated transversals. No group may be deleted entirely. A remaining label loses its saturation exactly when it remains alone in one of its incident groups.

With \texttt{geng -D3 13 10:14} we obtain $43\,961$ simple graphs for the double points. We try both values of $\epsilon$ and the possibilities for the label of degree two. Two choices with the same open neighbourhood are equivalent by a transposition. After the numerical bounds there are $224\,894$ trials.

The program \texttt{sh2.cpp} settles $213\,508$ of them directly. In an independent set of three saturated labels, let $a$ be the number of those that still have room for multiple groups, and $g$ the total number of free places on them. If $t>0$ and $a=3$, we do not apply the shortcut. Otherwise no triple can be deleted entirely. Besides the initially unsaturated label, when it exists, and the neighbours of the three, at most
\[
 \min\left(\binom a2,\ \lfloor g/2\rfloor,\ t+\boldsymbol{1}_{u>0}\right)
\]
labels can be lost because of the multiple groups. Each of them requires at least one further distinct pair and two free places, and a quadruple point requires all three labels. If the union of the lost labels thus has at most five elements, the test succeeds.

\unit{The exceptional graphs}{115}
For the other trials we add the triple and quadruple points explicitly. We choose the first label with free places, complete a group containing it using only free pairs, and repeat. As long as the first label does not change, we order the groups increasingly by mask. If a label requires $j$ groups, it must have at least $2j$ possible partners. The procedure is exhaustive, because the ordering can be imposed on any completion. There are $319\,080\,231$ completed records, before any further identification. $25\,632$ of them do not pass the test at $16$.

\tagt{A chain chosen for each exception.} For the exterior configuration on a subset we use a fingerprint with four rounds on the groups of cardinality at least two, the double points included. In \texttt{feature.hpp} one starts with one on each label. In each round we sum the values over each group and apply the function \texttt{mix}; then at each label we add the old value and the results of the incident groups and apply \texttt{mix} again. The result is the final sum over the labels.

For each remaining record we verify explicitly the existence of a chain of four simultaneously admissible deletions passing through all sizes $18,17,16,15$ via the prescribed lists of fingerprints. These lists have $7,9,6,3$ values respectively. Only the existence of a chain is used, without any injectivity hypothesis. The independent verification of the chains is in \texttt{witness.cpp}.

We keep the $40$ initial records at $15$ that pass the filter. In the additions we impose no tie-breaking among the deletions. We generate all extensions of cost nine respecting uniqueness of the centre, the bounds eight and nine, the bound four outside the bases, and the list of fingerprints at the next size. After canonization we have $3\,805$, $2\,005$, $11$ rows at $16,17,18$ lines, in order. Reconstruction leaves $41,1,0$. Thus $19$ lines are never reached.

\unit{The branch with five saturated transversals at 16}{116}
There remain the chains which have at least five saturated transversals at $16$ lines. One can descend to $15$ by deleting any of them. At $17$ and $18$ we require that one can descend to such a level $16$ by deletions of cost nine only. At $18$ the deficit on the transversals is at most four, since the last deletion from $19$ increases it by at most three.

At $16$, $17$ and $18$ we compare the score and the fingerprint of the parent only among the deletions towards the required lists. We check all of them by the membership fingerprint with five rounds. At $17$ we additionally control the restrictions of the required weight at $15$ lines obtained by two simultaneous deletions which, separately, do not lead to admitted levels $16$. At $19$ we try all additions, without tie-breaking, and require in addition $17\le W\le21$, because $S\ge6$.

\tagt{Acceleration by overlap.} At each step up to $18$ we can also generate the extensions through an old saturated pivot that can be deleted while keeping the chain rule. Indeed, after adding the new transversal $X$, the pivot remains saturated and meets $X$ at a non-double vertex. Hence it can also be deleted first. From $16$ to $17$ we choose such a pivot only if its deletion in the parent at $16$ leaves at least four saturated transversals. Then adding $X$ gives another parent with at least five. From $17$ to $18$ we choose the pivot whose deletion in the parent at $17$ leaves at least five saturated transversals.

On the common part of the two parents, that is after deleting the pivot and $X$, we require that the colour values after five rounds be distinct for all labels. An identification is then determined by the order of the colours. We read from the index all candidate partitions for $X$ on the common part and try all places for reinserting the pivot into the nine groups. Incompatible overlaps are rejected by the partition conditions.

\unit{Two pivots and the terminal control}{117}
In the passage from $16$ to $17$, in the absence of a suitable pivot, we can delete two saturated pivots simultaneously, obtaining a common part of $14$ lines. Together with $X$ we obtain a parent at $15$, since we have deleted from the child a pair of cost nine without a common double point. We use the index at $15$ instead of that at $16$.

In the partition on the $14$ labels, each non-singleton group is determined by two of its labels and must be completed with all incident pivots. The remaining pivots are placed on the singleton groups, either separately or together. We test compatibility with the old blocks and saturation. In all variants an overlap is used only for a key with fewer than $500$ entries and distinct individual colours on the common part. If an eligible pair has distinct colours on the common part but the key is missing from the index, we reject directly. A necessary child would give an entry through its parent at $15$. In the absence of a usable overlap and of such a rejection we return to the ordinary enumeration.

\begin{center}\small
\begin{tabular}{r r r}
\toprule
$d$&before reconstruction&retained after canonization\\\midrule
16&6\,079\,992&5\,691\,081\\
17&284\,736&182\,695\\
18&72&35\\
19&2\,814&7\\\bottomrule
\end{tabular}
\end{center}
At the last passage canonization was done before reconstruction. At the first three passages the computation was split into two parallel runs, and the first column of the table adds up their records.

\tagt{The seven records.} In order, the chains of three deletions
\[
 GNO,\quad IJR,\quad GKO,\quad GPQ,\quad HLS,\quad GHL,\quad GHN
\]
have costs $9,9,9$ and leave at least five saturated transversals at $16$. Nevertheless, already the first deletion produces a type absent from the list of $35$. The program \texttt{last.py} compares, for each line, the cost and the multiset of incident multiple blocks, encoded by size and by the list of costs on the block. The multiset of results differs from those of all rows of the list. This excludes all seven cases, and hence the case of a unique centre of order six. \hfill$\square$

\unit{Two centres of order six}{118}
We keep $\nu=7$. Two points $P,Q$ of order six lie on a common old line, because outside the pencil of $P$ the multiplicity is at most four. This last property passes to every subfamily in which $P$ remains a sextuple point. At level $d$ we further impose, for each remaining centre,
\[
  \sum_{i\text{ exterior}}\max(0,9-r_i-(19-d))\le1,
\]
by $S'\le1$ and the fact that costs increase by at most one at each addition.

\tagt{The common line saturated.} In the case of exactly two centres, if the line $PQ$ is saturated, deleting it leads to one of the $1\,591$ parents with cap five. The two deletions needed after the first are justified by the same argument with the $13$ transversals as in the case of a unique centre, choosing one of the centres. We repeat the test of the unique case without requiring uniqueness of the centre in the child. The comparison is made among the saturated lines that cover all centres. Out of $866\,118$ trials, \texttt{mu1.cpp} gives seven records and five classes, each with a single centre.

\tagt{The common line unsaturated.} Consider the five lines through $P$ and the five through $Q$ other than $PQ$. In each group at most one is unsaturated, again by $S'\le1$ at the other centre. There are eight lines outside the two pencils. For each of them let $k_i$ be the number of points of the $5\times5$ grid it touches. The $11$ initial lines have weight $35$, and adding a single exterior line costs $11-k_i$. By monotonicity
\[
 105\ge35+\sum_{i=1}^{8}(11-k_i),\qquad \sum_i k_i\ge18.
\]
If every intersection of a saturated line of the first group with a saturated line of the second were a double point, each of the eight lines could touch at most two points of the grid. We obtain a contradiction.

\unit{The pair of deletions, and three collinear centres}{119}
We thus have a saturated pair from the two groups with a non-double intersection. We can delete both at cost nine in either order, descending to a family of $17$ lines in the list with cap five. Indeed, to use the list at $17$ one more deletion is needed. Outside the common line there are at most two unsaturated lines, by the two bounds $S'\le1$, so initially at least $16$ are saturated. Each of the two deleted lines has at most six double points, by $\sum(m_X-2)=9$ and $m_X\le6$. At most one further line loses saturation at a common triple point. At least $16-2-12-1=1$ saturated lines remain.

We start from the $141\,068$ classes with cap five at $17$. With \texttt{mu1.cpp} we obtain $306\,280$ records with centres of order six and a saturated line covering them. Every saturated deletion used here for comparison was saturated also at $19$ and met the first deleted line at a non-double point. The previous estimate for a third deletion therefore applies to it as well. After the algebraic test and canonization $5\,716$ remain. With \texttt{mu2.cpp} we try all last additions of cost nine. We require exactly two centres and $PQ$ unsaturated. Only those saturated lines of the two groups that can serve as first deletion in a pair as above are eligible for comparison and membership. None of the $6\,343\,397$ trials passes the tests.

\tagt{Three collinear centres.} Their line is old, and we put it at infinity. Together with the three groups of five parallel lines we have $16$ lines. In the affine plane the triple points use one line from each group and cannot repeat any pair. Let $t$ be their number. Each parallel line meets at least two triple points, since it has at most nine vertices. Hence $t\ge10$. The weight is $90-t$ and we can add at most $27$ more, so $t\le12$.

In \texttt{para.cpp} we add triple points one at a time to the three blocks of order six, canonizing after each step. The sum of the positive excesses of the costs over nine must be at most three times the number of additions still allowed up to $12$ triple points.

\unit{Verification of the three groups of parallels}{120}
For $t=10,11,12$ we collect $88\,241$, $142\,246$ and $22\,305$ classes. After imposing the cap of nine vertices on every line, $23\,514$ remain.

\tagt{The linear filter.} By a change of coordinates the parallels have equations $x=a_i$, $y=b_j$, $-x-y=c_k$. The triple points are equivalent to $a_i+b_j+c_k=0$. If in the row space of these equations we find a difference between parameters of the same group, or the equation of an unmarked triple, the type is impossible. In \texttt{linear.cpp} we perform the test modulo $1\,000\,003$. It is exact in characteristic zero, because all minors, also after adding a tested row, have absolute value at most $3^{13/2}$, by Hadamard's inequality. $2\,117$ classes remain. The separate test \texttt{verify\_linear.py}, with the exact kernel over the rationals, gives the same complete list.

\tagt{The last additions.} We try all partitions with cost between six and nine that allow the weight $105$ to be reached. The bound six comes from the presence of a complete pencil. We keep the bounds from the beginning of the case of two centres, and then apply the test of \os{14} and canonization. No condition of membership in the list of other parents is needed. At each step, after canonization, all extensions are tried again.
\begin{center}\small
\begin{tabular}{r r r}
\toprule
$d$&before the algebraic test&classes remaining\\\midrule
17&4\,148\,705&11\\
18&13\,721&22\\
19&9\,213&0\\\bottomrule
\end{tabular}
\end{center}
Even if the weight of a subfamily is not $9d-66$, elimination by conjugacy is allowed at $d\ge17$, by \os{3}. At the last stage all verdicts are impossibility. This completes the case of three collinear centres.

\unit{Three non-collinear centres of order six}{121}
We keep the hypothesis $\nu=7$. We choose three non-collinear vertices of order six. Each side of their triangle belongs to the arrangement, because the multiplicity outside each of the three pencils is at most four. The union of the pencils has $15$ lines, namely the sides and four proper lines at each vertex. The other four lines are called \emph{supplementary} here. We do not exclude a fourth centre.

\tagt{The core of 15 lines.} Outside the centres, the only multiple incidences of the core are triple points with one proper line from each group. On a proper line with $j$ such triple points there are $10-j$ vertices, counting the centre and the intersection with the opposite side. Hence $j\ge1$. The number $k$ of triple points is at least four. The weight of the core is $75-k$, obtained by subtracting from $\binom{15}2$ the three contributions $\binom52$ and the $k$ contributions equal to one. Since the four remaining lines cost at most $36$ together, $k\le6$.

In \texttt{seed.cpp} we choose between four and six triples among the $64$ possible ones, in increasing order, covering all $12$ labels and without repeated pairs. After canonization there are $40$ cores.

\tagt{The generation.} We keep the $15$ labels of the core in a separate class for canonization up to and including level $18$. In this way we re-identify the three centres as the blocks of order six lying entirely in the core. We apply the conditions \eqn{1}--\eqn{3} with budget $105$, with the maximum of the cost taken only among the supplementary lines. A supplementary line of maximal cost is chosen, with the tie-breaking of \os{11}. The fingerprints of all parents obtained by deleting a supplementary line of the same cost are checked. An old line of the core becomes saturated at nine, any other old line at the cost of the added one.

\unit{Control of the extensions of the triangle}{122}
At $d$ lines we test $W\le27$. For each of the three centres we check, outside its pencil, multiplicity at most four and excess at most six. The total deficit on the transversals with respect to that centre must be at most $1+3(19-d)$, and the individual one at most $1+(19-d)$. Indeed, deleting a supplementary line leaves the centre intact and lowers the cost of the other transversals only at the exterior double points of the deleted line, at most three.

\tagt{Transfer to 15.} For every restriction of weight $9d-66$ at $d=16,17,18$ we also check all possibilities of returning to $15$ by deletions of cost nine, either from the core or from outside it. In this test the fingerprint must belong to the complete list \texttt{n7/V15.g6}, without any condition on the persistence of the three centres. At $16$ we do this check after the realization test, and at $17$ and $18$ before canonization. For two deletions the intersection must be non-double. For three deletions we also check that there is no complete triple among them. We do not impose the existence of such a sequence.

\tagt{The induction.} At each stage a deletion of a supplementary line of maximal cost exists and preserves admissibility relative to the core. Thus no necessary extension disappears because of the order of addition. The polar and transfer conditions apply to every restriction obtained in this way. After the last addition we may also drop the distinction between the two classes of labels.
\begin{center}\small
\begin{tabular}{r r r r}
\toprule
$d$&canonical entries&after reconstruction&next list\\\midrule
16&105\,128&30\,328&25\,901\\
17&73\,617&67\,883&67\,883\\
18&211&205&205\\
19&0&0&0\\\bottomrule
\end{tabular}
\end{center}
The multiplicity cap is six in all tests. The result excludes the case of three non-collinear centres. \hfill$\square$

\section{Twenty lines}\label{sec:twenty}

We now pass to arrangements of twenty lines. The first two subsections reduce GST$(20)$ to GST$(19)$: a critical pair at twenty lines would produce critical pairs for at least nineteen of its deletions. They also prove Terao's conjecture at twenty lines using only the case $\nu\le3$ at nineteen lines. The last two subsections give a second proof of GST at exactly twenty lines, which uses only part of the result at nineteen lines. Throughout this section $\A$ has $20$ lines and we write $B_{20}=b(\A)$.

\unit{What follows at twenty lines}{40}\label{twenty}
\begin{proposition}\label{prop:twenty}
Assume GST at $18$ lines and the result at $19$ lines for $B\le104$. For $20$ lines, a pair of realizations of the same lattice with different generic types must satisfy
\[
  \rho_{\rm small}=8,\quad \rho_{\rm large}\ge9,\quad
  B_{20}\in\{114,115\},\quad \max_i r_i\le9 ,
\]
and at least $19$ of the $20$ deletions give pairs with different generic types on $19$ lines. In particular, Terao's conjecture holds at $20$ lines, and GST at $19$ lines implies GST at $20$ lines.
\end{proposition}

\tagt{Proof.} As in \os{1}, let $k\le8$ be the small generic exponent in the first realization; in the second we have $\rho\ge k+1$. Every deletion in the second realization has $\rho\ge k$, and every deletion in the first has $\rho\le k$. At $19$ lines we know, independently of any bound on $B$, that a difference of the small generic exponents can only start at eight (\os{1}). Hence, if $k\le7$, every deletion has $\rho=k$ in both realizations. In the second realization, multiplication by the equations of the deleted lines then gives minimal sections of degree $k+1$ on the whole arrangement. They are proportional, because $2(k+1)-19<0$, so, as in \os{1}, one and the same nonzero section of $T_{\PP^2}(k)$ would be divisible by the equations of all $20$ lines, which is impossible. Therefore $k=8$.

A deletion in the first realization cannot have minimal degree seven, by the same comparison at $19$ lines, so every deletion in the first realization has minimal degree eight. As in \os{1}, the section $\theta$ of degree eight has no divisor of zeros in the twisted tangent bundle, and $r_i\le9$ for all $i$.

\tagt{Uniqueness of the exception.} Suppose that two distinct deletions $i,j$ in the second realization have minimal degree eight. Reinserting the lines, we obtain two minimal sections of degree nine of the same bundle. Since $2\cdot9-19=-1$, they are proportional. The common field vanishes on both lines, so it is divisible by the product of their equations, and the quotient is a field of degree seven tangent to all the other $18$ lines.

\unit{The weight at twenty lines, and freeness}{41}
Thus, at $18$ lines, the second realization has a section of degree seven. By GST at $18$ lines there is also a nonzero section of degree seven in the first realization, possibly obtained by multiplication from a lower degree. Multiplying it by the product of the equations of the lines $i$ and $j$ in the first realization, we obtain a section of degree nine whose exterior product with $\theta$ lies in $H^0(\OO(8+9-19))=0$. Since $\theta$ has no divisor of zeros, it generates a subbundle outside a finite set, so the section obtained is a multiple of $\theta$ by a linear form, the ratio extending across codimension two. That linear form would have to vanish on both lines, which is impossible. This step uses GST at $18$ lines, and it is needed even if the section in the second realization is unique up to a scalar.

Therefore at most one deletion is not a critical pair at $19$ lines. For the other $19$ indices the deletion is a critical pair, so the hypothesis gives $B_{20}-r_i\ge105$. Hence
\[
 \sum r_i\le19(B_{20}-105)+9.
\]
On the other hand, inequality \eqn{4} with all weights zero applies at $20$ lines with nine replaced by ten, since the injection now goes from $\OO(10)$ into the logarithmic forms. With $X=190-B_{20}$ this gives $X+W\ge100$, and counting incidences gives
\[
 4B_{20}-280\le 3B_{20}-190+W=\sum r_i\le180 .
\]
Combining the two estimates we obtain $1706\le15B_{20}$ and $B_{20}\le115$, as claimed.

\tagt{Freeness.} If a realization is free with exponents $a\le b$, then $a+b=19$ and $B_{20}=19+ab\le109$, so the generic type is the same for every realization of the lattice. The result for $B\le101$ at $19$ lines alone would suffice for this conclusion: it gives $4B_{20}-280\le19(B_{20}-102)+9$, hence $15B_{20}\ge1649$ and $B_{20}\ge110$. Now, if $a<9$, every realization has $\rho=a$. If $a=9$, the bundle $F=E(9)$ of any realization has $c_1=-1$, $c_2=0$, $H^2(F)=0$ by duality and $\chi(F)=1$, so again $\rho=a$. In both cases the minimal section of $E(a)$ has a zero scheme of length zero and splits the bundle. \hfill$\square$

\unit{GST at exactly twenty lines}{62}\label{direct}
\begin{proposition}\label{prop:direct}
The results at $19$ lines for $B\le104$ and for $m\ge7$, together with GST at $18$ lines, suffice to obtain GST at exactly $20$ lines.
\end{proposition}

\tagt{Proof.} Consider a critical pair at $20$ lines. By Proposition~\ref{prop:twenty}, it is not a pencil and $m\le9$. If $m\ge7$, we delete a line that does not pass through a vertex of maximal order and is not the unique possible exception of \pg{40}; this gives a critical pair at $19$ lines with $m\ge7$, which is impossible. Hence $m\le6$.

Put $\lambda=c_2(E(8))=B_{20}-107$, so that $\lambda=7$ or $8$. Then $X=83-\lambda$ and $W\ge17+\lambda$, and the sum of the deficits is
\[
 S=180-\sum_i r_i=49-3\lambda-W\le32-4\lambda.
\]
If $W=17+\lambda$, the class of \eqn{4} for $20$ lines has square zero. If moreover $r_i<9$ on some line, the intersection of its strict transform with this class would be $10-(19-r_i)<0$, and subtracting a small positive multiple of the strict transform would give a big class, as in the proof of Proposition~\ref{prop:nu10m5}. Therefore $S\le3$ for $\lambda=7$, and $S=0$ for $\lambda=8$.

After removing the $20$ lines from the inflection determinant of \pg{44}, a quartic remains. No old line is a multiple component, by the argument with $u'+u^2=0$ of \pg{44}, now with $\sum_{X\in i}(m_X-2)\ge10$ and $m_X\le6$. If the remaining quartic is reduced, the local inequality of \pg{45} gives
\[
 7\le\lambda\le\sum\delta\le3+4-1=6 ,
\]
which is impossible. It remains to check the non-reduced case. We use only the local computations for $\theta$ of degree eight in \S\S\ref{inflect}--\ref{eight}, which do not depend on the number of old lines.

\unit{The non-reduced quartic}{63}
A multiple invariant component is excluded as for the quintic in \pg{48}: an additional invariant line of this kind would cover at most six old lines at the unique intersection with nonzero scalar linearization, and the remaining old lines would use more than $S$ units of deficit. In the case of a double conic there is no residual line any more, so $b\le h+1$, and the cases that required the presence of the residual line are impossible. When an old line is tangent to the conic, the computation on $y=0$ is unchanged; in particular, for $k=1$ and $\tau=3$, with nonzero nilpotent linearization and $b\ge2$, the old tangent is compulsory. All residue estimates, including $\tau\le4$ and $-\Re c\ge1/2$, remain valid. The zeros of the normal component without a pole use at most $2S$ units, and there is none with $h=0$, so the poles use at least $18-2S\ge12$ units. There are therefore at least three poles, which contradicts the sum of the residues as in \pg{52}.

For a non-invariant multiple line of multiplicity $n\in\{2,3,4\}$ we use the notation $l,K,b,h_Q,k,w,\tau$ of \S\S\ref{p53}--\ref{p56}. We have $l\le2S\le6$, so the image of the map of directions contains at least $20-l\ge14$ old dual points, and hence $K\ge2$. Now
\[
 \sum_Q(b-h_Q)=4-n.
\]
For $n=2$ the left-hand side is at least $2K\ge4$, and for $n=3$ at least $K+1\ge3$; both are too large. For $n=4$ we have $l\le S\le3$ and $b=h_Q$ everywhere. Two simple poles would give logarithmic length at least ten. A pole of order three at $\tau=8$ gives length ten outside the arrangement, and eight at a smooth point of it; the second situation would require $\lambda=8$, hence $S=0$, although the old line uses two units. For the remaining case of a single pole of order two, \eqn{10} gives $b\ge2\tau-17+\min(\tau,8)$ at the pole, and the other normal zeros contribute at least $2(8-\tau)$. The total is at least five, whereas it equals $l\le3$. All possibilities are excluded. \hfill$\square$
\section{Conclusion of the proof}\label{sec:concl}

\unit{Conclusion of the proof}{123}\label{wrap}
\tagt{At 19 lines.} Suppose that there is a critical pair of $19$ lines. By \oss12 and \os{8} we have $1\le\nu\le10$ and $4\le m\le8$. The following list collects the exclusions, so as to state precisely what has to be verified.
\begin{itemize}
\item For $1\le\nu\le4$, \oss{3}{15} apply. The geometric filter and the terminal certificates also cover the large multiplicities admitted in this range.
\item For $5\le\nu\le10$, the polar estimate and the computations with fixed centre of Section~\ref{sec:polar} exclude $m\ge7$. They also exclude $m=6$ with $\nu\ge8$, and for $m=6$, $\nu=7$ they force $q=0$ at every centre of order six.
\item For $\nu=5,6$ and $m\le6$, \oss{16}{20} apply, including the transfer tests for the restrictions at which the sequence of deletions stops.
\item For $\nu=7$ and $m\le5$, the table of \S\ref{seven} applies. For $\nu=7$ and $m=6$, one chooses the centre if it is unique, the pair if there are exactly two, and otherwise any three; the alternatives of Section~\ref{sec:sext} are exhaustive.
\item For $\nu=8,9,10$ only $m\le5$ remains. The residual inflection quintic is reduced, by the computations of orders and residues (\pg{48}--\pg{56}, \pg{57}, \pg{73}--\pg{76}). The delta invariants bound the number of its components, and the computations in the dual plane and on the linear components exclude every reduced decomposition (Sections~\ref{sec:quintic}--\ref{sec:eight}).
\end{itemize}
Hence there is no critical pair at $19$ lines, which proves GST$(19)$.

\tagt{At 20 lines.} If there were a critical pair at $20$ lines, then by Proposition~\ref{prop:twenty} at least $19$ of its deletions would give critical pairs at $19$ lines, a contradiction. Together with \cite{AS18}, this gives GST for at most $20$ lines, that is, Theorem~\ref{thm:main}. Corollary~\ref{cor:terao} follows, since GST$(d)$ implies Terao's conjecture for $d$ lines; for $19$ and $20$ lines it was also obtained directly in \os{2} and \pg{41}. \hfill$\square$

\subsection{Arbitrary numbers of lines}\label{sec:anysize}
We keep the notation $a_D=\min(\rho(D),\lfloor(d-1)/2\rfloor)$ of the introduction, and we identify the lines of two arrangements with isomorphic lattices, as in \os{1}.

\begin{lemma}\label{lem:jump}
Let $D$ and $D'$ be arrangements of $d\ge3$ lines with identified lattices and $a_D<a_{D'}$. If $a_{D\setminus L}=a_{D'\setminus L'}$ for every line $L$ of $D$ and the corresponding line $L'$ of $D'$, then $d\le2a_D+3$.
\end{lemma}

\tagt{Proof.} Put $k=a_D$ and suppose that $d\ge2k+4$. Since $k<a_{D'}\le\lfloor(d-1)/2\rfloor$, we have $\rho(D)=k$ and $\rho(D')\ge k+1$. As in \os{1}, a deletion lowers $\rho$ by at most one, so $\rho(D\setminus L)\le k$ and $\rho(D'\setminus L')\ge k$. Since $k<\lfloor(d-2)/2\rfloor$, it follows that $a_{D\setminus L}=\rho(D\setminus L)\le k\le a_{D'\setminus L'}$, and the hypothesis forces $\rho(D'\setminus L')=k$ for every $L'$. Hence $\rho(D')=k+1$. Multiplying a minimal section on $D'\setminus L'$ by the equation of $L'$ gives a minimal section on $D'$ which, as a section of $T_{\PP^2}(k)$, is divisible by that equation. Two minimal sections on $D'$ have exterior product in $H^0(\OO(2k+2-(d-1)))=0$, so they are proportional, because a minimal section has no divisorial zero, as in \os{1}. Thus one nonzero section of $T_{\PP^2}(k)$ would be divisible by the product of the equations of all $d$ lines, that is, it would come from $H^0(T_{\PP^2}(k-d))=0$, since $k-d\le-2$. \hfill$\square$

For $d=20$ the lemma gives a second short deduction of GST$(20)$ from GST$(19)$: in a pair with different generic types the smaller exponent satisfies $a_D<a_{D'}\le9$, so $a_D\le8$, and the lemma would give $d\le19$.

\tagt{Proof of Corollary~\ref{cor:anysize}.} (a) We use induction on $d$; for $d\le20$ the assertion is Theorem~\ref{thm:main}. Let $d\ge21$ and suppose, after exchanging $D$ and $D'$ if necessary, that $k=a_D<a_{D'}$ with $k\le8$. Then $\rho(D)=k$, since $k<\lfloor(d-1)/2\rfloor$. For every line $L$ we have $a_{D\setminus L}\le\rho(D\setminus L)\le\rho(D)=k\le8$, so the induction hypothesis gives $a_{D\setminus L}=a_{D'\setminus L'}$. Lemma~\ref{lem:jump} then gives $d\le2k+3\le19$, a contradiction.

(b) Since $E_D\cong\OO(-a)\oplus\OO(-b)$, we have $a+b=d-1$, $a_D=a$ and $c_2(E_{D'})=c_2(E_D)=ab$, because the Chern classes depend only on the lattice. Put $t=\lfloor(a+b)/2\rfloor$ and $F=E_{D'}(t)$. Then $F$ has the Chern classes of $\OO(t-a)\oplus\OO(t-b)$, so by Riemann--Roch $\chi(F)=\chi(\OO(t-a))+\chi(\OO(t-b))\ge1$, since $t\ge a$ and $\chi(\OO(j))=(j+1)(j+2)/2\ge0$ for every integer $j$. As $c_1(F)=2t-a-b\in\{0,-1\}$, Serre duality gives $H^2(F)\cong H^0(F(a+b-2t-3))^\vee$, which vanishes if $H^0(F)=0$, because $a+b-2t-3<0$; in that case $\chi(F)=-h^1(F)\le0$. Hence $H^0(F)\ne0$, and $r=\rho(D')\le t$. A minimal section of $E_{D'}(r)$ has no divisorial zero, so its zero scheme has length $c_2(E_{D'}(r))=(r-a)(r-b)\ge0$. If $a<b$, then $r\le t<b$, and therefore $r\le a$; if $a=b$, then $r\le t=a$. If $r<a$, then $a_{D'}=r\le8$, and part (a) gives $a_{D'}=a_D=a$, a contradiction. Hence $r=a$, the zero scheme is empty, and the section gives an extension of $\OO(a-b)$ by $\OO$, which splits since $H^1(\OO(j))=0$ for all $j$. Thus $E_{D'}\cong\OO(-a)\oplus\OO(-b)$. \hfill$\square$

\section{Verification and limitations}\label{sec:verif}

The computations behind this proof are large, and we have checked them in several independent ways. This section states what was checked, and which components the different implementations share; Appendix~\ref{app:comp} gives the corresponding commands.

\unit{Checks and limitations}{124}
\tagt{For $B=99$.} The basic computation handles $805\,497$ rows in total over all levels, a number that includes restrictions of different sizes; only four terminal rows require the analysis of \os{9}.
\begin{itemize}
\item We recomputed the census of the $560\,461$ initial classes with a second canonization algorithm. The final codes, relabelled in a common convention, coincide completely; the algorithm enumerating the matchings is common to the two runs.
\item A separate implementation of the recursion for extensions reproduced all seven lists of children, using the lists of retained parents as input. The deletions were also checked with the complete canonical codes instead of the fingerprints. At the last level the same four rows remain. The exact intermediate numbers are in \texttt{controls/census.txt}.
\item We independently re-verified with SymPy all $5\,371$ distinct polynomials of the verdicts that require factorization. In addition, for all $642\,116$ rows with a reconstruction plan we redid the equations in another frame and in another order, keeping the frame labels and the chosen parameter. The results coincide. Both reconstructions use FLINT for the polynomial arithmetic. The $163\,381$ rows without a plan were kept at the geometric filter.
\end{itemize}
We also repeated the whole computation for $B=99$ in a clean directory; the lists and the verdicts coincide byte for byte.

\tagt{For the other defects.} For $B=100$, the second implementation of the extensions confirms all seven lists of children. The checks for $B=102,104,105$ are detailed in \S\ref{revisionTwo}. The script \texttt{terminal.py} verifies the blocks quoted and the rational differences in the certificates. The geometric implications are justified in the text. For the final test in \texttt{h1r.py} we repeated the $95$ checks with other primes. There are $89$ cases with constant common divisor and six of degree one. For these six we also checked the full matrix of order $18$, for both series of primes. We have not used any unpublished result on $19$ lines.

\unit{Independent control of the enumerations at 102, 104 and 105}{125}\label{revisionTwo}
\tagt{The starting point.} A generation that chooses the matchings without a prescribed degree profile recovered completely the $1\,108\,384$ classes at $12$ for $B=102$, and the $797$ and $4\,041$ initial classes at the defects $6$ and $7$. We checked separately the geometric filter, the conjugate restrictions that must be kept, and the transfer from $102$.

\tagt{The extensions.} At $102$, the new recursion on vertices reproduced all seven canonical lists from $13$ to $19$. At $13$--$15$ it examined $2\,502\,434\,616$ partitions. The $12\,329\,718$ classes at these three levels gave $5\,613\,242$ retained records, including $29$ cases with at most one orbit at $13$. From the lists at $102$ exactly $27\,034$ and $134\,443$ transfer entries were extracted, before limiting the multiplicity to five in the main branch at defect seven.

For the extensions of cost nine that were recorded before canonization in the large runs (called \emph{streams} below) we compared, on each labelled parent, the multiset of partitions. At $15$, the $18\,111\,853$ and $66\,472\,694$ extensions of the two branches lead, after filtering, canonization and transfer, to exactly $772\,331$ and $9\,013\,101$ classes.

\tagt{The centres.} We also controlled the catalogues with eight and nine bases, the two continuations from seven bases used at defect seven, and the branches of the unique sextuple centre, of the pair and of the three centres. The lists for the saturated line covering all centres and for the saturated base of a unique centre coincide at $19$. The terminal control also redoes the auxiliary lists.

\tagt{Scope.} The directory \texttt{exhaust} of the ancillary files documents each comparison and separates the number of rows from the number of classes. The $97$ streams of the main geometric verifier comprise $137\,129\,145$ rows. To these one adds level $12$ at $102$ and the $33$ levels of the verifier for pencils. The implementations share the mathematical rules, nauty 2.8.8, some selection tables and, for part of the exact arithmetic, FLINT. The coverage proofs remain those of the text, supplemented by the independent checks described in this subsection and in \pg{124}.
\appendix
\section{Computational data and reproducibility}\label{app:comp}

\subsection{The ancillary files}
The programs, certificates and transcripts used in the proof are in the directory \texttt{anc} of the source of this submission, and the file \texttt{anc/README.md} describes them in more detail. They keep the layout in which the computations were run, because the scripts use relative paths; Table~\ref{tab:anc} describes this layout.
\begin{table}[!htbp]\centering\small
\caption{Layout of the ancillary files.}\label{tab:anc}
\begin{tabular}{>{\raggedright\arraybackslash}p{56mm}>{\raggedright\arraybackslash}p{94mm}}
\toprule
Directory (below \texttt{anc/exhaust}) & Contents\\\midrule
\texttt{research\_audit/pack/base} & Searches for $B=99,\dots,102$ (\S\S\ref{census}--\ref{os15}) and the deletions of \pg{21}, \pg{22}: sources \texttt{gen.cpp}, \texttt{grow.cpp}, \texttt{direct.cpp}, \texttt{recheck.cpp}, selection rules \texttt{select19.py}, \texttt{strong.py}, \texttt{verdict.py}; the scripts \texttt{compile.sh} and \texttt{reproduce.sh}; terminal certificates, small lists, transcripts; the unmodified pynauty~2.8.8.1 source, which contains nauty~2.8.8 \cite{MP14}, stored base64-encoded so that it is not unpacked on upload; independent controls at $B=99$ in \texttt{controls}.\\
\texttt{research\_audit/pack/grow} & Searches at $B=103,\dots,106$ (defects $5$--$8$) and the algebraic solvers (\S\S\ref{del}--\ref{os20}, \S\S\ref{seven}--\pg{112}, \S\ref{sext}); seed checksums; transcripts in \texttt{logs}.\\
\texttt{research\_audit/pack/pencils} & High multiplicities and invariant lines through the centre of a pencil (\S\ref{polar}, \S\ref{pencil}).\\
\texttt{research\_audit/pack/cub}, \texttt{tri} & One centre of order six at defect seven (\S\ref{sext}); three non-collinear centres (\pg{121}, \pg{122}).\\
\texttt{research\_audit/pack/higher}, \texttt{jets}, \texttt{hreplay} & Inflection and jet arguments (\S\S\ref{inflect}--\ref{eight}); the $18\times18$ matrices at two sets of primes.\\
\texttt{research\_audit/pack/q4}, \texttt{pair} & The supplementary four deletions at defect eight (\S\ref{extra}, \texttt{q4/run.sh}, log \texttt{q4/check.log}), and an earlier calculation superseded by \texttt{jets}; not used in the proof.\\
\texttt{research\_audit} & Independent audit: bounds and terminal records, and the count of \pg{20} in \texttt{degree.py} (\texttt{root}); the Sylvester calculation of \S\ref{repair} (\texttt{local}); the univariate test of \S\ref{interpTwo} and the triangle lemma of \pg{42} (\texttt{rev}); pencil transcripts.\\
\texttt{.} (that is, \texttt{anc/exhaust}) & Independent control of the enumerations at $102$, $104$, $105$ (\pg{125}): sources \texttt{src}, seeds, geometric verifier \texttt{geom}, transcripts \texttt{logs}; drivers \texttt{primary.sh}, \texttt{check\_all.sh}.\\
\bottomrule
\end{tabular}
\end{table}
In addition, the script \texttt{anc/local\_identities.py} verifies with SymPy the symbolic identities used in the local computations of \S\ref{os10} and \S\S\ref{inflect}--\ref{eight} (the formulas for the inflection determinant, the residue identity, the decompositions in the radial and Hamiltonian basis, the change of coordinates on an invariant line, and the factorizations used at $\tau=3,4$).

The files of the original distribution larger than $512$\,KB (about $530$\,MB in total, mostly intermediate graph6 lists) are not included, apart from the pynauty source and one table of coefficients; the file \texttt{anc/LARGE\_FILES.sha256} gives the size and the SHA-256 digest of each of them. Intermediate lists that were never stored, such as \texttt{b102/V15.g6} and \texttt{n7/V15.g6}, are regenerated as well. The scripts below compare all regenerated lists with the digests recorded in \texttt{LARGE\_FILES.sha256}, \texttt{pack/base/main/DATA.sha256} and \texttt{pack/grow/check7.sha256}.

\subsection{Quick checks}
The script \texttt{anc/run\_quick\_checks.sh} needs only the ancillary files, a C++ compiler, Python~3.11 or later, SymPy~1.14.0 and python-flint~0.9.0. It works on a temporary copy and takes about five minutes on two cores. In that copy it first recreates, with \texttt{anc/restore\_packed.sh}, the five files (the pynauty source and four small lists) that are stored in a form other than a compressed archive, so that no upload system unpacks them, and checks their original digests. It then verifies the integrity of every included file against \texttt{anc/SHA256SUMS}, and of the unchanged files also against the original manifests, the identities of \texttt{local\_identities.py}, the terminal certificates at $19$ lines (\texttt{terminal.py}, including the rational differences in \eqn{4}), the two-parameter test for all final records (\texttt{pairs19.py}), the certificates of the inflection and jet arguments, the six exceptional reductions with the full matrices, the tests with one and three centres of order six, the independent audit scripts, and the internal consistency of the transcripts of the control of \pg{125}. It does not regenerate the large enumerations.

\subsection{Regeneration of the enumerations}
Since the large lists are not included, one first runs \texttt{anc/prepare\_regeneration.sh}, which makes a working copy in which their digests are available to the scripts. In \texttt{research\_audit/pack/base} of that copy, after \texttt{bash compile.sh}, the command \texttt{JOBS=$k$ bash reproduce.sh $B$} regenerates all lists and verdicts for $B\in\{99,100,101,102\}$ and compares them byte for byte with the recorded digests. Canonical forms, and therefore the digests, refer to nauty~2.8.8 and the C locale. On a machine with two cores, $B=99$, $100$ and $101$ took about $3.5$, $5.5$ and $15.5$ minutes. The run for $B=102$ examines about $3.3\cdot10^9$ partitions and takes considerably longer. The searches at $B=103,\dots,106$ start from seeds extracted from the lists for $B=102$; the commands are in \texttt{anc/README.md}. All the seeds for $B=103$ are included, so this search can be rerun without the lists for $B=102$: it took about $15$ minutes on two cores, and all its lists coincide with the recorded digests. The drivers \texttt{primary.sh} and \texttt{check\_all.sh} in \texttt{anc/exhaust} run the independent control of \pg{125}; they expect the nested archives of the original distribution, and \texttt{anc/README.md} explains how to run them on the unpacked tree. The stages of this control were run separately, with the transcripts in \texttt{anc/exhaust/logs}; a single end-to-end run of the two drivers was not repeated.

\subsection{Correspondence between claims and checks}
Table~\ref{tab:claims} lists, for the main computational claims, the programs that establish them.
\begin{table}[!htbp]\centering\small
\caption{Computational claims and the programs that check them.}\label{tab:claims}
\begin{tabular}{>{\raggedright\arraybackslash}p{50mm}>{\raggedright\arraybackslash}p{100mm}}
\toprule
Claim & Program or file (below \texttt{anc/exhaust/research\_audit}) \\\midrule
Tables for $B=99,100$ (\pg{9}) & \texttt{pack/base}: \texttt{reproduce.sh 99}, \texttt{reproduce.sh 100}; lists in \texttt{main/b99}, \texttt{main/b100}\\
Final records and \eqn{4} differences & \texttt{pack/base/main/terminal.py} against \texttt{terminal.txt}\\
Two-parameter test & \texttt{pack/base/main/pairs19.py}, logs \texttt{pairs19.log}, \texttt{pairs102.log}\\
Tables for $B=101,102$ (\pg{15}, \pg{16}) & \texttt{pack/base}: \texttt{reproduce.sh 101}, \texttt{reproduce.sh 102}\\
Four deletions at $\nu\ge9$ (\pg{20}) & \texttt{root/degree.py}, log \texttt{root/degree.log}\\
Triangle lemma (\pg{42}, \pg{43}) & \texttt{rev/run\_triangle.sh} (\texttt{shapes.py}, \texttt{all.cpp}, \texttt{torus.cpp}, \texttt{free.py}), log \texttt{rev/triangle.log}\\
Controls at $B=99$ (\pg{124}) & \texttt{pack/base/controls}\\
Defects five and six (\S\ref{os19}) & \texttt{pack/grow}: \texttt{run.sh 5}, \texttt{run.sh 6}; lists \texttt{n5}, \texttt{n6}\\
Control of the combination at defect five (\S\ref{os20}) & \texttt{pack/grow}: \texttt{check\_defect5.py}; \texttt{logs/core5.log}, \texttt{logs/glue5.g6}, \texttt{logs/defect5.json}\\
Four deletions of cost nine at $m\le6$ (\pg{21}, \pg{22}) & \texttt{pack/base/main}: \texttt{maximal.sh}, \texttt{maximal.cpp}, \texttt{bivar.py}; logs \texttt{max16.log}--\texttt{max18.log}, \texttt{research\_audit/tests/maximal.log}\\
Polar and pencils (\S\ref{polar}, \S\ref{pencil}) & \texttt{pack/pencils}\\
Inflection quintic, defect eight & \texttt{pack/higher}, \texttt{pack/jets}, \texttt{pack/hreplay}; \texttt{local/repair\_check.py}; \texttt{rev/h2u.py}\\
Four deletions at defect eight (\S\ref{extra}) & \texttt{pack/q4}: \texttt{run.sh} (\texttt{bounds.py}, \texttt{cert.json}, \texttt{filter.cpp}, \texttt{complete.cpp}), log \texttt{q4/check.log}\\
Defect eight with $m\le4$, quintuple points (\S\ref{seven}--\pg{112}) & \texttt{pack/grow}: \texttt{run.sh 8} (list \texttt{q8}), \texttt{extra.sh} (lists \texttt{r8}, \texttt{z8})\\
Defect seven (\S\ref{seven}--\pg{122}) & \texttt{pack/grow}: \texttt{run.sh 7}, \texttt{extra.sh} (lists \texttt{n7}, \texttt{p7}, \texttt{mm7}, \texttt{para7}, \texttt{mf7}); \texttt{pack/cub}; \texttt{pack/tri}\\
Control of \pg{125} & \texttt{anc/exhaust}: \texttt{primary.sh}, \texttt{check\_all.sh}, \texttt{quick.sh}\\
\bottomrule
\end{tabular}
\end{table}

\section*{AI assistance}
ChatGPT and Claude were used for exploratory computations, literature searches, programming, and interactive feedback on earlier drafts. The authors take full responsibility for all content.

\bigskip\small\noindent
Simion Stoilow Institute of Mathematics of the Romanian Academy, P.O.\ Box 1-764, RO-014700 Bucharest, Romania\\
\emph{Email addresses:} \href{mailto:cristian.anghel@imar.ro}{\texttt{cristian.anghel@imar.ro}}, \href{mailto:rstan@imar.ro}{\texttt{rstan@imar.ro}}

\end{document}